\documentclass[9pt]{article}
\usepackage{amssymb,amsmath,amsthm,epsfig}
\usepackage{txfonts}
\usepackage{latexsym, enumerate,cite}
\usepackage{eepic}
\usepackage{booktabs}
\usepackage{afterpage}
\usepackage{epic}
\usepackage{graphicx}
\usepackage{color}
\usepackage{ifpdf}
\usepackage{subfigure}
\usepackage{tikz}
\usepackage{dsfont}
\usepackage{multirow}
\usepackage{makecell}
\usepackage{algorithm}
\usepackage{bm}

\usepackage{multirow}
\usepackage{color}
\usepackage[colorlinks, linkcolor=blue,anchorcolor=blue,citecolor=blue,urlcolor=blue]{hyperref}
\usepackage[title]{appendix}
\usepackage{comment}
\graphicspath{{figs/}}

\numberwithin{equation}{section}

\theoremstyle{plain}
\newtheorem{lem}{Lemma}[section]
\newtheorem{thm}[lem]{Theorem}
\newtheorem{cor}{Corollary}[section]
\newtheorem{prop}{Proposition}[section]

\theoremstyle{definition}
\newtheorem{defn}{Definition}[section]
\newtheorem{assum}{Assumption}[section]

\newtheorem{rem}{Remark}[section]

\DeclareMathOperator{\diag}{diag}

\newcommand{\ddp}[2]{\frac{\partial#1}{\partial#2}}

\newcommand{\p}{\partial}
\newcommand{\ds}{\displaystyle}

\newcommand{\RR}{\mathbb{R}}
\newcommand{\rmr}{\mathrm{r}}

\newcommand{\nm}{\noalign{\smallskip}}

\newcommand{\Scal}{\mathcal{S}}

\newcommand{\Kcal}{\mathcal{K}}
\newcommand{\Dcal}{\mathcal{D}}
\renewcommand{\(}{\left(}
\renewcommand{\)}{\right)}

\def \e{\ensuremath{\mathrm{e}}}
\def \i{\ensuremath{\mathrm{i}}}
\def \d{\ensuremath{\mathrm{d}}}
\begin{document}

\title{
	Subwavelength resonant acoustic scattering by a	cluster of Matryoshka-type resonators with combined long and short-range interactions
}

\author{
	{Lingzheng Kong} \thanks{Department of Mathematics, The Chinese University of Hong Kong, Shatin, N. T., Hong Kong SAR, P.R. China. Email: lingzhengkong@cuhk.edu.hk; math\_klz@163.com}
}

\date{}%
\maketitle
\begin{abstract}
In many applications of wave manipulation, the combination of short- and long-range interactions plays a fundamental role in the formation of complex wave patterns. This paper develops a mathematical framework for analyzing subwavelength acoustic resonances and scattering by a cluster of arbitrarily shaped Matryoshka-type resonators. Using a Dirichlet-to-Neumann map and a variational reduction, we derive asymptotic characterizations of the subwavelength resonances through the eigensystem of a new capacitance tensor encoding two interaction mechanisms: long-range interactions mediated by the common exterior medium and short-range interactions between adjacent layers across the intervening gaps. We also establish a modal decomposition of the total field and derive a multipole approximation of the scattered far field. For a symmetric dimer, we establish that all generalized capacitance eigenvalues are simple and that the associated resonant modes alternate between monopole- and dipole-coupled modes as the resonant frequency increases. Numerical examples are presented to illustrate the theoretical findings.\\
{\bf Key words}: Matryoshka-type resonators; long- and short-range interactions; subwavelength acoustic resonances; capacitance tensor;  multipole approximation\\
{\bf 2020 Mathematics Subject Classification:}~~ 35J05; 35B30; 35C20
\end{abstract}

%

\section{Introduction}
Subwavelength resonant systems have attracted considerable attention in both physics and mathematics because of their potential for manipulating wave propagation at subwavelength scales. In acoustics, classical examples include the Minnaert resonance of bubbles in water \cite{Min_1933,AFGLZ_AIHPCAN} and subsequent developments in the analysis and design of stable bubbly media \cite{AFHLY_JDE2019,LLZSIAM2022}. In electromagnetics, subwavelength resonances arise in plasmonic particles \cite{YA_PNAS19,Ammari2013,YA_SIAMREV18} and high-refractive-index dielectric particles \cite{CGS_JLMS2023,ALZ_TAMS2023,CGS_Mathann2026}. In linear elasticity, related phenomena have been investigated in negative elastic materials \cite{LLL_JMPA2018,LL_SIAM2016} and high-contrast elastic materials \cite{ZH_PRB2009,LZScience,LZArxiv}. Moreover, high-contrast structures provide an effective means of realizing metamaterials with negative material parameters through homogenization theory \cite{AmmariSIMA17,AFLYZQAM19,LWSZ_NM2011} and support a wide range of waveguiding applications \cite{DKZJLMS,AFH_JLMS2022,ADHY_JMPA2020}. A common underlying mechanism in these settings is the high contrast in the physical parameters of the constituent materials, which gives rise to resonant phenomena at subwavelength scales.

In the three-dimensional acoustic setting considered in this work, two types of high-contrast resonator configurations have been extensively investigated, each exhibiting a distinct interaction mechanism. The first consists of spatially separated simply connected resonators, where the interactions between different resonators are mediated by the common exterior medium. Since each resonator can interact with all the others through the exterior field, such systems exhibit long-range coupling; see, for example, \cite{AD_SIIS2023,FA_SAM_2022,AFH_SIAP2022,ADH_CMP} and the references cited therein. 
The second concerns nested doubly connected resonators, whose interactions are confined to the narrow gaps between adjacent layers and are therefore exclusively short-ranged; see \cite{DKLLZ_MLHC,DKLZ_JDE2026}. The coupling topology of these three-dimensional nested structures can be interpreted as a radial analogue of a one-dimensional chain of subwavelength resonators with nearest-neighbor coupling \cite{ABSCDE_ARMA2024,FCA_SIAP2023}. Multi-layer nested structures with general geometries are investigated in \cite{DKZJLMS}, extending the analysis beyond spherical configurations and broadening the range of potential applications.
The interplay between short- and long-range interactions plays an important role in the formation of complex spatial patterns \cite{Muratov_PRE2002,SeulAndelman_Science1995}.
In acoustic resonator systems, interactions across different spatial scales likewise offer opportunities to control collective resonances and shape complex wave fields. 
This motivates us to investigate how these two interaction mechanisms can be incorporated into a unified three-dimensional resonator configuration.

Motivated by this perspective, we investigate subwavelength resonances and scattering by a cluster of Matryoshka-type acoustic resonators, which incorporate long-range and short-range interactions within a unified geometric configuration. A Matryoshka-type resonator cluster may comprise an arbitrary finite number of Matryoshka-type resonators, each of which consists of an arbitrary number of doubly connected layers bounded by arbitrarily shaped nested interfaces. The acoustic wave propagation is governed by a high-contrast Helmholtz problem. Notably, recent advances in 3D printing techniques \cite{MBKPD_PNAS2016,CPBE2018} have enabled the fabrication of increasingly diverse Matryoshka-type high-contrast material structures. Experimental and numerical studies \cite{LPDV_PRE2007,PVDD_SCR2010,Elford_JASA2011} have demonstrated that concentric radial resonators of the Matryoshka type can support multiple subwavelength resonance band gaps.
Despite these developments, the mathematical understanding of Matryoshka-type resonator clusters remains limited, particularly regarding the combined effects of long-range and short-range interactions on their resonance spectra, resonant modes, and far-field scattering behavior. While various resonance phenomena of a single Matryoshka-type structure have been extensively investigated \cite{DKLLZ_MLHC,DKZJLMS,DKLZ_JDE2026,Kong_arxiv,DKPZZ_2024ArXiv}, the corresponding analysis for clusters comprising multiple Matryoshka-type resonators with general geometries remains largely unexplored. In the configuration considered here, long-range interactions arise between the outermost boundaries of distinct Matryoshka-type resonators through the common exterior medium, whereas short-range interactions occur between adjacent layers within each resonator through the intervening gaps. This provides a unified setting for investigating how these two interaction mechanisms jointly determine the subwavelength resonance spectrum, the associated resonant modes, and the far-field scattering behavior.

The main contributions of this work are summarized as follows.
First, by means of a Dirichlet-to-Neumann map and a variational reduction, we derive a variational characterization of the subwavelength resonances and establish a necessary and sufficient criterion for their existence (see Proposition \ref{TCR}). This reduction leads to a new type of capacitance tensor incorporating both long-range and short-range interactions (see Definition \ref{def: Capacitance matrixGS}). We derive an explicit representation of this tensor in terms of the two types of capacitance matrices (see Corollary \ref{Ctensor}), and establish its symmetry, positive definiteness, and block-sparse structure (see Proposition \ref{Captensor_prop}). Furthermore, under a simple-spectrum assumption on the associated generalized eigenvalue problem, we obtain asymptotic expansions of the resonant frequencies and the corresponding resonant modes in terms of its generalized eigenvalues and eigenvectors (Theorem \ref{propeigenfrequency}).
Second, we establish a modal decomposition formula for the total field (see Theorem \ref{modedeco_thm}) and derive a multipole expansion for the far-field pattern of the scattered acoustic wave (see  Theorem \ref{multipole_expansion}). The monopole contribution of each resonant mode is governed by its coupling to the long-range capacitance matrix. When this coupling vanishes, the leading resonant scattering contribution may instead be dipolar. In particular, we show that the first-order vector tensor has a special structure: it vanishes for all inner-layer indices and is determined entirely by the outermost boundaries (see Lemma \ref{FVTM}). This reveals that, although both long-range and short-range interactions contribute to the generalized capacitance tensor, only the long-range interaction contributes directly to the first-order vector tensor.
Third, we develop point-scatterer approximations for a single Matryoshka-type resonator and a symmetric dimer. For a single Matryoshka-type resonator, we obtain an explicit monopole approximation of the scattered field (Theorem \ref{monopole_approxi}). For the symmetric dimer, we prove that all generalized capacitance eigenvalues are simple and establish their explicit ordering and the corresponding eigenvector structure (see Lemma \ref{simple_eigenvale}). By exploiting the symmetry properties of the first-order vector tensor (see Lemma \ref{lemhatM111geq0}), we show that the associated resonant modes alternate between monopole- and dipole-coupled modes in order of increasing resonant frequency. 
For each dipole branch, we derive a higher-order expansion of the resonant frequency with explicit coefficients for the real frequency shift and radiative damping (Lemma~\ref{lem:even_frequency_expansion}). We express the shift coefficient in terms of static field energies and the damping coefficient in terms of the squared static dipole moment. These formulas show that the real part of the positive-frequency resonance lies below its quasistatic prediction. To the best of our knowledge, these coefficient representations and sign results are new even for a single-layer spherical dimer \cite{AFLYZQAM19,FA_SAM_2022}.
Together with the monopole asymptotics, the dipole expansion yields point-scatterer approximations for both monopole- and dipole-coupled resonant modes (see Theorem \ref{dimer_mono_dipole}).  
This work clarifies how short- and long-range interactions jointly govern collective mode splitting in Matryoshka-type resonator clusters, and provides a mathematical  foundation for designing metamaterials to shape complex wave patterns at subwavelength scales.



The remainder of this paper is organized as follows. Section \ref{section2} introduces the acoustic scattering problem and the geometric configuration of Matryoshka-type resonator clusters. Section \ref{section3} develops the variational formulation and introduces the generalized capacitance tensor, establishing its main structural properties and deriving the asymptotic characterization of the subwavelength resonances. Section \ref{MSmonopolar} investigates the resonant modes and the scattering behavior, including the modal decomposition of the total field and the far-field approximation. Section \ref{section5} is devoted to point-scatterer approximations, with particular emphasis on symmetric dimeric Matryoshka-type resonators.  Section \ref{sec6} presents numerical examples illustrating the theoretical results. Some concluding remarks are made in Section \ref{sec7}.

\section{Subwavelength resonances of a cluster of Matryoshka-type metamaterials}\label{section2}
\subsection{Problem setting}
\begin{figure}[htbp]
	\centering
	\includegraphics[scale=0.57]{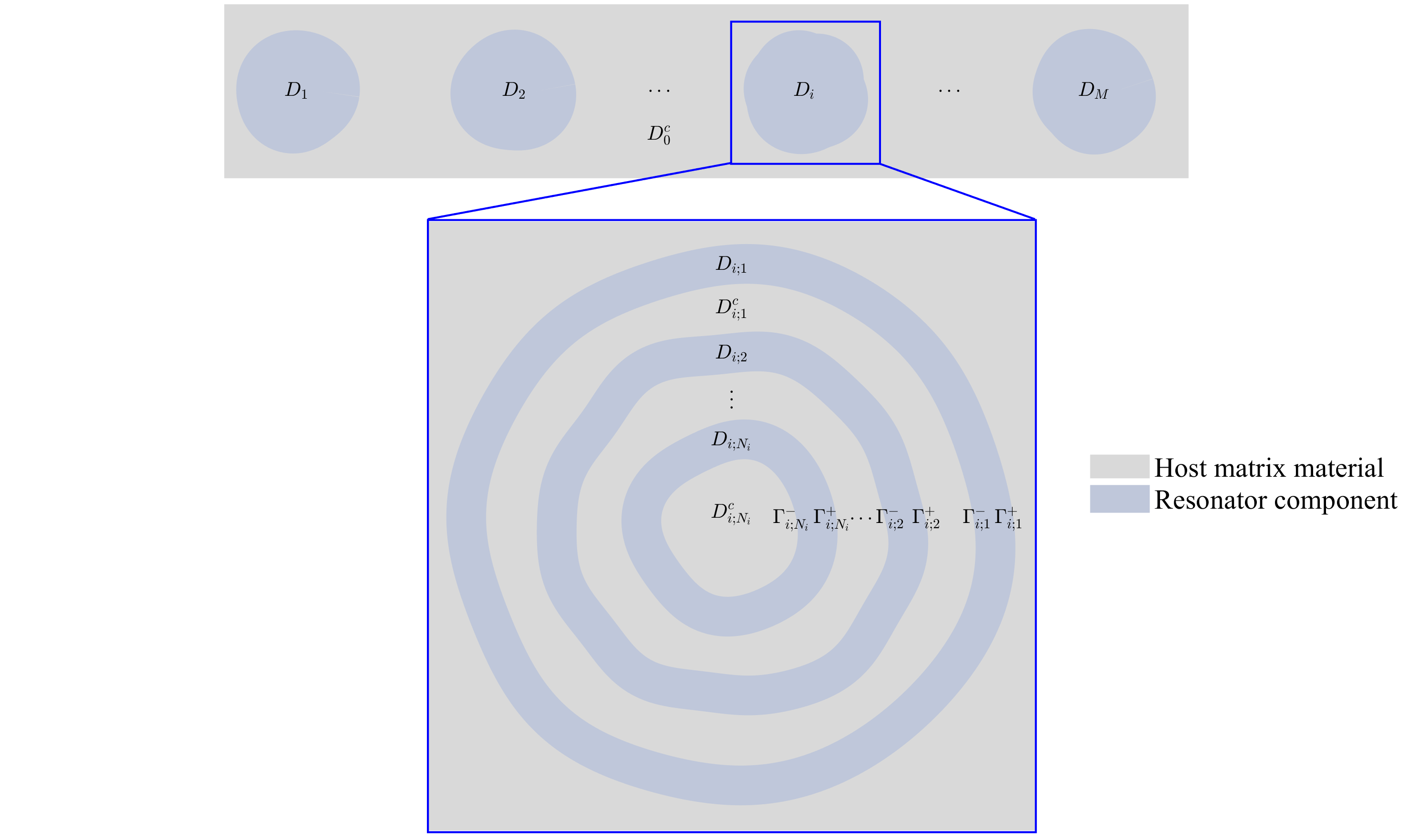}
	\caption{Schematic illustration of a cluster of Matryoshka-type resonators.}\label{MLHCGS}
\end{figure}

We consider the subwavelength resonant acoustic scattering by a cluster of Matryoshka-type metamaterials in three dimensions. Each Matryoshka-type metamaterial may contain a different number of layers and is assumed to consist of two types of materials: a host matrix material and a resonator component. Figure \ref{MLHCGS} presents one illustrative example in which the Matryoshka-type resonators are arranged along a straight line.
 
 More specifically, we write 
\[
D_{i} = \bigcup_{j=1}^{N_i}D_{i;j},\; i=1,2,\ldots,M,
\]
to denote the $i$-th Matryoshka-type resonator with an $N_i$-layer nested geometry, where $D_{i;j}$ is the  doubly-connected bounded domain lying between the interior boundary $\Gamma_{i;j}^{-}$ and the exterior boundary $\Gamma_{i;j}^{+}$, with $\Gamma_{i;j}^{\pm} \in C^{1,\eta}\, (0<\eta<1)$ for  $1\leq i\leq M$ and $1\leq j\leq N_{i}$. For any fixed $1\leq i\leq M$, each $\Gamma_{i;j}^{-}$ encloses $\Gamma_{i;j+1}^{+}$, $1\leq j\leq N_i-1$.
Denote by $D^{c}_{i;j}$ the host region between the boundaries $\Gamma_{i;j}^{-}$ and $\Gamma_{i;j+1}^{+}$, for  $1\leq i\leq M$ and $1\leq j\leq N_{i}-1$. All resonator shells and  host regions are connected, and distinct interfaces are separated by positive distances. Let  $D_{i;N_i}^{c}$ be the bounded domain enclosed by $\Gamma_{i;N_i}^{-}$, and let $D_{i;0}^{c}$ be the unbounded domain exterior to $\Gamma_{i;1}^{+}$.  Denote by
\[
D_0^c = \bigcap_{i=1}^{M} D_{i;0}^{c}
\]
the unbounded domain exterior to the cluster, with boundary $\Gamma_{1}^{+}:= \bigcup_{i=1}^{M}\Gamma_{i;1}^{+}$. We assume that the bounded domains enclosed by the outermost boundaries $\Gamma_{i;1}^{+}$ are pairwise disjoint.

Accordingly, the cluster of Matryoshka-type resonators and the host matrix are given, respectively, by
\begin{equation}\label{resandhost}
\mathbf{D} = \bigcup_{i=1}^{M}\bigcup_{j=1}^{N_i}D_{i;j} \;\mbox{ and }\; \RR^3\setminus\overline{\mathbf{D}} = \(\bigcup_{i=1}^{M}\bigcup_{j=1}^{N_i} D^{c}_{i;j}\) \bigcup D_0^{c}.
\end{equation}
We denote by
$
\mathbf{N} = \sum_{i=1}^{M}N_i
$
the total number of resonator components.  

The previously described Matryoshka-type geometry is characterized by piecewise constant material parameters, namely the density $\rho(x)$ and bulk modulus $\kappa(x)$, given by
 \begin{equation}\label{nestedcomplement}
 \rho(x)
 =\left\{
 \begin{array}{ll}
 \rho_\rmr, & x\in \mathbf{D},\\
 \rho, & x\in \mathbb{R}^3\setminus \overline{\mathbf{D}},
 \end{array}
 \right.\;\; \mbox{ and }\;\;\kappa(x)
 =\left\{
 \begin{array}{ll}
 \kappa_\rmr, &x\in \mathbf{D},\\
 \kappa, & x\in \mathbb{R}^3\setminus \overline{\mathbf{D}}.
 \end{array}
 \right.
 \end{equation}
The wave speeds and wavenumbers in the resonators and the host matrix, respectively, are given by
\begin{equation}\label{auxiliaryparameters}
v_\rmr=\sqrt{\frac{\kappa_\rmr}{\rho_\rmr}}, \quad v=\sqrt{\frac{\kappa}{\rho}}, \quad k_\rmr =\frac{\omega}{v_\rmr}, \quad k=\frac{\omega}{v}.
\end{equation}
We also introduce two dimensionless contrast parameters:
\begin{equation}\label{contrastparameter}
\delta=\frac{\rho_\rmr}{\rho}, \,\, \tau= \frac{k_\rmr }{k}= \frac{v}{v_\rmr} =\sqrt{\frac{\rho_\rmr \kappa}{\rho \kappa_\rmr}}.
\end{equation}
We assume that  $v = O(1)$, $v_\rmr = O(1)$,  and $\tau = O(1)$; meanwhile $\delta \ll 1.$
This high-contrast regime gives rise to subwavelength resonances and forms the basis of our subsequent analysis.
 
The scattering of a time-harmonic acoustic wave by the cluster of Matryoshka-type metamaterials \eqref{resandhost}--\eqref{contrastparameter} is governed by the following Helmholtz system:
\begin{equation} \label{main_equation}
\begin{cases}
\ds\Delta u  + \frac{\omega^2}{v^2} u = 0 & \text{in  } \RR^3\setminus \overline{\mathbf{D}}, \\
\ds\Delta u  + \frac{\omega^2}{v_\rmr^2} u  = 0 & \text{in  } \mathbf{D}, \\
\nm
\ds u|_+ - u|_- = 0 & \text{on } \Gamma_{i;j}^{\pm}, \;1\leq i\leq M,  1\leq j\leq N_{i},\\
\nm
\ds \delta \ddp{u}{\nu}|_+ =  \ddp{u}{\nu}|_-  & \text{on }\Gamma_{i;j}^{+},\;1\leq i\leq M,  1\leq j\leq N_{i}, \\
\nm
\ds  \ddp{u}{\nu}|_+  =\delta \ddp{u}{\nu}|_-  & \text{on }\Gamma_{i;j}^{-},\;1\leq i\leq M,  1\leq j\leq N_{i}, \\
\nm
\ds u^{\textup{s}} := u - u^{\textup{in}} &  \mbox{satisfies the Sommerfeld radiation condition,}
\end{cases}
\end{equation}
where $u^{\textup{in}}$ is the incident wave, $\nu$ denotes the outward unit normal on $\Gamma_{i;j}^\pm$, and the subscripts $|_{\pm}$ denote the limits from outside and inside the domain enclosed by the boundary $\Gamma_{i;j}^\pm$, respectively. 
 
 We next define subwavelength resonant frequencies and resonant modes (cf. \cite{ABSCDE_ARMA2024,AD_SIIS2023}) of the system \eqref{main_equation}  in the high contrast regime $\delta\ll 1$.
 
 \begin{defn}\label{defn:resonance}
 	Given $\delta>0$, a \emph{subwavelength resonant frequency} (or \emph{eigenfrequency}) is a complex number $\omega=\omega(\delta)\in\mathbb{C}$ such that $\omega(\delta)\to 0$ as $\delta\to 0$, and such that, when $u^{\textup{in}}=0$, system \eqref{main_equation} admits a nontrivial solution. Such a solution is called an \emph{associated resonant mode} (or \emph{eigenmode}).
 \end{defn}

It is well known that the subwavelength resonant frequencies will be symmetric about the imaginary axis.

\begin{lem}[see \cite{dyatlov2019mathematical}] \label{symmetric_res}
	The set of subwavelength resonant frequencies is symmetric about the imaginary axis. That is, if $\omega\in \mathbb{C}$ is a subwavelength resonant frequency, then $-\overline{\omega}$ is also a subwavelength resonant frequency with the same multiplicity.
\end{lem}
The existence of subwavelength resonant frequencies is given in the following lemma, which was proved in \cite{DKLLZ_MLHC, AFGLZ_AIHPCAN} by using the generalized Rouch\'e theorem \cite{AK_book2018,ADH_PAA2024}.
Based on Lemma \ref{symmetric_res}, we will subsequently state results only for the subwavelength resonant frequencies with positive real parts.
Denote by $\omega_n^\pm$  the subwavelength resonant frequencies for $n=1,2,\ldots,\mathbf{N}$ with $\operatorname{Re}(\omega_n^+) > 0$ and $\omega_n^- = -\overline{\omega_n^+}$.

\begin{lem}\label{thmres}
	For sufficiently small $\delta>0$, a system with $\mathbf{N}$ resonator components possesses $\mathbf{N}$  subwavelength resonant frequencies $\omega^+_{1}(\delta),\omega^+_{2}(\delta),\dots,\omega^+_{\mathbf{N}}(\delta)$ with positive real parts, up to multiplicity.
\end{lem}

 \subsection{Layer potentials}\label{subsec22}
 
We employ layer potentials to represent the solution to the scattering problem \eqref{main_equation}. In this subsection, we briefly introduce the layer potential operators and their associated properties (cf. \cite{AK_book2018,AD_book2024}).

 Let $G_k$ be the fundamental solution to $ \Delta+k^2$ in $\mathbb{R}^3$, which is given by
 \begin{equation}\label{fundamentalk}
 G_k(x)= - \frac{\e^{\i k|x|}}{4 \pi|x|}.
 \end{equation}
 Let $\Omega$ be a bounded domain with a $C^{1,\eta}\, (0<\eta<1)$ boundary $\Gamma$. The single-layer potential $\mathcal{S}_{\Gamma}^{k}$ and the  double-layer potential $\mathcal{D}_{\Gamma}^{k}$ associated with $G_k$ can be defined by, respectively,
 \begin{equation}\label{eq:sh}
 \mathcal{S}_{{\Gamma}}^{k} [\phi](x) =  \int_{{\Gamma}} G_k(x- y) \phi(y) ~\mathrm{d}\sigma(y),  \quad x \in  \mathbb{R}^3,
 \end{equation}
  \begin{equation}\label{eq:Dh}
 \mathcal{D}_{{\Gamma}}^{k} [\phi](x) =  \int_{{\Gamma}} \frac{\p G_k(x-y)}{\p \nu_y} \phi(y) ~\mathrm{d}\sigma(y),  \quad x \in  \mathbb{R}^3\setminus\Gamma,
 \end{equation}
 where $\phi\in L^2(\Gamma)$ is the density function. The following jump relations hold on the surface:
 \begin{equation} \label{singlejumpk}
 \frac{\p}{\p\nu}\Scal^k_{\Gamma} [\phi] \Big|_{\pm} = \(\pm \frac{1}{2}I+
 \Kcal_{{\Gamma}}^{k,*}\)[\phi] \quad \mbox{on } {\Gamma},
 \end{equation}
 \begin{equation} \label{doublejumpk}
 \Dcal^k_{\Gamma} [\phi] \Big|_{\pm} = \(\mp \frac{1}{2}I+
 \Kcal_{{\Gamma}}^{k}\)[\phi] \quad \mbox{on } {\Gamma},
 \end{equation}
 where  $\Kcal_{\Gamma}^{k,*}$ is the adjoint operator of $\Kcal_{\Gamma}^{k}$, known as the Neumann--Poincar\'e (NP) operator, defined by
 \begin{equation}\label{NPH}
  \Kcal_{\Gamma}^{k,*}[\phi]
 (x) = \mbox{p.v.}\;\int_{{\Gamma}}\frac{\p G_k(x-y)}{\p \nu_x}\phi(y)~\mathrm{d} \sigma(y),\quad x \in  \Gamma.
 \end{equation}
 Here p.v. stands for the Cauchy principal value. In what follows, we denote by $\Scal_{\Gamma}$, $\Dcal_{\Gamma}$, $\Kcal_{\Gamma}$ and $\Kcal_{\Gamma}^{*}$  the layer potentials associated to the 
 Laplace operator on $\Omega$. 	It is well known that $-\mathcal{S}_{\Gamma}:
 L^2(\Gamma) \rightarrow L^2(\Gamma)$ is positive and self-adjoint,  and the double-layer potential $\mathcal{D}_{\Gamma}$ satisfies (cf. \cite{AK_book2018})
 \begin{equation}\label{0105}
 \mathcal{D}_{\Gamma}[1](x) =\begin{cases} 
 0,& \mbox{ for } x\in \RR^3\setminus\overline{\Omega},\\
 1,& \mbox{ for } x\in {\Omega},
 \end{cases} \;\mbox{ and } \mathcal{K}_{\Gamma}[1](x) = \frac{1}{2} \mbox{ for } x\in \Gamma.
 \end{equation}
 
Since we are interested in low-frequency regime, we next recall the asymptotic expansion as $k\to 0$ \cite{AFGLZ_AIHPCAN}:
 \begin{equation} \label{series-s}
 \mathcal{S}_{\Gamma}^{k}=  \mathcal{S}_{\Gamma} + \sum_{j=1}^{\infty} k^j \mathcal{S}_{\Gamma, j},
 \end{equation}
 where
 \[
 \mathcal{S}_{\Gamma, j} [\phi](x) = - \frac{\i}{4 \pi} \int_{\Gamma} \frac{ (\i |x-y|)^{j-1}}{j! } \phi(y)~\d\sigma(y).
 \]
 In particular, we have
 \begin{equation}\label{single1}
 \mathcal{S}_{\Gamma, 1} [\phi](x) = - \frac{\i}{4 \pi}  \int_{\Gamma}  \phi(y)~\d\sigma(y).
 \end{equation}
 Similarly, the NP operator $\mathcal{K}_{\Gamma}^{k, *}$ admits the expansion
 \begin{equation} \label{series_K}
 \mathcal{K}_{\Gamma}^{k,*}  = \mathcal{K}_\Gamma^* + \sum_{j=1}^{\infty} k^j \mathcal{K}^*_{\Gamma, j},
 \end{equation}
 where
 \[
  \mathcal{K}^*_{\Gamma, j}[\phi](x) =
 - \frac{\i^j (j-1)}{4 \pi j!} \int_{\Gamma} |x-y|^{j-3} (x-y)\cdot\nu(x) \phi(y) ~\d\sigma(y).
 \]

 \begin{lem}[see \cite{AK_book2018}]
 	The operator norms
 	$\| \mathcal{S}_{\Gamma, j} \|_{
 		\mathcal{B}(L^2(\Gamma), H^1(\Gamma))}$
 	and $\| \mathcal{K}^*_{\Gamma, j} \|_{ \mathcal{B}(L^2(\Gamma))}$
 	are uniformly bounded with respect to $j$. Moreover, the series in \eqref{series-s} and \eqref{series_K} are convergent in
 	$\mathcal{B}(L^2(\Gamma), H^1(\Gamma))$ and $\mathcal{B}(L^2(\Gamma),L^2(\Gamma))$, respectively.
 \end{lem}

\section{Variational characterization and capacitance asymptotics}
	\label{section3}

In this section, we establish a variational characterization of the subwavelength resonances of the acoustic scattering problem \eqref{main_equation} in the cluster of Matryoshka-type resonators $\mathbf{D} = \bigcup_{i=1}^{M}\bigcup_{j=1}^{N_i}D_{i;j}$, by means of the associated Dirichlet-to-Neumann map developed in \cite{FA_JMPA2024,FCA_SIAP2023,DKZJLMS}. 

To this end, we first introduce matrix-type layer potential operators to characterize the long- and short-range couplings, respectively.
Let $$\mathbf L^2(\Gamma_1^+):=L^2(\Gamma_{1;1}^{+})\times L^2(\Gamma_{2;1}^{+})\times\cdots\times L^2(\Gamma_{M;1}^{+}).$$  
The long-range coupled (LRC) single- and double-layer potential operators
\[
\mathbb{S}_{\Gamma_1^{+}}^{k}\;\mbox{ and }\;\mathbb{K}_{\Gamma_1^{+}}^{k,*}: \mathbf L^2(\Gamma_1^+) \to \mathbf L^2(\Gamma_1^+),
\]
which describe the interactions among the Matryoshka-type resonators in the cluster, are defined, respectively, by
\begin{equation}\label{SKGamma1}
\mathbb{S}_{\Gamma_1^{+}}^{k}:=\(\mathcal{S}_{\Gamma_{i;1}^{+},\Gamma_{p;1}^{+}}^{k}\)_{1\leq i,p\leq M}\;\mbox{ and }\; \mathbb{K}_{{\Gamma_1^+}}^{k,*}: =\(\mathcal{K}_{\Gamma_{i;1}^{+},\Gamma_{p;1}^{+}}^{k,*}\)_{1\leq i,p\leq M}.
\end{equation}
For $1\leq i\leq M \mbox{ and } 1\leq j \leq N_i-1$, the short-range coupled (SRC) single- and double-layer potential operators
\[
\mathbb{S}_{i;j,j+1}^k\;\mbox{ and }\;\mathbb{K}_{i;j,j+1}^{k,*}:L^2(\Gamma_{i;j}^{-})\times L^2(\Gamma_{i;j+1}^{+})\to L^2(\Gamma_{i;j}^{-})\times L^2(\Gamma_{i;j+1}^{+}),
\] 
which describe the interaction between the $j$-th layer $D_{i;j}$  and the $(j+1)$-th layer $D_{i;j+1}$ of the $i$-th Matryoshka-type resonator $D_i$, are defined, respectively, by
\begin{equation}\label{SDlayermatrix}
\mathbb{S}_{i;j,j+1}^k := \begin{pmatrix}
\ds\mathcal{S}_{{\Gamma_{i;j}^{-}}}^{k}  & \ds \mathcal{S}_{{\Gamma_{i;j}^{-},\Gamma_{i;j+1}^{+}}}^{k} \\
\nm 
\ds \mathcal{S}_{{\Gamma_{i;j+1}^{+},\Gamma_{i;j}^{-}}}^{k}  & \ds \mathcal{S}_{{\Gamma_{i;j+1}^{+}}}^{k}
\end{pmatrix} 
\;\mbox{ and }\; 
\mathbb{K}^{k,*}_{i;j,j+1} = \begin{pmatrix}
-\mathcal{K}_{{\Gamma_{i;j}^{-}}}^{k,*}  & -\mathcal{K}_{{\Gamma_{i;j}^{-},\Gamma_{i;j+1}^{+}}}^{k,*} \\
\nm 
\mathcal{K}_{{\Gamma_{i;j+1}^{+},\Gamma_{i;j}^{-}}}^{k,*}  & \mathcal{K}_{{\Gamma_{i;j+1}^{+}}}^{k,*}
\end{pmatrix}.
\end{equation}
 Here, for two boundaries $\Gamma_i$ and $\Gamma_j$, we introduced the operators $\mathcal{S}^{k}_{\Gamma_{i},\Gamma_{j}}$ and $\mathcal{K}_{\Gamma_{i},\Gamma_{j}}^{k, *}:L^2(\Gamma_{j})\to L^2(\Gamma_i)$ by
\begin{equation}\label{SKGiGj}
\mathcal{S}^{k}_{\Gamma_{i},\Gamma_{j}}[\varphi] = \mathcal{S}^{k}_{\Gamma_{j}}[\varphi] \big|_{\Gamma_i}\;\mbox{ and }\; \mathcal{K}_{\Gamma_{i},\Gamma_{j}}^{k, *}[\varphi] = \ddp{}{\nu}\mathcal{S}^{k}_{\Gamma_{j}}[\varphi]\big|_{\Gamma_i}, \mbox{ for } \varphi\in L^2(\Gamma_{j}).
\end{equation}
Moreover, we also introduce the $L^2$-adjoint operator of $\mathcal{K}_{\Gamma_{i},\Gamma_{j}}^{k, *}$, $\mathcal{K}_{\Gamma_{j},\Gamma_{i}}^{k}:L^2(\Gamma_{i})\to L^2(\Gamma_j)$, defined by
\begin{equation}\label{Kji}
\mathcal{K}_{\Gamma_{j},\Gamma_{i}}^{k}[\varphi] = \mathcal{D}^{k}_{\Gamma_{i}}[\varphi] \big|_{\Gamma_j}, \mbox{ for } \varphi\in L^2(\Gamma_{i}).
\end{equation}
When $i=j$ in \eqref{SKGiGj} and \eqref{Kji},  we use the notation $\mathcal{S}^{k}_{\Gamma_{i}}: = \mathcal{S}^{k}_{\Gamma_{i},\Gamma_{i}}$, $\mathcal{K}^{k,*}_{\Gamma_{i}}: = \mathcal{K}^{k,*}_{\Gamma_{i},\Gamma_{i}}$ and $\mathcal{K}^{k}_{\Gamma_{i}}: = \mathcal{K}^{k}_{\Gamma_{i},\Gamma_{i}}$ to denote the single-layer potential \eqref{eq:sh}  and  the NP operators \eqref{doublejumpk} and \eqref{NPH} on the boundary $\Gamma_{i}$, respectively.

\subsection{Dirichlet-to-Neumann map}\label{D2Nmap}

The following lemma provides an integral representation for the solution to exterior Dirichlet  problems on $\RR^3\setminus \overline{\mathbf{D}}$.

\begin{lem}\label{def:DTN}
	Assume that $k$ is chosen such that the LRC and SRC single-layer potential operators $\mathbb{S}_{\Gamma_1^{+}}^{k}$, and $\mathbb{S}_{i;j,j+1}^k$ for	$1\leq i\leq M \mbox{ and } 1\leq j \leq N_i-1,$ defined in \eqref{SKGamma1} and \eqref{SDlayermatrix}, respectively, and $\mathcal{S}_{\Gamma_{i;N_i}^{-}}^{k}: L^2(\Gamma_{i;N_i}^{-})\to L^2(\Gamma_{i;N_i}^{-})$ for $1\leq i\leq M$, are invertible. Then, for any vectors $\bm{f}_i^\pm =(f_{i;j}^{\pm})_{1\leq j\leq N_i}$, $1\leq i\leq M$, with $f_{i;j}^{\pm}\in L^2(\Gamma_{i;j}^\pm)$ denoting the Dirichlet boundary data on $\Gamma_{i;j}^{\pm}$, there exists a unique solution  $v_{f}\in H_{loc}^{1}(\RR^3)$ to the exterior problem
	\begin{equation} \label{exterior_problem}
	\begin{cases}
	\ds\Delta v_f + k^2 v_f = 0 & \text{in  } \RR^3\setminus \overline{\mathbf{D}}, \\
	\nm
	\ds  {v_f}|_{\Gamma_{i;j}^{\pm}}   = f_{i;j}^{\pm} &  \text{for } 1\leq i\leq M,\;1\leq j \leq N_i, \\
	\nm
	\ds v_f &  \mbox{satisfies the Sommerfeld radiation condition.}
	\end{cases}
	\end{equation}
	Furthermore,  the solution $v_f$ admits the representation
	\begin{equation}
	\label{ext_prob_solu}
	v_f = \begin{cases}
	\ds \sum_{i=1}^M\mathcal{S}_{\Gamma_{i;1}^{+}}^{k} [\vartheta_{i;1}^{+}](x), & x\in D_0^{c}, \\
	\nm
	\ds  \mathcal{S}_{{\Gamma_{i;j}^{-}}}^{k} [\xi_{i;j}^{-}](x)+\mathcal{S}_{{\Gamma_{i;j+1}^{+}}}^{k} [\vartheta_{i;j+1}^{+}](x), & x\in D_{i;j}^{c},\quad 1\leq i\leq M,\; 1\leq j \leq N_i-1, \\
	\nm
	\ds \mathcal{S}_{{\Gamma_{i;N_i}^{-}}}^{k} [\xi_{i;N_i}^{-}](x), & x\in D_{i;N_i}^c, \quad 1\leq i\leq M,\\
	\end{cases}
	\end{equation}
	where 
$
	\bm\vartheta_1^+ = (\mathbb{S}_{\Gamma_1^{+}}^{k})^{-1}[\mathbf{f}_1^+],
$
	with $\bm\vartheta_1^+ = (\vartheta_{1;1}^{+},\vartheta_{2;1}^{+},\ldots,\vartheta_{M;1}^{+})^T$ and $\mathbf{f}_1^+ = (f_{1;1}^{+},f_{2;1}^{+},\ldots,f_{M;1}^{+})^T$,
	 $\xi_{i;N_i}^{-} = (\mathcal{S}_{{\Gamma_{i;N_i}^{-}}}^{k})^{-1} [f_{i;N_i}^{-} 
	]$ for $1\leq i\leq M$, and $\xi_{i;j}^{-}$, $\vartheta_{i;j+1}^{+}$ for $1\leq i\leq M$ and $1\leq j \leq N_i-1,$ are determined by
	\begin{equation}
	\label{ajbj}
	\begin{pmatrix}
	\xi_{i;j}^{-}\\
	\nm
	\vartheta_{i;j+1}^{+}
	\end{pmatrix} = (\mathbb{S}_{i;j,j+1}^k)^{-1}
	\begin{pmatrix}
	f_{i;j}^{-}\\
	\nm
	f_{i;j+1}^{+}
	\end{pmatrix}.
	\end{equation}
\end{lem}
\begin{proof}[\bf Proof]
	 The solution $v_f$ to \eqref{exterior_problem} admits the representation \eqref{ext_prob_solu}. By using the notation \eqref{SKGiGj}, the Dirichlet boundary conditions of \eqref{exterior_problem} and the assumed invertibility of these operators, we have that $\bm\vartheta_1^+ = (\mathbb{S}_{\Gamma_1^{+}}^{k})^{-1}[\mathbf{f}_1^+]$, $\xi_{i;j}^{-}$, $\vartheta_{i;j+1}^{+}$ for $1\leq i\leq M$ and $1\leq j \leq N_i-1,$ are determined by \eqref{ajbj}.
\end{proof}

\begin{defn}
	Let $k\in\mathbb C$ be such that the operators $\mathbb{S}_{\Gamma_1^{+}}^{k}$,	$\mathcal{S}_{\Gamma_{i;N_i}^{-}}^{k}$ for $1\leq i\leq M$, and	$\mathbb{S}_{i;j,j+1}^k$ for $1\leq i\leq M$ and $1\leq j\leq N_i-1$, are invertible.	The Dirichlet-to-Neumann (DtN) map with wave number $k$ is defined by
	\begin{equation}
	\label{DtN_map}
	\mathcal{T}^{k}[f_{i;j}^{\pm}]=
	\frac{\partial v_f}{\partial \nu}|_{\Gamma_{i;j}^{\pm}},\; \mbox{ for } 1\leq i\leq M \mbox{ and  }1\leq j\leq N_i,
	\end{equation}
	where $v_f$ is the unique solution to \eqref{exterior_problem}.
\end{defn}


We next give the representation of the DtN map $\mathcal{T}^{k}$ based on layer potentials in the following proposition.

\begin{prop} \label{prop:DTN}
For any $  f_{i;j}^{\pm}\in L^2(\Gamma_{i;j}^\pm)$ with $1\leq i\leq M$ and $1\leq j \leq N_i$, the Dirichlet-to-Neumann map $\mathcal{T}^{k}$ defined in \eqref{DtN_map} admits the following representation:  
\begin{equation}\label{Tki}
\mathcal{T}^{k}[f_{i;1}^{+}] = \bm{e}_i^T\(\frac{1}{2}\mathbb{I}_M+\mathbb{K}_{{\Gamma_1^+}}^{k,*}\)(\mathbb{S}_{\Gamma_1^+}^{k})^{-1} [\mathbf{f}_1^+], \mbox{ for }1\leq i\leq M,
\end{equation}
\begin{equation}\label{Tkijjp1}
\begin{aligned}
\begin{pmatrix}
\mathcal{T}^{k}[f_{i;j}^{-}]\\
\nm
\mathcal{T}^{k}[f_{i;j+1}^{+}]
\end{pmatrix}= \begin{pmatrix}
-I  & 0 \\
\nm 
0  & I
\end{pmatrix}\(\frac{1}{2}\mathbb{I}_2+\mathbb{K}^{k,*}_{i;j,j+1}\)(\mathbb{S}^{k}_{i;j,j+1})^{-1}
\begin{pmatrix}
f_{i;j}^{-}\\
\nm
f_{i;j+1}^{+}
\end{pmatrix}, \mbox{ for }1\leq i\leq M \mbox{ and } 1\leq j\leq N_i-1,
\end{aligned}
\end{equation}
and 
\begin{equation}\label{TkNi}
\mathcal{T}^{k}[f_{i;N_i}^{-}] = \(-\frac{I}{2}+\mathcal{K}_{{\Gamma_{i;N_i}^{-}}}^{k,*}\) (\mathcal{S}_{{\Gamma_{i;N_i}^{-}}}^{k})^{-1} [f_{i;N_i}^{-}], \mbox{ for }1\leq i\leq M,
\end{equation}
where $\mathbb{I}_M:=\(I\delta_{i,p}\)_{1\leq i,p\leq M}$,
$\bm{e}_i:=(0,\ldots,0,1,0,\ldots,0)^T$ is the $M$-dimensional vector with the $i$-th entrance being one.
\end{prop}

\begin{proof}[\bf Proof]
From \eqref{ext_prob_solu}--\eqref{DtN_map},  we have that for $i=1,2,\ldots,M$ and $j=1,2,\ldots,N_i-1$,
\[
\begin{aligned}
\begin{pmatrix}
\mathcal{T}^{k}[f_{i;j}^{-}]\\
\nm
\mathcal{T}^{k}[f_{i;j+1}^{+}]
\end{pmatrix} &= \begin{pmatrix}
-\frac{I}{2}+\mathcal{K}_{{\Gamma_{i;j}^{-}}}^{k,*}  & \mathcal{K}_{{\Gamma_{i;j}^{-},\Gamma_{i;j+1}^{+}}}^{k,*} \\
\nm 
\mathcal{K}_{{\Gamma_{i;j+1}^{+},\Gamma_{i;j}^{-}}}^{k,*}  & \frac{I}{2}+\mathcal{K}_{{\Gamma_{i;j+1}^{+}}}^{k,*}
\end{pmatrix}
\begin{pmatrix}
\xi_{i;j}^{-}\\
\nm
\vartheta_{i;j+1}^{+}
\end{pmatrix}\\
& = \begin{pmatrix}
-\frac{I}{2}+\mathcal{K}_{{\Gamma_{i;j}^{-}}}^{k,*}  & \mathcal{K}_{{\Gamma_{i;j}^{-},\Gamma_{i;j+1}^{+}}}^{k,*} \\
\nm 
\mathcal{K}_{{\Gamma_{i;j+1}^+,\Gamma_{i;j}^{-}}}^{k,*}  & \frac{I}{2}+\mathcal{K}_{{\Gamma_{i;j+1}^{+}}}^{k,*}
\end{pmatrix}
(\mathbb{S}_{i;j,j+1}^k)^{-1}
\begin{pmatrix}
f_{i;j}^{-}\\
\nm
f_{i;j+1}^{+}
\end{pmatrix}.
\end{aligned}
\]
Moreover, we have 
\[
\mathcal{T}^{k}[f_{i;1}^{+}] = \bm{e}_i^T\(\frac{1}{2}\mathbb{I}_M+\mathbb{K}_{{\Gamma_1^+}}^{k,*}\)(\mathbb{S}_{\Gamma_1^+}^{k})^{-1} [\mathbf{f}_1^+],
\]
and
\[
\mathcal{T}^{k}[f_{i;N_i}^{-}] = \(-\frac{I}{2}+\mathcal{K}_{{\Gamma_{i;N_i}^{-}}}^{k,*}\) (\mathcal{S}_{{\Gamma_{i;N_i}^{-}}}^{k})^{-1} [f_{i;N_i}^{-}].
\]
The proof is complete.
\end{proof}

 In what follows, we abbreviate  $ \mathbb{S}_{\Gamma_1^{+}}:= \mathbb{S}_{\Gamma_1^{+}}^{0}$, $\mathbb{S}_{i;j,j+1}: = \mathbb{S}_{i;j,j+1}^0$, $\mathbb{K}_{{\Gamma_1^+}}^{*}: =\mathbb{K}_{{\Gamma_1^+}}^{0,*}$ and $\mathbb{K}^{*}_{i;j,j+1} := \mathbb{K}_{i;j,j+1}^{0,*}$ when $k=0$ in \eqref{SKGamma1} and \eqref{SDlayermatrix}, respectively.
 By interchanging the order of integration, we can obtain that the adjoint operators of $\mathbb{K}_{{\Gamma_1^+}}^{*}$ and $\mathbb{K}^*_{i;j,j+1}$, $\mathbb{K}_{{\Gamma_1^+}}$ and $\mathbb{K}_{i;j,j+1}$, are given by, respectively,
\[
\mathbb{K}_{{\Gamma_1^+}}: = \(\mathcal{K}_{\Gamma_{i;1}^{+},\Gamma_{p;1}^{+}}\)_{1\leq i,p\leq M} \mbox{ and } \mathbb{K}_{i;j,j+1} = \begin{pmatrix}
-\mathcal{K}_{{\Gamma_{i;j}^-}}  & \mathcal{K}_{{\Gamma_{i;j}^-,\Gamma_{i;j+1}^+}} \\
\nm 
-\mathcal{K}_{{\Gamma_{i;j+1}^+,\Gamma_{i;j}^-}}  & \mathcal{K}_{{\Gamma_{i;j+1}^+}}
\end{pmatrix}.
\]

We next state some properties of these operators (cf. \cite{AK_book2018,KZDF_JCP2024}), which will be useful in the following.
\begin{lem}\label{SKKS}
The following statements hold:
\begin{enumerate}
\item[\rm{(i)}] The operators $
-\mathbb{S}_{\Gamma_1^{+}}: \mathbf L^2(\Gamma_1^+) \to \mathbf L^2(\Gamma_1^+)$ and 
$
-\mathbb{S}_{i;j,j+1}:L^2(\Gamma_{i;j}^{-})\times L^2(\Gamma_{i;j+1}^{+})\to L^2(\Gamma_{i;j}^{-})\times L^2(\Gamma_{i;j+1}^{+})
$, 
for $1\leq i\leq M \mbox{ and } 1\leq j \leq N_i-1,$ are positive and self-adjoint;
\item [\rm{(ii)}]  For any constant vector $\bm a\in \mathbf L^2(\Gamma_1^+)$ and $\bm b = (b_1,b_2)^T\in L^2(\Gamma_{i;j}^{-})\times L^2(\Gamma_{i;j+1}^{+})$, we have
\begin{equation}
\mathbb{K}_{{\Gamma_1^+}}[\bm a] = \frac{1}{2}\bm a \; \mbox{ and }\; \(\frac{1}{2}\mathbb{I}_2+\mathbb{K}_{i;j,j+1}\)[\bm b]  = \begin{pmatrix} 
	0\\
	\nm
	b_2-b_1
	\end{pmatrix};
\end{equation}
\item [\rm{(iii)}] The following Calder\'on-type identities hold:
\begin{equation}
\mathbb{S}_{\Gamma_1^{+}} \mathbb{K}^{*}_{\Gamma_1^{+}} = \mathbb{K}_{\Gamma_1^{+}}\mathbb{S}_{\Gamma_1^{+}} \;\mbox{ and }\;  \mathbb{S}_{i;j,j+1} \mathbb{K}^*_{i;j,j+1} = \mathbb{K}_{i;j,j+1}\mathbb{S}_{i;j,j+1},
\end{equation}
for $1\leq i\leq M \mbox{ and } 1\leq j \leq N_i-1$.
\end{enumerate}
 \end{lem}
 
For later use, we introduce  the capacity $\textup{Cap}(D_{i;j}^{c})$ of $D_{i;j}^{c}$ for $1\leq i\leq M$ and $1\leq j\leq N_i-1$. To this end, we let
\[
e_1=(1,0)^T, \;e_2 = (0,1)^T\in L^2(\Gamma_{i;j}^{-})\times L^2(\Gamma_{i;j+1}^{+}).
\] 
\begin{defn}\label{defncap} 
	The capacity $\textup{Cap}(D_{i;j}^{c})$ of $D_{i;j}^{c}$, for $1\leq i\leq M$ and $1\leq j\leq N_i-1$, which characterizes the SRC interaction between the $j$-th layer $D_{i;j}$  and $(j+1)$-th layer $D_{i;j+1}$ of $i$-th Matryoshka-type resonator $D_i$,   is defined by
	\begin{equation}\label{capD'j}
	\textup{Cap}(D_{i;j}^{c}) := \( -\mathbb{S}_{i;j,j+1}^{-1} [e_2],e_2 \)_{L^2(\Gamma_{i;j}^{-})\times L^2(\Gamma_{i;j+1}^{+})}.
	\end{equation}
	Moreover, the capacitance coefficients $\textup{Cap}(\mathbf{D})^{(\mathrm{L})}_{i,p}$, which characterize the LRC interaction between the $i$-th and $p$-th Matryoshka-type resonators $D_i$ and $D_p$ in $\mathbf{D}$, are defined by
	\begin{equation}\label{capD'0}
	\textup{Cap}(\mathbf{D})^{(\mathrm{L})}_{i,p} := \( -\mathbb{S}_{\Gamma_1^{+}}^{-1} [\bm e_i],\bm e_p \)_{\mathbf L^2(\Gamma_1^{+})}.
	\end{equation}
\end{defn}

By using \eqref{capD'j}, \eqref{capD'0}, the positive definiteness and self-adjointness of the operator $-\mathbb{S}_{i;j,j+1}$ (cf. \cite{AK_book2018,DKZJLMS}), we immediately get the following.

\begin{lem}\label{SRCCap}
	For $1\leq i\leq M$ and $1\leq j\leq N_i-1$, let
	\begin{equation}\label{S^-101GS}
	\(\hat\phi_{i;j}^{-}, \hat\psi_{i;j+1}^{+}\)^T
	:=\mathbb{S}_{i;j,j+1}^{-1}[e_1] 
	\;\mbox{ and }\; 
	\(\hat\varphi_{i;j}^{-},\hat\zeta_{i;j+1}^{+}\)^T
	:=\mathbb{S}_{i;j,j+1}^{-1} [e_2].
	\end{equation}
	Then, we have
	\begin{equation}\label{cap}
	\textup{Cap}(D_{i;j}^{c}) = -\int_{\Gamma_{i;j+1}^{+}} \hat\zeta_{i;j+1}^{+} ~\d\sigma > 0, \mbox{ and } \int_{\Gamma_{i;j+1}^{+}} \hat\psi_{i;j+1}^{+} ~\d\sigma  = \int_{\Gamma_{i;j}^{-}} \hat\varphi_{i;j}^{-} ~\d\sigma.
	\end{equation}

\end{lem}
The following lemma describes the symmetry and positivity properties of the LRC capacitance matrix defined by 
\begin{equation}\label{LRCCM}
\textup{Cap}(\mathbf{D})^{(\mathrm{L})}:=\(\textup{Cap}(\mathbf{D})^{(\mathrm{L})}_{i,p}\)_{1\leq i,p\leq M}. 
\end{equation}
\begin{lem}[\cite{FA_SAM_2022}]\label{LRCCap}
The LRC capacitance matrix  $\textup{Cap}(\mathbf{D})^{(\mathrm{L})}$ satisfies the following properties:
\begin{enumerate}
	\item[\rm{(i)}]  $\textup{Cap}(\mathbf{D})^{(\mathrm{L})}$ is symmetric and positive-definite;
	\item[\rm{(ii)}] $\textup{Cap}(\mathbf{D})^{(\mathrm{L})}_{ii}>0$ for any $1\leq i\leq M$, and  $\textup{Cap}(\mathbf{D})^{(\mathrm{L})}_{ip}<0$ for any $1\leq i\neq p\leq M$;
	\item[\rm{(iii)}]$\textup{Cap}(\mathbf{D})^{(\mathrm{L})}$ is diagonally dominant:  $\ds \textup{Cap}(\mathbf{D})^{(\mathrm{L})}_{ii}>\sum_{p\neq i} |\textup{Cap}(\mathbf{D})^{(\mathrm{L})}_{ip}|$ for any $1\leq i\leq M$.
\end{enumerate}
\end{lem}

With the above preparations, we next give the further representation of the DtN map $\mathcal{T}^{k}$ defined in \eqref{DtN_map}. 

\begin{prop}
	For $k \in \mathbb{C}$ in a neighborhood of zero, there exists a family of operators $(\mathcal{T}_{n})_{n\geq 0}$ such that the following series converges:
	\begin{equation}
	\label{DTN_expansion}
	\mathcal{T}^{k} =
	\sum_{n=0}^{+ \infty} k^{n} \mathcal{T}_{n}.
	\end{equation}
	Particularly,   for any constants $f_{i;j}^{\pm}\in L^2(\Gamma_{i;j}^\pm)$ with $1\leq i\leq M$ and $1\leq j\leq N_i$,
	\begin{equation} \label{T_0expre}
	\begin{cases}
	\ds\mathcal{T}_0[f_{i;1}^{+}] 
	= \sum_{l=1}^M f_{l;1}^+ \bm{e}_i^T\mathbb{S}_{\Gamma_1^+}^{-1}[\bm{e}_l], 
	& 1\leq i \leq M,  \\
	\nm
	\ds   \mathcal{T}_0[f_{i;j}^{+}] = \hat\zeta_{i;j}^{+} (f_{i;j}^{+}-f_{i;j-1}^{-}) , & 1\leq i \leq M, 2\leq j \leq N_i, \\
	\nm
	\ds   \mathcal{T}_0[f_{i;j}^{-}] = \hat\varphi_{i;j}^{-}(f_{i;j}^{-}-f_{i;j+1}^{+}) 
	, & 1\leq i \leq M, 1\leq j \leq N_i-1,  \\
	\nm
	\ds  \mathcal{T}_0[f_{i;N_i}^{-}] = 0,&  1\leq i \leq M,
	\end{cases}
	\end{equation}
	where $\hat\varphi_{i;j}^{-}$ and $\hat\zeta_{i;j+1}^{+}$, $1\leq i\leq M$ and $1\leq j\leq N_i-1$, are determined by \eqref{S^-101GS}, 
	and 
	\begin{equation} \label{T_1expre}
	\begin{cases}
	\ds\mathcal{T}_1[f_{i;1}^{+}] 
=-\frac{\i}{4\pi}\bm{e}_i^T\mathbb{S}_{\Gamma_1^+}^{-1}[\bm{e}] \sum_{l=1}^M f_{l;1}^+  \sum_{s=1}^M  \textup{Cap}(\mathbf{D})^{(\mathrm{L})}_{s,l}, & 1\leq i \leq M,\\
	\nm
	\ds   \mathcal{T}_1[f_{i;j}^{+}] = 0 , & 1\leq i \leq M, 2\leq j \leq N_i, \\
	\nm
	\ds   \mathcal{T}_1[f_{i;j}^{-}] = 0
	, &  1\leq i \leq M, 1\leq j \leq N_i,
	\end{cases}
	\end{equation}
	where $\bm{e} :=\sum_{i=1}^M\bm{e}_i$ is an $M$-dimensional vector whose every component is equal to 1.
\end{prop}
\begin{proof}[\bf Proof]
The convergent series representation \eqref{DTN_expansion} of the DtN map $\mathcal{T}^{k}$ immediately follows from the fact that the layer potential operators, defined in \eqref{Tki}--\eqref{TkNi}, are analytic for $k$ small enough. 

Next, we give the proofs of \eqref{T_0expre} and \eqref{T_1expre}. From \eqref{series-s}, \eqref{series_K} and \eqref{Tki}--\eqref{TkNi}, we have
	\begin{equation}\label{TkiAE}
	\begin{aligned}
	\mathcal{T}^{k}[f_{i;1}^{+}] &= \bm{e}_i^T\(\frac{1}{2}\mathbb{I}_M+\mathbb{K}_{{\Gamma_1^+}}^{*}\)\mathbb{S}_{\Gamma_1^+}^{-1} [\mathbf{f}_1^+]\\
	& \quad - k\bm{e}_i^T\(\frac{1}{2}\mathbb{I}_M+\mathbb{K}_{{\Gamma_1^+}}^{*}\)\mathbb{S}_{\Gamma_1^+}^{-1} \mathbb{S}_{\Gamma_1^+,1} \mathbb{S}_{\Gamma_1^+}^{-1} [\mathbf{f}_1^+]+O(k^2)\\
	:& = \mathcal{T}_{0}[f_{i;1}^{+}]+k \mathcal{T}_{1}[f_{i;1}^{+}]+O(k^2), \mbox{ for }1\leq i\leq M,
	\end{aligned}
	\end{equation}
	\begin{equation}\label{Tkijjp1AE}
	\begin{aligned}
	\begin{pmatrix}
	\mathcal{T}^{k}[f_{i;j}^{-}]\\
	\nm
	\mathcal{T}^{k}[f_{i;j+1}^{+}]
	\end{pmatrix}&= \begin{pmatrix}
	-I  & 0 \\
	\nm 
	0  & I
	\end{pmatrix}\(\frac{1}{2}\mathbb{I}_2+\mathbb{K}^{*}_{i;j,j+1}\)\mathbb{S}_{i;j,j+1}^{-1}
	\begin{pmatrix}
	f_{i;j}^{-}\\
	\nm
	f_{i;j+1}^{+}
	\end{pmatrix}\\
	&\quad -k \begin{pmatrix}
	-I  & 0 \\
	\nm 
	0  & I
	\end{pmatrix}\(\frac{1}{2}\mathbb{I}_2+\mathbb{K}^{*}_{i;j,j+1}\)\mathbb{S}_{i;j,j+1}^{-1} \mathbb{S}_{i;j,j+1,1}\mathbb{S}_{i;j,j+1}^{-1}
	\begin{pmatrix}
	f_{i;j}^{-}\\
	\nm
	f_{i;j+1}^{+}
	\end{pmatrix}+O(k^2)\\
	&:= \begin{pmatrix}
	\mathcal{T}_{0}[f_{i;j}^{-}]\\
	\nm
	\mathcal{T}_{0}[f_{i;j+1}^{+}]
	\end{pmatrix}+k\begin{pmatrix}
	\mathcal{T}_{1}[f_{i;j}^{-}]\\
	\nm
	\mathcal{T}_{1}[f_{i;j+1}^{+}]
	\end{pmatrix}+O(k^2), \mbox{ for }1\leq i\leq M \mbox{ and } 1\leq j\leq N_i-1,
	\end{aligned}
	\end{equation}
	and 
	\begin{equation}\label{TkNiAE}
	\begin{aligned}
	\mathcal{T}^{k}[f_{i;N_i}^{-}]& = \(-\frac{I}{2}+\mathcal{K}_{{\Gamma_{i;N_i}^{-}}}^{*}\) \mathcal{S}_{{\Gamma_{i;N_i}^{-}}}^{-1} [f_{i;N_i}^{-}]\\
	&\quad -k \(-\frac{I}{2}+\mathcal{K}_{{\Gamma_{i;N_i}^{-}}}^{*}\) \mathcal{S}_{{\Gamma_{i;N_i}^{-}}}^{-1} \mathcal{S}_{{\Gamma_{i;N_i}^{-}},1} \mathcal{S}_{{\Gamma_{i;N_i}^{-}}}^{-1} [f_{i;N_i}^{-}] +O(k^2)\\
	& := \mathcal{T}_{0}[f_{i;N_i}^{-}]+k\mathcal{T}_{1}[f_{i;N_i}^{-}]+O(k^2), \mbox{ for }1\leq i\leq M.
	\end{aligned}
	\end{equation}
	By using \eqref{0105}, \eqref{single1}, Lemma \ref{SKKS}, \eqref{S^-101GS} and \eqref{TkiAE}--\eqref{TkNiAE}, we have
	\[
	\begin{aligned}
	\mathcal{T}_0[f_{i;1}^{+}]
	& =  \bm{e}_i^T\mathbb{S}_{\Gamma_1^+}^{-1}\(\frac{1}{2}\mathbb{I}_M+\mathbb{K}_{{\Gamma_1^+}}\)[\mathbf{f}_1^+]	 = \bm{e}_i^T\mathbb{S}_{\Gamma_1^+}^{-1}[\mathbf{f}_1^+]\\
	&= \sum_{\ell=1}^M f_{\ell;1}^+ \bm{e}_i^T\mathbb{S}_{\Gamma_1^+}^{-1}[\bm{e}_\ell],
	\mbox{ for }1\leq i\leq M, 
	\end{aligned}
	\]
	\[
	\begin{aligned}
	\begin{pmatrix}
	\mathcal{T}_0[f_{i;j}^{-}]\\
	\nm
	\mathcal{T}_0[f_{i;j+1}^{+}]
	\end{pmatrix} 
	&=    \begin{pmatrix}
	-I  & 0 \\
	\nm 
	0  & I
	\end{pmatrix}
	\mathbb{S}_{i;j,j+1}^{-1}\(\frac{1}{2}\mathbb{I}_2+\mathbb{K}_{i;j,j+1}\) \begin{pmatrix}
	f_{i;j}^{-}\\
	\nm
	f_{i;j+1}^{+}
	\end{pmatrix}\\
	& = \begin{pmatrix}
	-I  & 0 \\
	\nm 
	0  & I
	\end{pmatrix}
	\mathbb{S}_{i;j,j+1}^{-1} \begin{pmatrix}
	0\\
	\nm
	f_{i;j+1}^{+}-f_{i;j}^{-}
	\end{pmatrix}\\
	& = (f_{i;j+1}^{+} - f_{i;j}^{-}) \begin{pmatrix}
	-\hat\varphi_{i;j}^{-}\\
	\nm
	\hat\zeta_{i;j+1}^{+}
	\end{pmatrix}, \; \mbox{ for }1\leq i \leq M \;\mbox{ and } \;1\leq j \leq N_i-1,
	\end{aligned}
	\] 
	and 
\[
\mathcal{T}_0[f_{i;N_i}^{-}] = \mathcal{S}_{\Gamma_{i;N_i}^{-}}^{-1}\(-\frac{I}{2}+\mathcal{K}_{{\Gamma_{i;N_i}^{-}}}\)[f_{i;N_i}^{-}] = 0, \mbox{ for }1\leq i\leq M.
\]
Hence, the formula \eqref{T_0expre} holds. 
By using \eqref{single1}, we have that for any $\(h_{i;j}^{-},h_{i;j+1}^{+}\)^T\in L^2(\Gamma_{i;j}^{-})\times L^2(\Gamma_{i;j+1}^{+})$,
\begin{equation}\label{sijjp11}
\begin{aligned}
&\quad \mathbb{S}_{i;j,j+1,1}\begin{pmatrix}
h_{i;j}^{-}\\
\nm
h_{i;j+1}^{+}
\end{pmatrix} = 	\begin{pmatrix}
\mathcal{S}_{{\Gamma_{i;j}^{-}},1}  & \mathcal{S}_{{\Gamma_{i;j}^{-},\Gamma_{i;j+1}^{+}},1} \\
\nm 
\mathcal{S}_{{\Gamma_{i;j+1}^{+},\Gamma_{i;j}^{-}},1}  & \mathcal{S}_{{\Gamma_{i;j+1}^{+}},1}
\end{pmatrix}\begin{pmatrix}
h_{i;j}^{-}\\
\nm
h_{i;j+1}^{+}
\end{pmatrix}\\
& = -\frac{\i}{4\pi}\(\int_{\Gamma_{i;j}^{-}}h_{i;j}^{-}  ~\d\sigma + \int_{\Gamma_{i;j+1}^{+}}h_{i;j+1}^{+}  ~\d\sigma \) \begin{pmatrix}
1\\
\nm
1
\end{pmatrix} = C\begin{pmatrix}
1\\
\nm
1
\end{pmatrix}.
\end{aligned}
\end{equation}
It follows from \eqref{0105}, Lemma \ref{SKKS}, \eqref{S^-101GS} and \eqref{TkiAE}--\eqref{sijjp11}  that
\begin{equation}\label{T1fi1+}
\begin{aligned}
\mathcal{T}_1[f_{i;1}^{+}]& = -\bm{e}_i^T\mathbb{S}_{\Gamma_1^+}^{-1}\(\frac{1}{2}\mathbb{I}_M+\mathbb{K}_{{\Gamma_1^+}}\)\mathbb{S}_{\Gamma_1^+,1}\mathbb{S}_{\Gamma_1^+}^{-1}[\mathbf{f}_1^+]\\
&=-\bm{e}_i^T\mathbb{S}_{\Gamma_1^+}^{-1}\mathbb{S}_{\Gamma_1^+,1}\mathbb{S}_{\Gamma_1^+}^{-1}[\mathbf{f}_1^+] = -\bm{e}_i^T \sum_{l=1}^M f_{l;1}^+ \mathbb{S}_{\Gamma_1^+}^{-1}\mathbb{S}_{\Gamma_1^+,1}\mathbb{S}_{\Gamma_1^+}^{-1}[\bm e_l] \\
& = -\frac{\i}{4\pi}\bm{e}_i^T\mathbb{S}_{\Gamma_1^+}^{-1}[\bm{e}] \sum_{l=1}^M f_{l;1}^+  \sum_{s=1}^M  \textup{Cap}(\mathbf{D})^{(\mathrm{L})}_{s,l} 
, \; \mbox{ for }1\leq i \leq M,
\end{aligned}
\end{equation}
	\[
	\begin{aligned}
 \begin{pmatrix}
	\mathcal{T}_1[f_{i;j}^{-}]\\
	\nm
	\mathcal{T}_1[f_{i;j+1}^{+}]
	\end{pmatrix} &=  -\begin{pmatrix}
	-I  & 0 \\
	\nm 
	0  & I
	\end{pmatrix}\mathbb{S}_{i;j,j+1}^{-1}\(\frac{1}{2}\mathbb{I}+\mathbb{K}_{i;j,j+1}\)\mathbb{S}_{i;j,j+1,1}\mathbb{S}_{i;j,j+1}^{-1}
	\begin{pmatrix}
	f_{i;j}^{-}\\
	\nm
	f_{i;j+1}^{+}
	\end{pmatrix}\\ 
	&=    C\begin{pmatrix}
	-I  & 0 \\
	\nm 
	0  & I
	\end{pmatrix}
	\mathbb{S}_{i;j,j+1}^{-1}\(\frac{1}{2}\mathbb{I}+\mathbb{K}_{i;j,j+1}\)  \begin{pmatrix}
	1\\
	\nm
	1
	\end{pmatrix}\\
	& = 0,\; \mbox{ for }1\leq i \leq M \;\mbox{ and } \;1\leq j \leq N_i-1,
	\end{aligned}
	\]
	and 
	\[
	\mathcal{T}_1[f_{i;N_i}^{-}] =  \mathcal{S}_{{\Gamma_{i;N_i}^{-}}}^{-1} \(\frac{I}{2}-\mathcal{K}_{{\Gamma_{i;N_i}^{-}}}\)\mathcal{S}_{{\Gamma_{i;N_i}^{-}},1}\mathcal{S}_{{\Gamma_{i;N_i}^{-}}}^{-1}[f_{i;N_i}^{-}]  =0, \; \mbox{ for }1\leq i \leq M.
	\]
	The proof is complete.
\end{proof}

\subsection{Variational characterization of resonances based on the DtN map}

Based on the DtN map introduced above, the acoustic scattering problem \eqref{main_equation} in the cluster of Matryoshka-type resonators $\mathbf{D} = \bigcup_{i=1}^{M}\bigcup_{j=1}^{N_i}D_{i;j}$ can be reformulated as:
\begin{equation} \label{D2N}
\begin{cases}
\ds\Delta u  + \frac{\omega^2}{v_\rmr^2} u  = 0 & \text{in  } \mathbf D, \\
\nm
\ds   \ddp{u}{\nu}|_\mp = \delta \mathcal{T}^k[u-u^{\textup{in}}] + \delta\ddp{u^{\textup{in}}}{\nu}  & \text{on }\Gamma_{i;j}^{\pm}, \; 1\leq i\leq M, \;1\leq j \leq N_i.
\end{cases}
\end{equation}
Testing \eqref{D2N} with $\overline v$ and integrating by parts over $\mathbf D$ yields the weak formulation
\begin{equation}\label{varpro}
a(u,v) = \langle h,v\rangle_{H^{-1}(\mathbf D),H^1(\mathbf D)},  \text{ for }\forall v\in H^1(\mathbf D),
\end{equation}
where 
\[
a(u,v):=
\sum_{i=1}^M\sum_{j=1}^{N_i} \int_{D_{i;j}}\left(\nabla u\cdot\nabla \overline{v} - \frac{\omega^2}{v_\rmr^2} u \overline{v}  \right) ~\d x  - \delta\sum_{i=1}^M\sum_{j=1}^{N_i}  \left(\int_{\Gamma_{i;j}^{+}}
\overline{v}\, \mathcal{T}^{k}[u]~\d \sigma  -\int_{\Gamma_{i;j}^{-}}
\overline{v}\, \mathcal{T}^{k}[u] ~\d \sigma \right),
\]
and 
\begin{equation}\label{rightlinear}
\langle h,v\rangle_{H^{-1}(\mathbf D),H^1(\mathbf D)} := \delta \sum_{i=1}^M\sum_{j=1}^{N_i} \left(\int_{\Gamma_{i;j}^{+}} \overline{v}\, \(-\mathcal{T}^{k}[u^{\textup{in}}] + \ddp{u^{\textup{in}}}{\nu}\)~\d \sigma - \int_{\Gamma_{i;j}^{-}} \overline{v}\, \(-\mathcal{T}^{k}[u^{\textup{in}}] + \ddp{u^{\textup{in}}}{\nu}\)~\d \sigma\right).
\end{equation}

We introduce the modified form
\begin{equation}\label{NBF}
a_{\omega,\delta}(u,v) := a(u,v)+\sum_{i=1}^M\sum_{j=1}^{N_i} \(\int_{D_{i;j}}u~\d x \int_{D_{i;j}}\overline{v}~\d x\).
\end{equation}
For sufficiently small $\delta$ and $\omega$, the form $a_{\omega,\delta}$ is coercive, as it is an analytic perturbation of the coercive form  (cf. \cite{FA_JMPA2024})
\[
a_{0,0}(u,v) = \sum_{i=1}^M\sum_{j=1}^{N_i}\int_{D_{i;j}}\nabla u\cdot\nabla \overline{v}   ~\d x  +\sum_{i=1}^M\sum_{j=1}^{N_i} \(\int_{D_{i;j}}u~\d x \int_{D_{i;j}}\overline{v}~\d x\).
\]
Hence, for any $h\in H^{-1}(\mathbf D )$, the Lax--Milgram theorem yields a unique solution $u_h(\omega,\delta)$ to
\begin{equation}\label{Lax_Milgram_solu}
a_{\omega,\delta}(u_h(\omega ,\delta ),v) = \langle h,v\rangle_{H^{-1}(\mathbf D),H^1(\mathbf D)},  \text{ for }\forall v\in H^1(\mathbf D),
\end{equation}
which is analytic with respect to $\omega$ and $\delta$.
To characterize the subwavelength resonances, let $u_{p;q}(\omega,\delta)$ be the solution of
\begin{equation}\label{SWLfunc}
a_{\omega,\delta}(u_{p;q}(\omega,\delta),v)=\int_{D_{p;q}}\bar v\d x,\;   \text{ for }\forall v\in H^1(\mathbf D),\; \; 1\leq p\leq M, \;1\leq q \leq N_p.
\end{equation}

Define the $\mathbf N$-dimensional vectors
\begin{equation}\label{xF}
\bm{s}(\omega,\delta) = \begin{pmatrix}
\bm{s}_1(\omega,\delta)\\\bm{s}_2(\omega,\delta)\\ \vdots\\ \bm{s}_M(\omega,\delta)
\end{pmatrix}, 
\bm{H}(\omega,\delta) = \begin{pmatrix}
\bm{H}_1(\omega,\delta)\\\bm{H}_2(\omega,\delta)\\ \vdots\\ \bm{H}_M(\omega,\delta)
\end{pmatrix},
\end{equation}
and the $\mathbf{N}$-by-$\mathbf{N}$ matrix
\begin{equation}\label{6NU}
\bm{U}(\omega,\delta):=(\bm{U}_{ip}(\omega,\delta))_{1\leq i,p\leq M}.
\end{equation}
Here each sub-vectors $\bm{s}_i$ and $\bm{H}_i$, $1\leq i\leq M$, are an  $N_i$-dimensional column vectors defined as
\[
\bm{s}_i(\omega ,\delta):=\(s_{i;j}(\omega ,\delta)\)_{1\leq j \leq N_i}:=\(\int_{D_{i;j}}{u}(\omega ,\delta )~\d x\)_{1\leq j \leq N_i},
\] 
and
\begin{equation}\label{Hij}
\bm{H}_i:=\(H_{i;j}(\omega ,\delta)\)_{1\leq j \leq N_i}:=\(\int_{D_{i;j}} {u}_{{h}}(\omega ,\delta )~\d x\)_{1\leq j \leq N_i},
\end{equation}  
respectively. Each sub-matrix $\bm{U}_{ip}(\omega,\delta)$ is an  $N_i$-by-$N_p$ matrix defined as
\begin{equation}\label{6NUpq}
\bm{U}_{ip}(\omega,\delta):= (\bm{U}_{ipjq}(\omega,\delta))_{1\leq j\leq N_i, 1\leq q\leq N_p}:=
\left(\int_{D_{i;j}}{u}_{p;q}~\d x\right)_{1\leq j\leq N_i, 1\leq q\leq N_p}.
\end{equation}

The following lemma shows that subwavelength resonant frequencies of the cluster are characterized by an $\mathbf N\times\mathbf N$ linear system; its proof follows from the arguments in \cite{DKLZ_JDE2026,FCA_SIAP2023}.

\begin{lem}\label{lem32}
	Let $\omega \in \mathbb{C}$ and $\delta \in \mathbb{R}$ belong to a neighborhood of zero.  For any  $h\in H^{-1}(\mathbf{D})$, the variational problem \eqref{varpro} has a unique solution $u:= u(\omega ,\delta )$ if and only if 
	\begin{equation}\label{eq654}
	 \det(\bm{I} - \bm{U}(\omega,\delta))\neq 0.
	\end{equation}
Moreover, if \eqref{eq654} holds, the solution to \eqref{varpro} can be given by
	\begin{equation}\label{eq656}
	u(\omega ,\delta )=u_h(\omega ,\delta ) + \sum_{p=1}^M \sum_{q=1}^{N_p} s_{p;q}(\omega ,\delta )u_{p;q}(\omega ,\delta ),
	\end{equation}
where ${u}_{{h}}(\omega,\delta)$ and ${u}_{p;q}(\omega ,\delta)$  are the unique solutions to the variational problems \eqref{Lax_Milgram_solu} and \eqref{SWLfunc},
respectively, and $\bm{s}(\omega,\delta)$ defined in \eqref{xF} satisfies the following $\mathbf N\times \mathbf N$ linear system:
\begin{equation}\label{6Nsystem}
\(\bm{I} - \bm{U}(\omega,\delta)\)\bm{s}(\omega,\delta) = \bm{H}(\omega,\delta).
\end{equation}
\end{lem}

Therefore, we obtain the variational characterization of subwavelength resonances.

\begin{prop}\label{TCR}
	Subwavelength resonant frequencies $\omega=\omega(\delta)\in\mathbb{C}$ are determined by $\det(\bm{I} - \bm{U}(\omega,\delta))=0$.
\end{prop}

\subsection{Asymptotics of the subwavelength resonances and  the capacitance tensor}\label{AE_SWLR}

In the previous subsection, we provided a variational characterization of subwavelength resonances for the cluster of arbitrarily shaped Matryoshka-type resonators $\mathbf{D} = \bigcup_{i=1}^{M}\bigcup_{j=1}^{N_i}D_{i;j}$  based on the DtN map. Next, in order to derive the asymptotic expansions of the subwavelength resonances based on Proposition \ref{TCR}, we introduce, for the first time, the definition of the {\it capacitance tensor} for a cluster of Matryoshka-type resonators with general geometries, and also give some important properties for the capacitance tensor. The notion of capacitance was originally developed in the context of many-body electrostatics \cite{DHJE2011,Capacitance2ball}. Recent studies have demonstrated that capacitance matrices provide both computationally efficient and analytically insightful characterizations of resonant modes \cite{ADH_PAA2024} for separated simply-connected resonators \cite{AD_SIIS2023,FA_SAM_2022} and nested doubly-connected resonators \cite{DKLLZ_MLHC,DKZJLMS,DKLZ_JDE2026}.

\begin{defn}\label{def: Capacitance matrixGS}
	Consider the solutions $V_{p;q}: \RR^3\to \RR$ of the problem
	\begin{equation}\label{V_i}
	\begin{cases}
	-\Delta V_{p;q}(x) =0, & x\in \RR^3 \setminus \overline{\mathbf{D}}, \\
	V_{p;q}(x)=\delta_{i,p} \delta_{j,q}, & x\in D_{i;j} ,\\
	V_{p;q}(x) = O(|x|^{-1}), & \text{as }|x|\to\infty;
	\end{cases}
	\end{equation}
	for $1\leq i,p\leq M$, $1\leq j\leq N_i$ and $1\leq q\leq N_p$. Then the capacitance tensor $\mathcal{C}=\(\mathcal{C}_{ipjq}\)_{1\leq i,p\leq M,1\leq j\leq N_i,1\leq q\leq N_p}$ is defined coefficient-wise by
	\begin{equation}\label{cap_matrix}
	\mathcal{C}_{ipjq} = -\(\int_{\Gamma_{i;j}^{+}}\frac{\partial V_{p;q}}{\partial \nu}\d \sigma- \int_{\Gamma_{i;j}^{-}}\frac{\partial V_{p;q}}{\partial \nu}\d \sigma\).
	\end{equation}
\end{defn}

We next derive the capacitance tensor in terms of gap capacitance density functions \eqref{capD'0} and \eqref{S^-101GS}.
\begin{lem}
	For the cluster of Matryoshka-type resonators $\mathbf{D} = \bigcup_{i=1}^{M}\bigcup_{j=1}^{N_i}D_{i;j}$  with general shapes,
	the capacitance tensor defined in \eqref{cap_matrix} is given by
	\begin{equation}\label{CapmatrixGS}
	\begin{aligned}
	\mathcal{C}_{ipjq}
	&= \delta_{j,1} \delta_{1,q} \textup{Cap}(\mathbf{D})^{(\mathrm{L})}_{i,p}\\
	&\quad  +\delta_{i,p}\delta_{j,q-1}\chi_{\{2\leq q\leq N_p\}}\int_{\Gamma_{p;q}^{+}}  \hat\zeta_{p;q}^{+}~\d \sigma \\
	&\quad + \delta_{i,p} \delta_{j,q} \(\chi_{\{1\leq q\leq N_p-1\}}\int_{\Gamma_{p;q+1}^{+}}    \hat\psi_{p;q+1}^{+} ~\d \sigma - \chi_{\{2\leq q\leq N_p\}}\int_{\Gamma_{p;q}^{+}} \hat\zeta_{p;q}^{+}~\d \sigma\)\\
	&\quad  - \delta_{i,p}\delta_{j,q+1}\chi_{\{1\leq q\leq N_p-1\}} \int_{\Gamma_{p;q+1}^{+}}  \hat\psi_{p;q+1}^{+} ~\d \sigma,
	\end{aligned}
	\end{equation}
	for $1\leq i,p\leq M$, $1\leq j\leq N_i$ and $1\leq q\leq N_p$,  
	where $\hat{\zeta}_{p;q+1}^{+}$ and $\hat{\psi}_{p;q+1}^{+}$ for  $1\leq p\leq M$ and $1\leq q\leq N_p-1$ are determined by \eqref{S^-101GS}.
\end{lem}
\begin{proof}[\bf Proof]
	The solutions $V_{p;q}$, for $1\leq p\leq M$ and $1\leq q\leq N_p$, to \eqref{V_i}  can be given by
	\begin{equation}\label{V_i_solu1}
	V_{p;1}(x) =
	\begin{cases}
	\ds \sum_{l=1}^M\mathcal{S}_{{\Gamma_{l;1}^{+}}} [\hat\zeta_{l;1}^{+}](x), & x\in D_{0}^c,\\
	1, & x\in D_{p;1},\\
	\ds \mathcal{S}_{{\Gamma_{p;1}^{-}}} [\hat\phi_{p;1}^{-}](x)+\mathcal{S}_{{\Gamma_{p;2}^{+}}} [\hat\psi_{p;2}^{+}](x), &x\in D_{p;1}^{c},\\
	0, & \text{else},
	\end{cases}\mbox{ for } 1\leq p\leq M,
	\end{equation}
	\begin{equation}\label{V_i_soluj2N}
	V_{p;q}(x) =
	\begin{cases}
	\ds \mathcal{S}_{{\Gamma_{p;q-1}^{-}}} [\hat\varphi_{p;q-1}^{-}](x)+\mathcal{S}_{{\Gamma_{p;q}^{+}}} [\hat\zeta_{p;q}^{+}](x), &x\in D_{p;q-1}^{c},\\
	1, & x\in D_{p;q},\\
	\ds \mathcal{S}_{{\Gamma_{p;q}^{-}}} [\hat\phi_{p;q}^{-}](x)+\mathcal{S}_{{\Gamma_{p;q+1}^{+}}} [\hat\psi_{p;q+1}^{+}](x), &x\in D_{p;q}^{c},\\
	0, & \text{else},
	\end{cases}
	\mbox{ for }  1\leq p\leq M \mbox{ and } 2\leq q \leq N_p-1,
	\end{equation}
	\begin{equation}\label{V_i_soluN}
	V_{p;N_p}(x) =
	\begin{cases}
	\ds \mathcal{S}_{{\Gamma_{p;N_p-1}^{-}}} [\hat\varphi_{p;N_p-1}^{-}](x)+\mathcal{S}_{{\Gamma_{p;N_p}^{+}}} [\hat\zeta_{p;N_p}^{+}](x), &x\in D_{p;N_p-1}^{c},\\
	1, & x\in D_{p;N_p},\\
	\ds \mathcal{S}_{{\Gamma_{p;N_p}^{-}}} [\hat\phi_{p;N_p}^{-}](x), & x\in D_{p;N_p}^{c},\\
	0, & \text{else},
	\end{cases}
	\mbox{ for }  1\leq p\leq M,
	\end{equation}
	where $\hat{\zeta}_{l;1}^{+} =  \bm{e}_l^T\mathbb{S}_{\Gamma_1^+}^{-1}[\bm{e}_p]$ for $1\leq l,p\leq M$, $\hat\phi_{p;N_p}^{-} = \mathcal{S}^{-1}_{{\Gamma_{p;N_p}^{-}}}[1]$, and $\hat\varphi_{p;q}^{-}$, $\hat\zeta_{p;q+1}^{+}$, $\hat\phi_{p;q}^{-}$,
	$\hat\psi_{p;q+1}^{+}$ for $1\leq p\leq M$ and  $1\leq q\leq N_p-1$, are determined by \eqref{S^-101GS}.
	By using \eqref{0105}, \eqref{Kji} \eqref{cap_matrix} and \eqref{V_i_solu1}--\eqref{V_i_soluN}, we have
	\[
	\begin{aligned}
	\mathcal{C}_{ipj1} &=  \delta_{i,p} \delta_{j,1} \int_{\Gamma_{i;j}^{-}}  \(\(-\frac{I}{2}+\mathcal{K}_{{\Gamma_{p;1}^{-}}}^{*}\)[\hat\phi_{p;1}^{-}] + \mathcal{K}^{*}_{\Gamma_{p;1}^{-},\Gamma_{p;2}^{+}}[\hat\psi_{p;2}^{+}]\)~\d \sigma\\
	&\quad - \delta_{i,p} \delta_{j,2} \int_{\Gamma_{i;j}^{+}}  \(  \mathcal{K}^{*}_{\Gamma_{p;2}^{+},\Gamma_{p;1}^{-}}[\hat\phi_{p;1}^{-}] +\(\frac{I}{2}+\mathcal{K}_{{\Gamma_{p;2}^{+}}}^{*}\)[\hat\psi_{p;2}^{+}]\)~\d \sigma\\
	&\quad  - \delta_{j,1} \int_{\Gamma_{i;j}^{+}} \(\sum_{l\neq i} \mathcal{K}^{*}_{\Gamma_{i;1}^{+},\Gamma_{l;1}^{+}}[\hat\zeta_{l;1}^{+}] + \(\frac{I}{2}+\mathcal{K}_{{\Gamma_{i;1}^{+}}}^{*}\)[\hat\zeta_{i;1}^{+}]\) ~\d \sigma\\
	&=  \delta_{i,p} \delta_{j,1} \int_{\Gamma_{p;2}^{+}}   \hat\psi_{p;2}^{+}~\d \sigma - \delta_{i,p} \delta_{j,2} \int_{\Gamma_{p;2}^{+}}   \hat\psi_{p;2}^{+}~\d \sigma  - \delta_{j,1} \int_{\Gamma_{i;1}^{+}}  \hat\zeta_{i;1}^{+} ~\d \sigma\\
	&=  \delta_{i,p} \delta_{j,1} \int_{\Gamma_{p;2}^{+}}   \hat\psi_{p;2}^{+}~\d \sigma - \delta_{i,p} \delta_{j,2} \int_{\Gamma_{p;2}^{+}}   \hat\psi_{p;2}^{+}~\d \sigma  - \delta_{j,1} \int_{\Gamma_{i;1}^{+}}  \bm{e}_i^T \mathbb{S}_{\Gamma_1^+}^{-1}[\bm{e}_p] ~\d \sigma,
	\end{aligned}
	\]
	and similarly,
	\[
	\begin{aligned}
	\mathcal{C}_{ipjq} 
	& = \delta_{i,p}\delta_{j,q-1}\int_{\Gamma_{p;q}^{+}}  \hat\zeta_{p;q}^{+}~\d \sigma + \delta_{i,p} \delta_{j,q} \(\int_{\Gamma_{p;q+1}^{+}}    \hat\psi_{p;q+1}^{+} ~\d \sigma - \int_{\Gamma_{p;q}^{+}} \hat\zeta_{p;q}^{+}~\d \sigma\)\\
	&\quad  - \delta_{i,p}\delta_{j,q+1} \int_{\Gamma_{p;q+1}^{+}}  \hat\psi_{p;q+1}^{+} ~\d \sigma, \mbox{ for } 2\leq q \leq N_p-1,
	\end{aligned}
	\]
	\[
	\begin{aligned}
	\mathcal{C}_{ipjN_p}  = \delta_{i,p}\delta_{j,N_p-1}\int_{\Gamma_{p;N_p}^{+}}  \hat\zeta_{p;N_p}^{+}~\d \sigma - \delta_{i,p} \delta_{j,N_p} \int_{\Gamma_{p;N_p}^{+}} \hat\zeta_{p;N_p}^{+}~\d \sigma.
	\end{aligned}
	\]
	This can be simplified and written compactly as \eqref{CapmatrixGS}. The proof is complete.
\end{proof}

\begin{prop}\label{Captensor_prop}
	The capacitance tensor $\mathcal{C}=(\mathcal{C}_{ipjq})$, for $1\leq i,p\leq M$, $1\leq j\leq N_i$ and $1\leq q\leq N_p$, given by $\eqref{CapmatrixGS}$ satisfies the following properties:
	\begin{enumerate}
		\item[\rm{(i)}]  $\mathcal{C}$ is symmetric, i.e., $\mathcal{C}_{ipjq} = \mathcal{C}_{piqj}$ for any $1\leq i,p\leq M$, $1\leq j\leq N_i$ and $1\leq q\leq N_p$, and positive-definite;
		\item[\rm{(ii)}] $\mathcal{C}_{iijj}>0$ for any $1\leq i\leq M$ and  $1\leq j\leq N_i$, $\mathcal{C}_{ii(j+1)j} <0$ for any $1\leq i\leq M$ and  $1\leq j\leq N_i-1$, and $\mathcal{C}_{ip11} <0$ for any $1\leq i\neq p \leq M$;
		\item[\rm{(iii)}] $\mathcal{C}_{iijq}= 0$ if $|j-q|> 1$, and  $\mathcal{C}_{ipjq}= 0$ for any $1\leq i\neq p \leq M$ and $(j,q)\neq (1,1)$.
		\item [\rm{(iv)}]  $\ds \sum_{p=1}^M\sum_{q=1}^{N_p}\mathcal{C}_{ip1q}>0$ for any  $1\leq i\leq M$, and  $\ds \sum_{p=1}^M\sum_{q=1}^{N_p}\mathcal{C}_{ipjq}=0$   for any $1\leq i\leq M$ and $2\leq j\leq N_i.$
	\end{enumerate}
\end{prop}
\begin{proof}[\bf Proof]
	(i) From the definition \eqref{cap_matrix} and variational principle, we have that $V_{p;q}$, for $1\leq p \leq M$ and $1\leq q\leq N_i$, satisfies that  for any  $w\in \mathcal{D}^{1,2}(\RR^3\setminus \overline{\mathbf{D}}):=\{v:\nabla v\in L^2(\RR^3\setminus \overline{\mathbf{D}})\}$,
	\[
		\int_{\RR^3\setminus \overline{\mathbf{D}}}\nabla V_{p;q}\cdot \nabla w \;\d x = -\sum_{m=1}^M\sum_{n=1}^{N_m}\(\int_{\Gamma_{m;n}^{+}}\frac{\partial V_{p;q}}{\partial \nu} w\;\d \sigma- \int_{\Gamma_{m;n}^{-}}\frac{\partial V_{p;q}}{\partial \nu} w\;\d \sigma\). 
	\]
	Taking $w = V_{i;j}$, we obtain
	\begin{equation}\label{symCMGS}
	\begin{aligned}
	\int_{\RR^3}\nabla V_{p;q}\cdot \nabla V_{i;j} \d x& = \int_{\RR^3\setminus \overline{\mathbf{D}}}\nabla V_{p;q}\cdot \nabla V_{i;j} \d x\\
	& = -\sum_{m=1}^M\sum_{n=1}^{N_m}\(\int_{\Gamma_{m;n}^{+}}\frac{\partial V_{p;q}}{\partial \nu} V_{i;j}\d \sigma- \int_{\Gamma_{m;n}^{-}}\frac{\partial V_{p;q}}{\partial \nu} V_{i;j}\d \sigma\)\\
	& = -\(\int_{\Gamma_{i;j}^{+}}\frac{\partial V_{p;q}}{\partial \nu} \d \sigma- \int_{\Gamma_{i;j}^{-}}\frac{\partial V_{p;q}}{\partial \nu} \d \sigma\) = \mathcal{C}_{ipjq}. 
	\end{aligned}
	\end{equation}
	Then, we have $\mathcal{C}_{ipjq} = \mathcal{C}_{piqj}$, which implies that 
	\begin{equation}\label{Csymmetry1}
	\int_{\Gamma_{p;q}^+}  \hat\zeta_{p;q}^+~\d \sigma = -\int_{\Gamma_{p;q}^+}  \hat\psi_{p;q}^+ ~\d \sigma.
	\end{equation}
	The positive definiteness comes from the fact that if there exists $\bm{x} = \(\bm{x}_i\)_{1\leq i\leq M}\in \RR^{\mathbf{N}}$ with $\bm{x}_i = \({x}_{i;j}\)_{1\leq j\leq N_i }\in \RR^{N_i}$ such that $\ds \sum_{i,p=1}^M\sum_{j=1}^{N_i}\sum_{q=1}^{N_p} \mathcal{C}_{ipjq}{x}_{i;j}{x}_{p;q} = 0$, then it follows from \eqref{symCMGS} that the function $\ds v:= \sum_{i=1}^M\sum_{j=1}^{N_i} x_{i;j}V_{i;j}$ satisfies  $\nabla v = 0$ in $\RR^3\setminus \overline{\mathbf{D}}$. The Poincar\'e inequality  implies $v = 0$ in $\RR^3\setminus \overline{\mathbf{D}}$, and then $x_{i;j}=0$ for any $1\leq i\leq M$ and $1\leq j\leq N_i$ because it holds $x_{i;j} = v|_{\Gamma_{i;j}^\pm}$.
	
(ii) From the maximum principle, we have $0\leq V_{i;j}\leq 1$. Hence, from the definition \eqref{V_i} of $V_{i;j}$, it follows that, for $1\leq i\leq M$,
\[
\frac{\partial V_{i;1}}{\partial \nu}>0 \mbox{ on } \Gamma_{p;1}^+ \mbox{ for } 1\leq i\neq p\leq M,
\]
\[
\frac{\partial V_{i;j}}{\partial \nu}<0\;\mbox{on } \Gamma_{i;j}^+ \mbox{ for }1\leq j\leq N_i, \mbox{ and } \mbox{on } \Gamma_{i;j-1}^- \mbox{ for }2\leq j\leq N_i,
\]
\[
\frac{\partial V_{i;j}}{\partial \nu}>0\;\mbox{on } \Gamma_{i;j}^- \mbox{ for }1\leq j\leq N_i, \mbox{ and } \mbox{on } \Gamma_{i;j+1}^+ \mbox{ for }1\leq j\leq N_i-1,
\]
and  $\frac{\partial V_{i;j}}{\partial \nu}=0$ on all boundaries not mentioned above.
Therefore, the desired conclusion follows from \eqref{symCMGS}.

(iii) It is obvious from \eqref{CapmatrixGS}.

(iv) By using \eqref{CapmatrixGS}, \eqref{Csymmetry1} and Lemmas \ref{SRCCap}--\ref{LRCCap}, we have
\[
\begin{aligned}
&\quad \sum_{p=1}^M\sum_{q=1}^{N_p}\mathcal{C}_{ip1q} = \mathcal{C}_{ii11} +\mathcal{C}_{ii12} + \sum_{p\neq i}\mathcal{C}_{ip11}\\
& =  \textup{Cap}(\mathbf{D})^{(\mathrm{L})}_{ii} +\int_{\Gamma_{i;2}^{+}}    \hat\psi_{i;2}^{+} ~\d \sigma +\int_{\Gamma_{i;2}^{+}}  \hat\zeta_{i;2}^{+}~\d \sigma +\sum_{p\neq i}^M\textup{Cap}(\mathbf{D})^{(\mathrm{L})}_{ip}\\
& =  \textup{Cap}(\mathbf{D})^{(\mathrm{L})}_{ii}  +\sum_{p\neq i}^M\textup{Cap}(\mathbf{D})^{(\mathrm{L})}_{ip} >0, \mbox{ for any } 1\leq i\leq M,
\end{aligned}
\]
\[
\begin{aligned}
&\quad \sum_{p=1}^M\sum_{q=1}^{N_p}\mathcal{C}_{ipjq} = \mathcal{C}_{iij(j-1)} +\mathcal{C}_{iijj} +\mathcal{C}_{iij(j+1)}\\
& =  -\int_{\Gamma_{i;j}^{+}}  \hat\psi_{i;j}^{+} ~\d \sigma 
+\int_{\Gamma_{i;j+1}^{+}}    \hat\psi_{i;j+1}^{+} ~\d \sigma - \int_{\Gamma_{i;j}^{+}} \hat\zeta_{i;j}^{+}~\d \sigma
+ \int_{\Gamma_{i;j+1}^{+}} \hat\zeta_{i;j+1}^{+}~\d \sigma\\
& =0, \mbox{ for any } 1\leq i\leq M \mbox{ and } 2\leq j\leq N_i-1,
\end{aligned}
\]
and 
\[
 \sum_{p=1}^M\sum_{q=1}^{N_p}\mathcal{C}_{ipN_i q} = \mathcal{C}_{iiN_i(N_i-1)} +\mathcal{C}_{iiN_iN_i} =  -\int_{\Gamma_{i;N_i}^{+}}  \hat\psi_{i;N_i}^{+} ~\d \sigma 
 - \int_{\Gamma_{i;N_i}^{+}} \hat\zeta_{i;N_i}^{+}~\d \sigma\\
 =0, \mbox{ for any } 1\leq i\leq M.
\]
The proof is complete.
\end{proof}

In view of \eqref{capD'j}--\eqref{cap}, \eqref{CapmatrixGS} and \eqref{Csymmetry1}, the capacitance tensor \eqref{cap_matrix} admits the following representation in terms of the LRC and SRC capacitance matrices.

\begin{cor}\label{Ctensor}
The capacitance tensor $\mathcal{C}_{ipjq}$ given by \eqref{cap_matrix} can be rewritten by
\begin{equation}\label{cap_tensor}
\begin{aligned}
\mathcal{C}_{ipjq} &= \delta_{j,1} \delta_{1,q} \textup{Cap}(\mathbf{D})^{(\mathrm{L})}_{i,p}  \\
&\quad +\delta_{i,p}\left[-\delta_{j,q-1}\chi_{\{2\leq q\leq N_p\}}\textup{Cap}(D_{p;q-1}^{c})+ \delta_{j,q} \(\chi_{\{1\leq q\leq N_p-1\}}\textup{Cap}(D_{p;q}^{c}) + \chi_{\{2\leq q\leq N_p\}}\textup{Cap}(D_{p;q-1}^{c})\)\right.\\
&\quad\quad\quad\;\;\left.  - \delta_{j,q+1}\chi_{\{1\leq q\leq N_p-1\}} \textup{Cap}(D_{p;q}^{c})\right]\\
:&=\delta_{j,1} \delta_{1,q} \textup{Cap}(\mathbf{D})^{(\mathrm{L})}_{i,p} +\delta_{i,p} \textup{Cap}(\mathbf{D})^{(\mathrm{S}_p)}_{j,q},
\end{aligned}
\end{equation}
where the long-range coupled (LRC) capacitance matrix is given by \eqref{LRCCM}, and  the short-range coupled (SRC) capacitance matrix is given by
\begin{equation}\label{SRCCM}
\textup{Cap}(\mathbf{D})^{(\mathrm{S}_p)}:=\(\textup{Cap}(\mathbf{D})^{(\mathrm{S}_p)}_{j,q}\)_{1\leq j,q\leq N_p},
\end{equation}
with
\begin{equation}\label{SRCCM_element}
\begin{aligned}
\textup{Cap}(\mathbf{D})^{(\mathrm{S}_p)}_{j,q}:&=-\delta_{j,q-1}\chi_{\{2\leq q\leq N_p\}}\textup{Cap}(D_{p;q-1}^{c})\\
&\quad + \delta_{j,q} \(\chi_{\{1\leq q\leq N_p-1\}}\textup{Cap}(D_{p;q}^{c}) + \chi_{\{2\leq q\leq N_p\}}\textup{Cap}(D_{p;q-1}^{c})\) \\
&\quad - \delta_{j,q+1}\chi_{\{1\leq q\leq N_p-1\}} \textup{Cap}(D_{p;q}^{c}).
\end{aligned}
\end{equation}
\end{cor}

\begin{rem}
We remark that the entry $\textup{Cap}(\mathbf{D})^{(\mathrm{L})}_{i,p}$ in the LRC capacitance matrix \eqref{LRCCM} accounts for the long-range interaction between the $i$-th and $p$-th Matryoshka-type resonators $D_i$ and $D_p$. In contrast, the entry $\textup{Cap}(\mathbf{D})^{(\mathrm{S}_p)}_{j,q}$ in the SRC capacitance matrix \eqref{SRCCM_element} captures the nearest-neighbor interaction between the $j$-th layer and  the $q$-th layer in the Matryoshka-type resonator $D_p$ since $\textup{Cap}(\mathbf{D})^{(\mathrm{S}_p)}_{j,q} = 0$ if $|j-q|>1$.	
\end{rem}

Next, in order to derive the subwavelength resonant frequencies of the cluster of Matryoshka-type metamaterial $\mathbf{D} = \bigcup_{i=1}^{M}\bigcup_{j=1}^{N_i}D_{i;j}$ by using Proposition \ref{TCR}, we consider the strong form of the variational problem \eqref{SWLfunc} 
\begin{equation}\label{SFVP}
\begin{cases}
\ds -\Delta u_{p;q} - \frac{\omega^2}{v_\rmr^2} u_{p;q}  + \sum_{i=1}^{M} \sum_{j=1}^{N_i}
\left(\int_{D_{i;j}} u_{p;q} ~\d x\right) \chi_{D_{i;j}} =
\chi_{D_{p;q}} &  \text{in } \mathbf D,\\
\nm
\ds \ddp{u_{p;q}}{\nu}|_\pm = \delta \mathcal{T}^k[u_{p;q}]  & \text{on }\Gamma^\mp_{i;j},\; 1\leq i\leq M \mbox{ and } 1\leq j\leq N_i.
\end{cases}
\end{equation}
In what follows, we introduce the $\mathbf N \times \mathbf N$ matrices
\[
\bm{V} = \diag(\bm{V}_1,\bm{V}_2,\ldots,\bm{V}_M) \text{ and } \bm{E} = \diag(\bm{E}_1,\bm{E}_2,\ldots,\bm{E}_M).
\]
where  $ N_i \times N_i$ matrices $\bm{V}_i$ and $\bm{E}_i$ are given by
\[
\bm{V}_i = \diag(|D_{i;1}|,|D_{i;2}|,\ldots,|D_{i;N_i}|) \text{ and } \bm{E}_i = \diag(1,0,\ldots,0).
\]
Moreover, by applying a flattening procedure similar to \eqref{6NU} and \eqref{6NUpq} to the capacitance tensor, we obtain a  $\mathbf N$-by-$\mathbf N$ matrix,  which we still denote by $\mathcal{C}$.

\begin{prop}\label{prop35}
	The matrix $\bm{U}(\omega,\delta)$ defined in \eqref{6NU} and \eqref{6NUpq} has the following asymptotic behaviour as $\omega,\delta \to 0$:
	\begin{equation}\label{bmU}
	\bm{U}(\omega,\delta) = \bm{I}+\frac{\omega^2}{v_\rmr^{2}}\bm{V}^{-1}-\delta \bm{V}^{-1}\mathcal{C} \bm{V}^{-1} + \frac{\i \omega\delta}{4\pi v} \bm{V}^{-1}\bm{W} \bm{V}^{-1}+O((\omega^2+\delta)^2),
	\end{equation}
	where $\bm{W} =(\bm{W}_{ip})_{1\leq i,p\leq M}$ is the $\mathbf{N}$-by-$\mathbf{N}$ matrix with the $N_i$-by-$N_p$  sub-matrix $\bm{W}_{ip}$ being 
	\begin{equation}\label{Wipjq}
	\bm{W}_{ip}= (\bm{W}_{ipjq})_{1\leq j\leq N_i, 1\leq q\leq N_p}:=
	\left( \delta_{1,q}\delta_{1,j} \(\textup{Cap}(\mathbf{D})^{(\mathrm{L})} \bm{e}\bm{e}^T \textup{Cap}(\mathbf{D})^{(\mathrm{L})}\)_{p,i}\right)_{1\leq j\leq N_i, 1\leq q\leq N_p}.
	\end{equation}
\end{prop}
\begin{proof}[\bf Proof]
Using the analyticity of $u_{p;q}(\omega,\delta)$ with respect to $\omega$ and $\delta$,  there exist functions $(u_{p;q;m,n})_{m{\geq}0,	n{\geq}0}$ such that 
\begin{equation}\label{ujcs}
u_{p;q}(\omega,\delta) = \sum_{m,n=0}^{+\infty} \omega^{m}\delta^n
u_{p;q;m,n}.
\end{equation}
Inserting \eqref{DTN_expansion} and \eqref{ujcs} into \eqref{SFVP} and matching powers of $\omega$ and $\delta$, we obtain
\begin{equation}\label{ujmn}
\begin{cases}
\ds -\Delta u_{p;q;m,n}  + \sum_{i=1}^{M} \sum_{j=1}^{N_i}
\left(\int_{D_{i;j}} u_{p;q;m,n} ~\d x\right) \chi_{D_{i;j}} =  \frac{u_{p;q;m-2,n}}{v_\rmr^2} +
\chi_{D_{p;q}} \delta_{m,0}\delta_{n,0}&  \text{in } \mathbf D,\\
\nm
\ds \ddp{u_{p;q;m,n}}{\nu}|_\pm =  \sum_{s=0}^{m}\frac{1}{v^s}\mathcal{T}_s[u_{p;q;m-s,n-1}]  & \text{on }\Gamma^\mp_{i;j},\; 1\leq i\leq M \mbox{ and } 1\leq j\leq N_i,
\end{cases}
\end{equation}
where $u_{p;q;m,n}=0$ whenever $m<0$ or $n<0$.
Then, by induction, one can prove that
\begin{equation}\label{ujevenodd0}
u_{p;q;2m,0} = \frac{\chi_{D_{p;q}}}{v_\rmr^{2m} |D_{p;q}|^{m+1}}\text{ and }u_{p;q;2m+1,0} = 0 \text{ for	any } m \geq 0.
\end{equation}

Setting $m=0$ and $n=1$ in \eqref{ujmn}, we obtain
\begin{equation}\label{uj01}
\begin{cases}
\ds -\Delta u_{p;q;0,1}   + \sum_{i=1}^{M} \sum_{j=1}^{N_i}
\left(\int_{D_{i;j}} u_{p;q;0,1} ~\d x\right) \chi_{D_{i;j}} =  0&  \text{in }\mathbf D,\\
\nm
\ds \ddp{u_{p;q;0,1}}{\nu}|_\pm =  \mathcal{T}_0[u_{p;q;0,0}] & \text{on }\Gamma^\mp_{i;j},\; 1\leq i\leq M \mbox{ and } 1\leq j\leq N_i.
\end{cases}
\end{equation}
Using \eqref{T_0expre} and setting $f_{i;j}^\pm = u_{p;q;0,0}|_{\Gamma_{i;j}^\pm}=\frac{\delta_{i,p} \delta_{j,q}}{|D_{p;q}|}$, we obtain
\begin{equation}
\begin{cases}
\ds\mathcal{T}_0[u_{p;q;0,0}|_{\Gamma_{i;1}^{+}}] = \frac{\delta_{1,q}}{|D_{p;q}|} \bm{e}_i^T\mathbb{S}_{\Gamma_1^+}^{-1}[\bm{e}_p], & 1\leq i\leq M,  \\
\nm
\ds   \mathcal{T}_0[u_{p;q;0,0}|_{\Gamma_{i;j}^{+}}] = \frac{\delta_{j,q}-\delta_{j-1,q}}{|D_{p;q}|} \delta_{i,p} \hat\zeta_{i;j}^{+}  , & 1\leq i\leq M \mbox{ and } 2\leq j \leq N_i, \\
\nm
\ds   \mathcal{T}_0[u_{p;q;0,0}|_{\Gamma_{i;j}^{-}}] = \frac{\delta_{j,q}-\delta_{j+1,q}}{|D_{p;q}|} \delta_{i,p}\hat\varphi_{i;j}^{-} 
, &  1\leq i\leq M \mbox{ and } 1\leq j \leq N_i-1,  \\
\nm
\ds  \mathcal{T}_0[u_{p;q;0,0}|_{\Gamma_{i,N_i}^-}] = 0,&  1\leq i\leq M.
\end{cases}
\end{equation}
By using \eqref{capD'0}, testing \eqref{uj01} with $\chi_{D_{i;j}}$ and integrating by parts, we have that
\begin{equation}\label{uj01Di}
\begin{aligned}
&\quad \int_{D_{i;j}} u_{p;q;0,1}~\d x = \frac{1}{|D_{i;j}|}\(\int_{\Gamma_{i;j}^+}  \mathcal{T}_0[u_{p;q;0,0}|_{\Gamma_{i;j}^{+}}]~\d \sigma - \int_{\Gamma_{i;j}^-}  \mathcal{T}_0[u_{p;q;0,0}|_{\Gamma_{i;j}^{-}}]~\d \sigma\)\\
& = \frac{1}{|D_{i;j}|}\(-\frac{\delta_{1,q}\delta_{j,1}}{|D_{p;q}|} \textup{Cap}(\mathbf{D})^{(\mathrm{L})}_{p,i}  + \frac{(\delta_{j,q}-\delta_{j-1,q}) \chi_{\{2\leq j\leq N_i\}}}{|D_{p;q}|} \delta_{i,p}\int_{\Gamma_{i;j}^+}  \hat\zeta_{i;j}^{+}~\d \sigma\right.\\
&\left.\quad\quad\quad\;\;\, - \frac{(\delta_{j,q}-\delta_{j+1,q})\chi_{\{1\leq j\leq N_i-1\}}}{|D_{p;q}|}\delta_{i,p}\int_{\Gamma_{i;j}^-}  \hat\varphi_{i;j}^{-} ~\d \sigma\).
\end{aligned}
\end{equation}

Setting $m=n=1$ in \eqref{ujmn} and using \eqref{ujevenodd0}, we obtain that 
\begin{equation}\label{uj11}
\begin{cases}
\ds -\Delta u_{p;q;1,1}    + \sum_{i=1}^{M}  \sum_{j=1}^{N_i}
\left(\int_{D_{i;j}} u_{p;q;1,1} ~\d x\right) \chi_{D_{i;j}} =  0&  \text{in } \mathbf D,\\
\nm
\ds \ddp{u_{p;q;1,1}}{\nu}|_\pm =  \frac{1}{v}\mathcal{T}_1[u_{p;q;0,0}]  & \text{on }\Gamma^\mp_{i;j},\; 1\leq i\leq M \mbox{ and } 1\leq j\leq N_i.
\end{cases}
\end{equation}
By using \eqref{single1}, \eqref{capD'0} and \eqref{T_1expre}, we have that for $1\leq i\leq M$,
\[
\mathcal{T}_1[u_{p;q;0,0}|_{\Gamma_{i;j}^+}] = \begin{cases}
\ds -\i\frac{ \delta_{1,q}}{4\pi |D_{p;q}|} \sum_{l=1}^M\bm{e}_i^T\mathbb{S}_{\Gamma_1^+}^{-1}[\bm{e}_l] \sum_{l=1}^M \textup{Cap}(\mathbf{D})^{(\mathrm{L})}_{l,p},&\text{ if }j=1,\\
\nm
0,&\text{ if }j{\geq}2,
\end{cases}
\]
and 
$
\mathcal{T}_1[u_{p;q;0,0}|_{\Gamma_{i;j}^-}] = 0, \text{  for } 1\leq j\leq N_i.
$
Therefore, arguing as in the derivation of \eqref{uj01Di}, we have 
\begin{equation}\label{uj11Di}
\begin{aligned}
 \int_{D_{i;j}} u_{p;q;1,1}\d x&=
\frac{1}{|D_{i;j}|} \(\i\frac{ \delta_{1,q}\delta_{j,1}}{4\pi v|D_{p;q}|} \sum_{l=1}^M\textup{Cap}(\mathbf{D})^{(\mathrm{L})}_{l,i} \sum_{l=1}^M \textup{Cap}(\mathbf{D})^{(\mathrm{L})}_{p,l}\)\\
& =
\i\frac{ \delta_{1,q}\delta_{1,j}}{4\pi v|D_{i;1}||D_{p;1}|} \(\textup{Cap}(\mathbf{D})^{(\mathrm{L})} \bm{e}\bm{e}^T \textup{Cap}(\mathbf{D})^{(\mathrm{L})}\)_{p,i}.
\end{aligned}
\end{equation}
It follows from \eqref{6NUpq},  \eqref{ujcs}, \eqref{ujevenodd0}, \eqref{uj01Di} and  \eqref{uj11Di}  that
\[
\begin{aligned}
\bm{U}_{ipjq}(\omega,\delta) 
&= \(1+\frac{\omega^2}{v_\rmr^{2} |D_{i;j}|}\)\delta_{i,p} \delta_{j,q}\\
&\quad +\delta\frac{1}{|D_{i;j}| |D_{p;q}|}\(-{\delta_{1,q}\delta_{1,j}} \textup{Cap}(\mathbf{D})^{(\mathrm{L})}_{p,i} + \delta_{i,p}\delta_{j,q-1}\chi_{\{2\leq q\leq N_p\}}\int_{\Gamma_{p;q-1}^-}  \hat\varphi_{p;q-1}^{-} ~\d \sigma  \right.\\
&\left.\quad  + \delta_{i,p}\delta_{j,q}\(\chi_{\{2\leq q\leq N_p\}} \int_{\Gamma_{p;q}^+}  \hat\zeta_{p;q}^{+}~\d \sigma-\chi_{\{1\leq q\leq N_p-1\}}\int_{\Gamma_{p;q}^-}  \hat\varphi_{p;q}^{-} ~\d \sigma \)\right.\\
&\left. \quad- \delta_{i,p}\delta_{j,q+1} \chi_{\{1\leq q\leq N_p-1\}} \int_{\Gamma_{p;q+1}^+}  \hat\zeta_{p;q+1}^{+}~\d \sigma\).\\
&\quad +\i\omega\delta\frac{ \delta_{1,q}\delta_{1,j}}{4\pi v|D_{i;1}||D_{p;1}|} \(\textup{Cap}(\mathbf{D})^{(\mathrm{L})} \bm{e}\bm{e}^T \textup{Cap}(\mathbf{D})^{(\mathrm{L})}\)_{p,i} +O((\omega^2+\delta)^2).
\end{aligned}
\]
Finally, by using \eqref{cap} and \eqref{Csymmetry1}, we can conclude that \eqref{bmU} holds true.
The proof is complete.
\end{proof}

Next, we consider the $\mathbf N$ eigenpairs $(\lambda_m,\bm{a}_m)_{1\le m\le \mathbf N}$  of the generalized capacitance eigenvalue problem
\begin{equation}\label{GEP}
\mathcal{C}\bm{a}_m = \lambda_m \bm{V}\bm{a}_m, \; m = 1,2,\ldots,\mathbf N,
\end{equation}
where the eigenvectors form an orthonormal basis with respect to the inner product
\begin{equation}\label{orthonormalV}
\bm{a}_m^T\bm{V}\bm{a}_n = \delta_{m,n}.
\end{equation}
Our main result in this subsection can be established using arguments similar to those in \cite{DKLZ_JDE2026, FA_SAM_2022}, where the implicit function theorem is applied, leveraging the assumption that the eigenvalues of the generalized capacitance problem \eqref{GEP} are simple: 
\begin{equation}\label{eigenpositiveGS}
0<\lambda_1<\lambda_2<\cdots<\lambda_{\mathbf N}.
\end{equation}

\begin{thm}\label{propeigenfrequency}
	The $2\mathbf N$ eigenfrequencies $\omega_m^\pm$ have the	following the asymptotic expansions as $\delta\to 0$:
	\begin{equation}\label{eigenfrequencies}
	\omega_m^\pm(\delta) =  \pm \delta^{\frac{1}{2}}\lambda_m^{\frac{1}{2}}v_\rmr - \frac{\i \delta  v_\rmr^2 }{8\pi v} \(\hat{\bm{a}}_m^T \textup{Cap}(\mathbf{D})^{(\mathrm{L})}\bm{e}\)^2  + O(\delta^{\frac{3}{2}})\; \text{ for } m = 1,2,\ldots,\mathbf N,
	\end{equation}
	satisfying 
	$
	\omega_m^-(\delta)  = -\overline{\omega_m^+(\delta)},
	$
	where $\(\lambda_m,\bm{a}_m\)$ are the eigenpairs  of the generalized  eigenvalue problem \eqref{GEP}--\eqref{orthonormalV}, $\bm{a}^{(n)}_m$ denotes the $n$-th entry of the eigenvector $\bm{a}_m$, and  $\hat{\bm{a}}_m$ is the $M$-dimensional vector given by 
	\begin{equation}\label{outM}
	\hat{\bm{a}}_m :=\(\bm{a}_m^{(\sum_{s=0}^{i-1} N_s+1)}\)_{1\leq i\leq M} \;\mbox{ with }\; N_0 = 0. 
	\end{equation}
	Let $u_{m}$ be an eigenmode corresponding to $\omega_m^+$. Then we have
	\begin{equation}\label{eigenmode}
	u_{m}(x) = \sum_{p=1}^{M} \sum_{q=1}^{N_p} \bm{a}^{\(\sum_{s=0}^{p-1}N_s +q\)}_{m}V_{p;q}(x)+O(\delta^{\frac{1}{2}}).
	\end{equation}
\end{thm}
\begin{proof}[\bf Proof]
It follows from Propositions \ref{TCR} and \ref{prop35} that $\omega^2 = O(\delta)$. 
	Hence, setting $\beta:= \frac{\omega^2}{\delta}$ and using \eqref{bmU}, we have
	\begin{equation}\label{Veigenvector}
	\begin{aligned}
	F((\beta,\bm{x}),\omega):&=\(\frac{\beta}{\omega^2}\(\bm{I}-\bm{U}(\omega,\delta)\)\bm{V}\bm{x},\bm{x}^T\bm{V}\bm{x}-1\)\\
&	= \((-\frac{\beta}{v_\rmr^{2}} \bm{I} + \bm{V}^{-1}\mathcal{C}  - \frac{\i \omega}{ 4\pi v} \bm{V}^{-1}\bm{W} +O(\omega^2))\bm{x},\bm{x}^T\bm{V}\bm{x}-1\).
	\end{aligned}
	\end{equation}
	Then it is easy to see that $F$ is a smooth function of $\omega,\beta\in \mathbb{C}$.
	By \eqref{GEP} and \eqref{orthonormalV}, for $\omega=0$, we have $F((\lambda_m v_\rmr^2,\bm{a}_m),0)=0$ for $m=1,2,\ldots,\mathbf N$. To apply the implicit function theorem, we next show that the differential of $(\beta,\bm{x})\mapsto F((\beta,\bm{x}),0)$ is invertible at $(\beta,\bm{x}) = (\lambda_m v_\rmr^2,\bm{a}_m)$. Direct calculations show that, for $(\tilde{\beta},\tilde{\bm{x}})\in \mathbb{C}\times\mathbb{C}^{\mathbf N}$,
	\[
	\mathrm{D}F((\lambda_m v_\rmr^2,\bm{a}_m),0) (\tilde{\beta},\tilde{\bm{x}})^T =
	\begin{pmatrix}
	-\frac{\bm{a}_m}{v_\rmr^2}&-\lambda_m \bm{I}+\bm{V}^{-1}\mathcal{C}\\
	0&2\bm{a}_m^T\bm{V}
	\end{pmatrix}
	\begin{pmatrix}
	\tilde{\beta}\\
	\tilde{\bm{x}}
	\end{pmatrix} 
	=
	\begin{pmatrix}-\tilde{\beta}\frac{\bm{a}_m}{v_\rmr^2}+(-\lambda_m \bm{I}+\bm{V}^{-1}\mathcal{C})\tilde{\bm{x}}\\2\bm{a}_m^T\bm{V}\tilde{\bm{x}}\end{pmatrix}.
	\]
	Leveraging the assumption \eqref{eigenpositiveGS}, we have that $\mathrm{D}F((\lambda_m v_\rmr^2,\bm{a}_m),0)$ is invertible.
	Thus, we obtain the existence of analytic functions $\beta_m(\omega)$ and $\bm{a}_m(\omega)$ satisfying
	\begin{equation}\label{analyba}
	F((\beta_m(\omega),\bm{a}_m(\omega)),\omega) = 0,
	\end{equation}
	for $\omega\in \mathbb{C}$ in a neighborhood of zero, with $\beta_m(0) = \lambda_m v_\rmr^2$ and $\bm{a}_m(0) =  \bm{a}_m$. Furthermore, differentiating \eqref{analyba} with respect to $\omega$ at $\omega=0$, we have that
	\[
	\begin{cases}
	-\frac{\beta_m'(0)}{v_\rmr^{2}} \bm{a}_m   - \frac{\i }{4\pi v} \bm{V}^{-1}\bm{W} \bm{a}_m +\(-\lambda_m \bm{I}+ \bm{V}^{-1}\mathcal{C}\)\bm{a}'_m(0) = 0,\\
	\bm{a}'_m(0)^T\bm{V}\bm{a}_m= 0.
	\end{cases}.
	\]
	Left multiplying by $\bm{a}_m^T\bm{V}$, we obtain
	\begin{equation}\label{betaamprime0}
	\beta_m'(0) = - \frac{\i v_\rmr^2}{4\pi v} \bm{a}_m^T\bm{W}\bm{a}_m \quad \text{ and }\; \bm{a}'_m(0) = \frac{\i}{4\pi v} \sum_{n\neq m}\frac{\bm{a}_n^T \bm{W}\bm{a}_m}{\lambda_n-\lambda_m}\bm{a}_n,
	\end{equation}
	which implies that
	\begin{equation}\label{beta}
	\beta_m(\omega) = \lambda_m v_\rmr^2- \frac{\i \omega v_\rmr^2}{ 4\pi v} \bm{a}_m^T\bm{W}\bm{a}_m + O(\omega^2),
	\end{equation}
	and
	\begin{equation}\label{eigenvetor_omega}
	\bm{a}_m(\omega) = \bm{a}_m +   \frac{\i\omega}{4\pi v} \sum_{n\neq m}\frac{\bm{a}_n^T \bm{W}\bm{a}_m}{\lambda_n-\lambda_m}\bm{a}_n +O(\omega^2).
	\end{equation}
	It follows from \eqref{Wipjq} that 
	\begin{equation}\label{anwam}
	\begin{aligned}
	\bm{a}_n^T\bm{W}\bm{a}_m &= \sum_{i=1}^{M}\sum_{p=1}^{M}\sum_{j=1}^{N_i}\sum_{q=1}^{N_p}  \bm{a}_n^{(\sum_{s=0}^{i-1} N_s+j)} \(\delta_{1,q}\delta_{1,j} \(\textup{Cap}(\mathbf{D})^{(\mathrm{L})}  \bm{e}\bm{e}^T \textup{Cap}(\mathbf{D})^{(\mathrm{L})} \)_{p,i}\)  \bm{a}_m^{(\sum_{s=0}^{p-1} N_s+q)}\\
	& = \sum_{i=1}^{M}\sum_{p=1}^{M} \bm{a}_n^{(\sum_{s=0}^{i-1} N_s+1)}  \(\textup{Cap}(\mathbf{D})^{(\mathrm{L})}  \bm{e}\bm{e}^T \textup{Cap}(\mathbf{D})^{(\mathrm{L})} \)_{p,i}  \bm{a}_m^{(\sum_{s=0}^{p-1} N_s+1)}\\
	& =  \hat{\bm{a}}_n^T \textup{Cap}(\mathbf{D})^{(\mathrm{L})} \bm{e} \hat{\bm{a}}_m^T \textup{Cap}(\mathbf{D})^{(\mathrm{L})} \bm{e}.
	\end{aligned}
	\end{equation}
	Eigenfrequencies  are the solutions to the equation $\omega^2=\delta \beta_m(\omega)$, that is,
	\[
	\omega_m^+ = \delta^{\frac{1}{2}}\sqrt{\beta_m(\omega_m^+(\delta))} \mbox{ and } \omega_m^- = -\delta^{\frac{1}{2}}\sqrt{\beta_m(\omega_m^-(\delta))}.
	\]
	By using \eqref{beta} and \eqref{anwam}, we can obtain that
	\[
	\begin{aligned}
	\omega_m^\pm(\delta) &= \pm \delta^{\frac{1}{2}}\lambda_m^{\frac{1}{2}}v_\rmr \({1\mp  \frac{\i \delta^{\frac{1}{2}} \lambda_m^{\frac{1}{2}} v_\rmr }{ 4\pi \lambda_m v} \bm{a}_m^T\bm{W}\bm{a}_m + O(\delta)}\)^{\frac{1}{2}}\\
	& = \pm \delta^{\frac{1}{2}}\lambda_m^{\frac{1}{2}}v_\rmr - \frac{\i \delta  v_\rmr^2 }{8\pi v} \(\hat{\bm{a}}_m^T \textup{Cap}(\mathbf{D})^{(\mathrm{L})}\bm{e}\)^2 + O(\delta^{\frac{3}{2}}).
	\end{aligned}
	\]
From \eqref{Veigenvector} and \eqref{eigenvetor_omega}, the leading term of $\bm{s}$ in \eqref{6Nsystem} with $\bm{H}=\bm{0}$ is $\bm{V}\bm{a}_m+O(\omega)$ .
By Lemma \ref{lem32}, the eigenmode inside the resonators $\mathbf D = \bigcup_{i=1}^{M}\bigcup_{j=1}^{N_i}D_{i;j}$ can be represented as
\[
u_{m} = \sum_{p=1}^{M} \sum_{q=1}^{N_p}|D_{p;q}| \bm{a}^{\(\sum_{s=0}^{p-1}N_s +q\)}_{m}u_{p;q}+O(\omega).
\]
 The asymptotic expansion of Proposition \ref{prop35} shows that $u_{p;q} = \frac{1}{ |D_{p;q}|}\chi_{D_{p;q}} +O(\delta+\omega^2)$, which gives the result inside the resonators.
On the other hand, expanding the result of Lemma \ref{def:DTN} for small $k$ yields a harmonic interpolation between the boundaries of the resonators, that is, $V_{p;q}$ outside of the resonators. The proof is complete.
\end{proof}

\begin{rem}
	We now summarize a few key remarks.
	\begin{enumerate}
		\item[(i)] If $\mathbf{D}$ is a single Matryoshka-type resonator, i.e., $M=1$ and $\mathbf{D}=D_1$, then \eqref{eigenfrequencies} reads more explicitly as 
		\[
		\omega_m^\pm(\delta) =  \pm \delta^{\frac{1}{2}}\lambda_m^{\frac{1}{2}}v_\rmr - \i \delta\frac{  v_\rmr^2 \(\textup{Cap}(\mathbf{D})^{(\mathrm{L})}\) ^2 }{8\pi v} \(\bm{a}_m^{(1)}\)^2 + O(\delta^{\frac{3}{2}})\; \text{ for } m = 1,2,\ldots, N_1,
		\]
		which is the result obtained in \cite{DKZJLMS}. Moreover, if $\mathbf{D}$ consists of multiple single-layered resonators, i.e., $N_i=1$ for all $i=1,2,\ldots M$, 
		\[
		\omega_m^\pm(\delta) =  \pm \delta^{\frac{1}{2}}\lambda_m^{\frac{1}{2}}v_\rmr - \i \delta\frac{  v_\rmr^2 \lambda_m^2 }{8\pi v} \(\bm{a}_m^T\bm{V}\bm{e}\)^2  + O(\delta^{\frac{3}{2}})\; \text{ for } m = 1,2,\ldots,M,
		\]
		which is the result obtained in \cite{AD_SIIS2023,FA_SAM_2022}.
		
		\item[(ii)] 
		The generalized capacitance eigenvalues are simple for the single Matryoshka-type resonator of Subsection~\ref{PSA_SMTR} and for the reflection-symmetric dimer of Subsection~\ref{PSA_DMTR}. For a multiple eigenvalue, however, the Jacobian of the	augmented eigenvalue problem used above is singular, and	the preceding application of the implicit function theorem is therefore no longer valid. In this case, the resonant branches may admit Puiseux expansions; see \cite{Kong_arxiv,FA_SAM_2022,Katpbook1995,ALZ_TAMS2023}
		for related analyses and discussions.
	\end{enumerate}
	
\end{rem}

\section{Modal decompositions}\label{MSmonopolar}

In this section,  we shall provide the  modal decomposition  of the solution $u(\omega ,\delta )$ to the scattering problem \eqref{main_equation} in the cluster of Matryoshka-type resonators $\mathbf{D} = \bigcup_{i=1}^{M}\bigcup_{j=1}^{N_i}D_{i;j}$ by using the formula \eqref{eq656}.

Let 
\begin{equation}\label{Malp}
\bm{M}^{\alpha} :=\(\bm{M}^{\alpha}_{i;j}\)_{1\leq i\leq M, 1\leq j\leq N_i, }:= \(\int_{\Gamma_{i;j}^+}     \mathcal{T}_0[y^{\alpha}] ~\d\sigma(y) - \int_{\Gamma_{i;j}^-}     \mathcal{T}_0[y^{\alpha}] ~\d\sigma(y)\)_{1\leq i\leq M, 1\leq j\leq N_i}
\end{equation}
be the vector tensor in the sense that for $1\leq i_1,\ldots,i_\alpha\leq 3$,
\[
\bm{M}_{i;j;i_1,i_2,\ldots,i_\alpha}^{\alpha} = \int_{\Gamma_{i;j}^+}     \mathcal{T}_0[y^{\alpha}_{i_1,i_2,\ldots,i_\alpha}] ~\d\sigma(y) - \int_{\Gamma_{i;j}^-}     \mathcal{T}_0[y^{\alpha}_{i_1,i_2,\ldots,i_\alpha}] ~\d\sigma(y).
\]

\begin{lem}\label{FVTM}
	The first-order vector tensor $\bm{M}^{1}$ defined in \eqref{Malp} can be written component-wise as 
	\begin{equation}\label{hatMi1}
	\bm{M}^{1}_{i;j} = \delta_{1,j}\hat{\bm{M}}_i^{1} \;\mbox{ with }\; \hat{\bm{M}}_i^{1} :=  \int_{\Gamma_{1}^+}y\cdot \mathbb{S}_{\Gamma_1^+}^{-1} [\bm{e}_i] ~\d\sigma(y).
	\end{equation}
\end{lem}
\begin{proof}[\bf Proof]
	By using \eqref{Tki} and Lemma \ref{SKKS}, we have that, for any fixed $\ell = 1,2,3$,
	\begin{equation}\label{Gammai1p}
	\begin{aligned}
	\int_{\Gamma_{i;1}^+}     \mathcal{T}_0[y_{\ell}] ~\d\sigma(y) & =\int_{\Gamma_{i;1}^+} \bm{e}_i^T\(\frac{1}{2}\mathbb{I}_M+\mathbb{K}_{{\Gamma_1^+}}^{*}\)\mathbb{S}_{\Gamma_1^+}^{-1} [y_{\ell}|_{\Gamma_{1}^+}] ~\d\sigma(y)\\
	& = \int_{\Gamma_{1}^+}y_{\ell}\cdot \mathbb{S}_{\Gamma_1^+}^{-1} [\bm{e}_i] ~\d\sigma(y),
	\end{aligned}
	\end{equation}
where $y_{\ell}|_{\Gamma_{1}^+}: = \(y_{\ell}|_{\Gamma_{i;1}^+}\)_{1\leq i\leq M}$.
Similarly, from \eqref{Tkijjp1}, \eqref{TkNi}, \eqref{S^-101GS}, and Lemma \ref{SKKS}, we get
	\begin{equation}\label{T0ylijp}
	\begin{aligned}
	\int_{\Gamma_{i;j}^+}     \mathcal{T}_0[y_{\ell}] ~\d\sigma(y)& = \( e_2, \begin{pmatrix}
	-I  & 0 \\
	\nm 
	0  & I
	\end{pmatrix}\(\frac{1}{2}\mathbb{I}_2+\mathbb{K}^{*}_{i;j-1,j}\)\mathbb{S}_{i;j-1,j}^{-1}
	\begin{pmatrix}
	y_{\ell}\\
	\nm
	y_{\ell}
	\end{pmatrix}\) _{L^2(\Gamma_{i;j-1}^{-})\times L^2(\Gamma_{i;j}^{+})}\\
	& = \( \(\frac{1}{2}\mathbb{I}_2+\mathbb{K}_{i;j-1,j}\)[e_2], \mathbb{S}_{i;j-1,j}^{-1}
	\begin{pmatrix}
	y_{\ell}\\
	\nm
	y_{\ell}
	\end{pmatrix}\) _{L^2(\Gamma_{i;j-1}^{-})\times L^2(\Gamma_{i;j}^{+})}\\
	& = \( e_2, \mathbb{S}_{i;j-1,j}^{-1}
	\begin{pmatrix}
	y_{\ell}\\
	\nm
	y_{\ell}
	\end{pmatrix}\) _{L^2(\Gamma_{i;j-1}^{-})\times L^2(\Gamma_{i;j}^{+})}, \mbox{ for } 1\leq i\leq M,  \mbox{ and }\;2\leq j\leq N_i,
	\end{aligned}
	\end{equation}
	and
	\begin{equation}\label{T0ylijm}
	\begin{aligned}
	\int_{\Gamma_{i;j}^-}     \mathcal{T}_0[y_{\ell}] ~\d\sigma(y)& = \( e_1, \begin{pmatrix}
	-I  & 0 \\
	\nm 
	0  & I
	\end{pmatrix}\(\frac{1}{2}\mathbb{I}_2+\mathbb{K}^{*}_{i;j,j+1}\)\mathbb{S}_{i;j,j+1}^{-1}
	\begin{pmatrix}
	y_{\ell}\\
	\nm
	y_{\ell}
	\end{pmatrix}\) _{L^2(\Gamma_{i;j}^{-})\times L^2(\Gamma_{i;j+1}^{+})}\\
	& = \(- \(\frac{1}{2}\mathbb{I}_2+\mathbb{K}_{i;j,j+1}\)[e_1], \mathbb{S}_{i;j,j+1}^{-1}
	\begin{pmatrix}
	y_{\ell}\\
	\nm
	y_{\ell}
	\end{pmatrix}\) _{L^2(\Gamma_{i;j}^{-})\times L^2(\Gamma_{i;j+1}^{+})}\\
	& = \( e_2, 
	\mathbb{S}_{i;j,j+1}^{-1}\begin{pmatrix}
	y_{\ell}\\
	\nm
	y_{\ell}
	\end{pmatrix}\) _{L^2(\Gamma_{i;j}^{-})\times L^2(\Gamma_{i;j+1}^{+})}, \mbox{ for } 1\leq i\leq M,  \mbox{ and }\;1\leq j\leq N_i-1,
	\end{aligned}
	\end{equation}
	and 
	\begin{equation}\label{T0ylinm}
	\int_{\Gamma_{i;N_i}^-}     \mathcal{T}_0[y_{\ell}] ~\d\sigma(y) = 0.
	\end{equation}
	
Next, from \eqref{Gammai1p}--\eqref{T0ylinm}, it suffices to show that for any fixed $\ell = 1,2,3$,
	\begin{equation}\label{Mijp}	
\( e_2, \mathbb{S}_{i;j-1,j}^{-1}
\begin{pmatrix}
y_{\ell}\\
\nm
y_{\ell}
\end{pmatrix}\) _{L^2(\Gamma_{i;j-1}^{-})\times L^2(\Gamma_{i;j}^{+})}	=0
\; \mbox{ for }1\leq i\leq M, \mbox{ and }\;2\leq j\leq N_i.
	\end{equation}
	Let $u_{D_{i;j-1}'} := \mathcal{S}_{{\Gamma_{i;j-1}^{-}}} [\hat{\xi}_{i;j-1}^{-}]+\mathcal{S}_{{\Gamma_{i;j}^{+}}} [\hat{\vartheta}_{i;j}^{+}]$ be the solution to the equation
	\begin{equation}\label{equ_udijc}
	\begin{cases}
	\ds \Delta u_{D_{i;j-1}'} = 0 ,& \mbox{ in } D_{i;j-1}',\\
	u_{D_{i;j-1}'} = y_\ell,&\mbox{ on } \Gamma_{i;j-1}^-,\\
	u_{D_{i;j-1}'} = y_\ell,&\mbox{ on } \Gamma_{i;j}^+,\\
	\end{cases}
	\end{equation}
	for any fixed $1\leq i\leq M,$   and $2\leq j\leq N_i$. Thus, by the uniqueness of the Dirichlet problem \eqref{equ_udijc},  we can obtain that $u_{D_{i;j-1}'}(y) = y_\ell$ in $D_{i;j-1}'$, and 
	\begin{equation}\label{bdr_uijc}
	\begin{pmatrix}
	\hat{\xi}_{i;j-1}^{-}\\
	\nm
	\hat{\vartheta}_{i;j}^{+}
	\end{pmatrix} = 
	\mathbb{S}_{i;j-1,j}^{-1}
	\begin{pmatrix}
	y_{\ell}\\
	\nm
	y_{\ell}
	\end{pmatrix}.
	\end{equation}
	By using \eqref{0105}, \eqref{bdr_uijc} and divergence theorem, 
	we have that for any fixed $\ell = 1,2,3$,
	\[
	\begin{aligned}
	&\quad 	\( e_2, \mathbb{S}_{i;j-1,j}^{-1}
	\begin{pmatrix}
	y_{\ell}\\
	\nm
	y_{\ell}
	\end{pmatrix}\) _{L^2(\Gamma_{i;j-1}^{-})\times L^2(\Gamma_{i;j}^{+})} = \int_{\Gamma_{i;j}^+}     \hat{\vartheta}_{i;j}^{+} ~\d\sigma\\
	&=\int_{\Gamma_{i;j}^{+}}  \(  \mathcal{K}^{*}_{\Gamma_{i;j}^{+},\Gamma_{i;j-1}^{-}}[\hat\xi_{i;j-1}^{-}] +\(\frac{I}{2}+\mathcal{K}_{{\Gamma_{i;j}^{+}}}^{*}\)[\hat\vartheta_{i;j}^{+}]\)~\d \sigma\\
	& = \int_{\Gamma_{i;j}^+}\ddp{u_{D_{i;j-1}'}}{\nu}|_+ ~\d\sigma= \int_{\Gamma_{i;j}^+}\nu_\ell ~\d\sigma= 0\;\mbox{ for }1\leq i\leq M, \mbox{ and }\;2\leq j\leq N_i.
	\end{aligned}
	\]
	The proof is complete.
\end{proof}

We next derive an asymptotic expansion of the solution $u_h(\omega,\delta)$ to the variational problem \eqref{Lax_Milgram_solu} with the plane wave $u^{\textup{in}}(x) = \e^{\i k x\cdot d}$, where $d$ is a unit vector in $\mathbb{R}^3$.


\begin{prop}
The following asymptotic expansion for the vector $\bm{H}(\omega,\delta)$ of \eqref{6Nsystem} defined in \eqref{xF} and \eqref{Hij} holds:	
\begin{equation}\label{Lax_Milgram_solu_asym_expa}
{H}_{i;j}(\omega,\delta) = \delta \frac{\delta_{1,j}}{|D_{i;1}|} \left[u^{\textup{in}}(0) \(1- \frac{ \i\omega}{4\pi v}  \bm{e}^T \textup{Cap}(\mathbf{D})^{(\mathrm{L})}\bm{e} \) \(\textup{Cap}(\mathbf{D})^{(\mathrm{L})}\bm{e}\)^{(i)} -   \hat{\bm{M}}_i^{1} \cdot\nabla u^{\textup{in}}(0)\right] +O((\omega^2+\delta)\delta),
\end{equation}
where $\hat{\bm{M}}_i^{1}$ is given in \eqref{hatMi1}, and 
$
\ds \hat{\bm{M}}_i^{1} \cdot\nabla u^{\textup{in}}(0)  = \sum_{\ell=1}^3  \partial_{x_{\ell}} u^{\textup{in}}(0)  \int_{\Gamma_{1}^+}y_\ell\cdot \mathbb{S}_{\Gamma_1^+}^{-1} [\bm{e}_i] ~\d\sigma(y).
$
\end{prop}
\begin{proof}[\bf Proof]
	We consider the strong form of the variational problem \eqref{Lax_Milgram_solu}
	\begin{equation} \label{Lax_Milgram_solu_strong}
	\begin{cases}
	\ds - \Delta u_h  - \frac{\omega^2}{v_\rmr^2} u_h + \sum_{i=1}^M \sum_{j=1}^{N_i} \(\int_{D_{i;j}}u_h~\d x \)\chi_{D_{i;j}} = 0 & \text{in  }\mathbf D, \\
	\nm
	\ds   \ddp{u_h}{\nu}|_\mp -\delta \mathcal{T}^k[u_h] =\delta\ddp{u^{\textup{in}}}{\nu}- \delta \mathcal{T}^k[u^{\textup{in}}] & \text{on }\Gamma^\pm_{i;j},\; 1\leq i\leq M \mbox{ and } 1\leq j\leq N_i.
	\end{cases}
	\end{equation}
	Using the Taylor expansions of the plane wave ${u}^{\textup{in}}$ about $x=0$ and $\omega = 0$, respectively, we have
	\begin{equation}\label{tayloruin}
	{u}^{\textup{in}}(x) = \sum_{m=0}^{+\infty}\frac{1}{m!} \nabla^{m}{u}^{\textup{in}}(0)\cdot x^{m} = \sum_{m=0}^{+\infty}\omega^m  {u}^{\textup{in}}_m(x),
	\end{equation}
	where $\nabla^{m}{u}^{\textup{in}}(0)\cdot x^{m}:=\sum_{1\le {i_1},{i_2},\ldots,{i_m} \le3} x_{i_1}x_{i_2}\cdots x_{i_m}\partial^m_{x_{i_1}x_{i_2}\cdots x_{i_m}} {u}^{\textup{in}}(0)$,  ${u}^{\textup{in}}_m(x) = \frac{1}{m!} \(\i \frac{x\cdot {d}}{v}\)^m$. 
	Then, we have 
	\begin{equation}\label{pwave_AE}
	\omega^m  {u}^{\textup{in}}_m(x) = \frac{1}{m!}\nabla^{m}{u}^{\textup{in}}(0)\cdot x^{m}\,\mbox{ and }\, {u}^{\textup{in}}_0(x) = {u}^{\textup{in}}(0)=1.
	\end{equation}
	It then follows from \eqref{T_0expre} that
	\[
	\begin{aligned}
	\left.\(- \delta \mathcal{T}^k[u^{\textup{in}}] + \delta\ddp{u^{\textup{in}}}{\nu}\)\right|_{\Gamma^\pm_{i;j}}
	 =
	\begin{cases}
	\ds -\delta u^{\textup{in}}(0)\sum_{l=1}^M\bm{e}_i^T\mathbb{S}_{\Gamma_1^+}^{-1}[\bm {e}_l]   + O(\omega\delta), &\text{ on } \Gamma_{i;1}^+, 1\leq i\leq M,\\
	\nm
	\ds O(\omega\delta), &\text{ otherwise}.
	\end{cases}
	\end{aligned}
	\]
Therefore, one can make the ansatz
	\[
	u_h(\omega,\delta) =\sum_{m=0}^{+\infty} \sum_{n=1}^{+\infty} \omega^m\delta^n v_{m,n}.
	\]
	Inserting this expression into \eqref{Lax_Milgram_solu_strong} and matching powers of $\omega$ and $\delta$, we obtain
	\begin{equation}\label{vmn}
	\begin{cases}
	\ds - \Delta v_{m,n}   + \sum_{i=1}^M\sum_{j=1}^{N_i} \(\int_{D_{i;j}}v_{m,n}~\d x \)\chi_{D_{i;j}} = \frac{1}{v^2_{\rmr}}v_{m-2,n}, & \text{in  } \mathbf D, \\
	\nm
	\ds   \ddp{v_{m,n}}{\nu}|_\mp  = \sum_{s=0}^m \frac{1}{v^s} \mathcal{T}_s[v_{m-s,n-1}]+\(\nabla u_m^{\textup{in}}(x)\cdot \nu- \sum_{s=0}^m \frac{1}{v^s} \mathcal{T}_s[u^{\textup{in}}_{m-s}]  \)\delta_{n,1} , & \text{on }\Gamma^\pm_{i;j},\; 1\leq i\leq M \mbox{ and } 1\leq j\leq N_i,
	\end{cases}
	\end{equation}
	where $v_{m,n}=0$ for  $m<0$ or $n<1$.
 
 Setting $m=0$ and $n=1$ in \eqref{vmn}, integrating by parts on $D_{i;j}$ and using \eqref{capD'0} and \eqref{T_0expre}, we have
	\[
	\int_{D_{i;j}}v_{0,1}~\d x = \frac{u^{\textup{in}}(0)}{|D_{i;1}|}\delta_{1,j} \sum_{l=1}^M \textup{Cap}(\mathbf{D})^{(\mathrm{L})}_{l,i}.
	\]
	
	Setting $m=n=1$ in \eqref{vmn}, and using \eqref{pwave_AE}, we get
	\[
	\begin{cases}
	\ds - \Delta v_{1,1}   + \sum_{i=1}^M\sum_{j=1}^{N_i} \(\int_{D_{i;j}}v_{1,1}~\d x \)\chi_{D_{i;j}} = 0 & \text{in  } \mathbf D, \\
	\nm
	\ds   \ddp{v_{1,1}}{\nu}|_\mp  = \frac{1}{\omega}\nabla u^{\textup{in}}(0)\cdot \nu -   \frac{1}{\omega}\mathcal{T}_0[\nabla u^{\textup{in}}(0)\cdot x] -  \frac{u^{\textup{in}}(0)}{v} \mathcal{T}_1[1] 
	& \text{on }\Gamma^\pm_{i;j},\; 1\leq i\leq M \mbox{ and } 1\leq j\leq N_i.
	\end{cases}
	\]
	It follows from \eqref{T_1expre} that for $1\leq i\leq M$,
	\[
		\mathcal{T}_1[1|_{\Gamma_{i;j}^+}] = \begin{cases}
	\ds -\frac{ \i}{4\pi } \sum_{l=1}^M\bm{e}_i^T\mathbb{S}_{\Gamma_1^+}^{-1}[\bm{e}_l] \sum_{p=1}^M\sum_{l=1}^M \textup{Cap}(\mathbf{D})^{(\mathrm{L})}_{p,l}&\text{ if }j=1,\\
	\nm
	0&\text{ if }j{\geq}2,
	\end{cases}
	\]
	and 
$
	\mathcal{T}_1[1|_{\Gamma_{i;j}^-}] = 0,$  for $ 1\leq j\leq N_i.
$
	Therefore, arguing as in the derivation of \eqref{uj01Di}, we have
	\[
		\begin{aligned}
	& \quad \int_{D_{i;j}} v_{1,1}~\d x = \frac{1}{|D_{i;j}|}\(\int_{\Gamma_{i;j}^+}  \(\frac{1}{\omega}\nabla u^{\textup{in}}(0)\cdot \nu -   \frac{1}{\omega}\mathcal{T}_0[\nabla u^{\textup{in}}(0)\cdot x] -  \frac{u^{\textup{in}}(0)}{v} \mathcal{T}_1[1]\)~\d \sigma(x) \right.\\
	&\left.\quad\quad \quad \quad \quad	-\int_{ \Gamma_{i;j}^-}  \(\frac{1}{\omega}\nabla u^{\textup{in}}(0)\cdot \nu -   \frac{1}{\omega}\mathcal{T}_0[\nabla u^{\textup{in}}(0)\cdot x] -  \frac{u^{\textup{in}}(0)}{v} \mathcal{T}_1[1]\)~\d \sigma(x)
	\)\\
	&= -\frac{1}{\omega|D_{i;j}|}\(\int_{\Gamma_{i;j}^+} \mathcal{T}_0[ x] ~\d \sigma(x) - \int_{ \Gamma_{i;j}^-} \mathcal{T}_0[ x] ~\d \sigma(x) \)\cdot\nabla u^{\textup{in}}(0)  -  \frac{ \i\delta_{1,j} }{4\pi v|D_{i;j}|}u^{\textup{in}}(0) \(\textup{Cap}(\mathbf{D})^{(\mathrm{L})}\bm{e} \)^{(i)} \bm{e}^T \textup{Cap}(\mathbf{D})^{(\mathrm{L})}\bm{e},
	\end{aligned}
	\] 
	where we have used the fact that $\int_{\Gamma_{i;j}^\pm}  \nabla u^{\textup{in}}(0)\cdot \nu ~\d \sigma = 0$.
Furthermore, by \eqref{Malp} and Lemma \ref{FVTM}, we obtain
\[
\begin{aligned}
\int_{D_{i;j}} v_{1,1}~\d x 
&= -\frac{1}{\omega|D_{i;j}|}\bm{M}^{1}_{i;j}\cdot\nabla u^{\textup{in}}(0)  -  \frac{ \i\delta_{1,j}}{4\pi v|D_{i;j}|} {u^{\textup{in}}(0)} \(\textup{Cap}(\mathbf{D})^{(\mathrm{L})}\bm{e} \)^{(i)} \bm{e}^T \textup{Cap}(\mathbf{D})^{(\mathrm{L})}\bm{e}\\
& = -\frac{\delta_{1,j}}{\omega|D_{i;j}|}\hat{\bm{M}}_i^{1}\cdot\nabla u^{\textup{in}}(0)  - {u^{\textup{in}}(0)} \frac{ \i\delta_{1,j}}{4\pi v|D_{i;j}|} \(\textup{Cap}(\mathbf{D})^{(\mathrm{L})}\bm{e} \)^{(i)} \bm{e}^T \textup{Cap}(\mathbf{D})^{(\mathrm{L})}\bm{e}.
\end{aligned}
\]
The proof is complete.
\end{proof}

\begin{prop}
	The solution $\bm{s}(\omega,\delta)$ to \eqref{6Nsystem}  has the following asymptotic modal decomposition as $\omega,\delta \rightarrow 0$:
	\begin{equation}\label{eq881}
	\begin{aligned}
	\bm{s} (\omega,\delta)
	& =-\sum_{m=1}^{\mathbf N} G_{m}(\omega,\delta) \bm{V}\bm{a}_m(\omega),
	\end{aligned}
	\end{equation}
	where 
	\begin{equation}\label{Gmwd}
	G_{m}(\omega,\delta):=\frac{\delta	 g_m^0(\omega)
		u^{\textup{in}}(0)   +\delta  g_m^1(\omega) \cdot\nabla u^{\textup{in}}(0) +O((\omega^2+\delta)\delta)}{\omega^2 - |\omega_m^{\pm}(\delta)|^2 -2\i \omega\Im(\omega_m^{\pm}(\delta))},
	\end{equation}
	with 
	\begin{equation}\label{g0g1}
	g_m^0(\omega):=  v_{\rmr}^2\(1- \frac{ \i\omega}{4\pi v}  \bm{e}^T \textup{Cap}(\mathbf{D})^{(\mathrm{L})}\bm{e} \) \hat{\bm{a}}_{m}(\omega)^{T} \textup{Cap}(\mathbf{D})^{(\mathrm{L})}\bm{e},
	\end{equation}
	and 
	\begin{equation}\label{g1}
	g_m^1(\omega):=  -v_{\rmr}^2 \hat{\bm{a}}^{T}_{m}  \hat{\bm{M}}^1\;\mbox{ with }\; \hat{\bm{M}}^1: = (\hat{\bm{M}}_i^{1})_{1\leq i\leq M}.
	\end{equation}
\end{prop}
\begin{proof}[\bf Proof]
	Set $\beta:= \frac{\omega^2}{\delta}$, $\bm{y}: = \bm{V}^{-1}\bm{s}$, $\mathcal{G}(\omega,\beta):= \frac{\beta}{\omega^2}\(\bm{I}-\bm{U}(\omega,\frac{\omega^2}{\beta})\)\bm{V}$, and $\hat{\bm{H}}:=\frac{1}{\delta}\bm{H}$. 
	Then the linear system \eqref{6Nsystem} can be rewritten as
	\begin{equation}\label{NNlinear}
	\mathcal{G}(\omega,\beta) \bm{y} = \hat{\bm{H}}.
	\end{equation}
	Decomposing $\bm{y} = \bm{y} (\omega,\delta)$ onto the basis $(\bm{a}_m(\omega ))_{1\leq m\leq \mathbf N}$ with corresponding coefficients $(y_m(\omega,\delta))_{1\leq m\leq \mathbf N}$ yields that
	\begin{equation}\label{eq45}
	\bm{y} (\omega,\delta) = \sum_{m=1}^{\mathbf N} y_m(\omega,\delta) \bm{a}_m(\omega ).
	\end{equation}
	This, together with \eqref{analyba}, implies that
	\begin{equation}\label{eq880}
	\mathcal{G}(\omega,\beta) \bm{y} = \sum_{m=1}^{\mathbf N} y_m(\omega,\delta) (\mathcal{G}(\omega,\beta)- \mathcal{G}(\omega,\beta_m(\omega))) \bm{a}_m(\omega).
	\end{equation}
	By using \eqref{Veigenvector}, we have
	\begin{equation}\label{eqn47}
	(\mathcal{G}(\omega,\beta)- \mathcal{G}(\omega,\beta_m(\omega))) \bm{a}_m(\omega) = -\frac{\beta-\beta_m(\omega)}{v_\rmr^2}(\bm{a}_m(\omega)+O(\omega^2)+O(\delta)).
	\end{equation}
	Taking the inner product of \eqref{NNlinear} with
	$\bm{a}_n(\omega)^T\bm{V}$, and using
	\eqref{eq880}--\eqref{eqn47}, together with $\bm{a}_n(\omega)^T\bm{V}\bm{a}_m(\omega) = \delta_{m,n}+O(\omega^2),$ which follows from \eqref{orthonormalV} and \eqref{eigenvetor_omega}, yields
	$
	(\beta-\beta_m(\omega))y_m(\omega,\delta) = -{v_\rmr^2}\bm{a}_m(\omega)^T\bm{V}\hat{\bm{H}} +O(\omega^2)+O(\delta).
	$	
From \eqref{eigenvetor_omega} and \eqref{eq45}, we have
	\begin{equation}\label{samTVHVAmw}
	\begin{aligned}
		\bm{s} (\omega,\delta) &=\bm{V}\bm{y} (\omega,\delta)  =-\sum_{m=1}^{\mathbf N} \frac{v_\rmr^2}{\beta-\beta_m(\omega)} \(\bm{a}_m(\omega)^T\bm{V}\hat{\bm{H}} +O(\omega^2+\delta)\)\bm{V} \bm{a}_m(\omega) \\
		& = -\sum_{m=1}^{\mathbf N} \frac{v_\rmr^2}{\omega^2-\delta\beta_m(\omega)} \(\bm{a}_m(\omega)^T\bm{V}{\bm{H}} +O(\delta\omega^2+\delta^2)\) \bm{V}\bm{a}_m(\omega).
	\end{aligned}
	\end{equation}
	By using  Lemma \ref{symmetric_res} and following a similar argument to the proof of \cite[Proposition 23]{FA_SAM_2022}, we have
	\begin{equation}\label{wmpm}
	\begin{aligned}
	\omega^2-\delta\beta_m(\omega)& = \(\omega - \omega_m^+(\delta)\)\(\omega - \omega_m^-(\delta)\)\(1 + O(\delta)\)\\
	& = \(\omega^2 - |\omega_m^{\pm}(\delta)|^2 -2\i \omega\Im(\omega_m^{\pm}(\delta))\)\(1 + O(\delta)\).
	\end{aligned}
	\end{equation}
	Furthermore, 	it follows from \eqref{Lax_Milgram_solu_asym_expa} that
	\begin{equation}\label{amTVH}
	\begin{aligned}
	&\quad \bm{a}_m(\omega)^T\bm{V}\bm{H} =  
	\sum_{i=1}^M\sum_{j=1}^{N_i}	
	\bm{a}_{m}(\omega)^{(\sum_{s=0}^{i-1} N_s+j)}|D_{i;j}|{H}_{i;j}\\
	& = \delta	
	u^{\textup{in}}(0) \(1- \frac{ \i\omega}{4\pi v}  \bm{e}^T \textup{Cap}(\mathbf{D})^{(\mathrm{L})}\bm{e} \) \hat{\bm{a}}_m(\omega)^T\textup{Cap}(\mathbf{D})^{(\mathrm{L})}\bm{e}  -\delta  \hat{\bm{a}}_{m}^{T}  \hat{\bm{M}}^1 \cdot\nabla u^{\textup{in}}(0) +O((\omega^2+\delta)\delta)\\
	\end{aligned}
	\end{equation}
	Substituting \eqref{wmpm} and \eqref{amTVH} into \eqref{samTVHVAmw} concludes the proof.
\end{proof}

\begin{thm}\label{modedeco_thm}
The total field $u(\omega ,\delta )$ associated with the scattering problem \eqref{main_equation} has the following asymptotic modal decomposition in the cluster of Matryoshka-type resonators $\mathbf{D} = \bigcup_{i=1}^{M}\bigcup_{j=1}^{N_i}D_{i;j}$ as $\omega,\delta \rightarrow 0$:
	\begin{equation}\label{modedecototalu}
	\begin{aligned}
		u(\omega,\delta ) 
=-\sum_{m=1}^{\mathbf N} G_{m}(\omega,\delta)
\left[\sum_{p=1}^M \sum_{q=1}^{N_p} \bm{a}_m(\omega)^{(\sum_{s=0}^{p-1}N_s+q)}\chi_{D_{p;q}}+O(\omega^2+\delta)\right]
+O(\delta),
	\end{aligned}
	\end{equation}
	where $ G_{m}(\omega,\delta)$ is given by \eqref{Gmwd}.
\end{thm}
\begin{proof}[\bf Proof]
The proof follows directly by substituting \eqref{ujcs},
\eqref{ujevenodd0}, \eqref{Lax_Milgram_solu_asym_expa}, and
\eqref{eq881} into \eqref{eq656}.
\end{proof}

\section{Point scatterer approximations}\label{section5}

In this section, we compute the leading asymptotics of the far-field pattern for the scattered wave generated by the cluster of Matryoshka-type resonators $\mathbf{D} = \bigcup_{i=1}^{M}\bigcup_{j=1}^{N_i}D_{i;j}$ in the subwavelength regime. 
The generic case of Matryoshka-type resonator clusters is treated in subsection \ref{PSA_MRC}, where the far field of the scattered field is computed in Theorem \ref{multipole_expansion}. 
We find that in this generic situation, the cluster of Matryoshka-type resonators behaves in the far field as a monopole scatterer as the frequency $\omega$ gets close to any of the resonant frequencies $\omega_m^{\pm}(\delta)$:
$u^{\textup{s}}$ is approximately proportional to the fundamental solution $G_k(x)$ as $|x|\to+\infty$.  Then, the result obtained for the cluster of Matryoshka-type resonators $\mathbf{D} = \bigcup_{i=1}^{M}\bigcup_{j=1}^{N_i}D_{i;j}$ is applied to the case $M=1$ with a single Matryoshka-type resonator in subsection \ref{PSA_SMTR}, and finally to a dimer of two identical $N$-layer (i.e., $M=2$ and $N_1 = N_2=N$) Matryoshka-type resonators in subsection \ref{PSA_DMTR}. 
We emphasize that, in both cases,  the simplicity \eqref{eigenpositiveGS} of the eigenvalues of the generalized capacitance matrix is automatically satisfied.

\subsection{Point scatterer approximation for Matryoshka-type resonator clusters}\label{PSA_MRC}
Let 
\begin{equation}\label{hatMalp}
\hat{\bm{M}}^{\alpha}(\omega):=(\hat{\bm{M}}_i^{\alpha}(\omega))_{1\leq i\leq M}:=\(\int_{\Gamma_{1}^+}  y^\alpha \cdot (\mathbb{S}_{\Gamma_1^+}^{k} )^{-1}[ \bm{e}_i] ~\d \sigma(y)\)_{1\leq i\leq M},
\end{equation}
be the vector tensor in the sense that for $1\leq i_1,\ldots,i_\alpha\leq 3$,
\[
\hat{\bm{M}}_{i;i_1,i_2,\ldots,i_\alpha}^{\alpha} (\omega)= \int_{\Gamma_{1}^+}     y^{\alpha}_{i_1,i_2,\ldots,i_\alpha} \cdot (\mathbb{S}_{\Gamma_1^+}^{k} )^{-1}[ \bm{e}_i] ~\d\sigma(y)
\]
where $y^\alpha|_{\Gamma_{1}^+}: = \(y^\alpha|_{\Gamma_{i;1}^+}\)_{1\leq i\leq M}$. Moreover, we denote $\hat{\bm{M}}^{\alpha}:=\hat{\bm{M}}^{\alpha}(0)$.

\begin{lem}[see \cite{FA_SAM_2022}]
	The fundamental solution $G_k(x - y)$, defined in \eqref{fundamentalk},  has the following asymptotic multipole expansion as $ \omega \to 0 $, $ |x| \to +\infty $ and $ |y| = {O}(1) $: 
	\begin{equation}\label{fundamentalsol}
	G_k(x - y) = \sum_{\alpha=0}^{\ell} \frac{(-1)^\alpha}{\alpha!} \nabla^\alpha G_k(x) \cdot y^\alpha + O\(|x|^{-1}\( {|x|^{-\ell-1}}+\omega^{\ell+1}  \)\), \;\mbox{ for any }\;\ell  \in \mathbb{N}.
	\end{equation}
\end{lem}

\begin{thm} \label{multipole_expansion}
	The scattered field associated with \eqref{main_equation} admits the following asymptotic expansion as  $|x|\to+\infty$, $\omega\to 0 $ and $\delta\to 0$:
	\begin{equation}\label{us_multipole_expansion}
	\begin{aligned}
	u^{\textup{s}}(x)&=\sum_{m=1}^{\mathbf N} G_{m}(\omega,\delta) \left[\hat{\bm{a}}_m(\omega)^T      \left[\(1- \frac{ \i\omega}{4\pi v}    \bm{e}^T \textup{Cap}(\mathbf{D})^{(\mathrm{L})} \bm{e} \)\textup{Cap}(\mathbf{D})^{(\mathrm{L})} \bm{e} G_k(x)   + \hat{\bm{M}}^{1}\cdot\nabla G_k(x)  \right]  + O(|x|^{-1}(\omega^2+|x|^{-2}))\right]\\
	& \quad+  \left[  \(1- \frac{ \i\omega}{4\pi v}  \bm{e}^T \textup{Cap}(\mathbf{D})^{(\mathrm{L})} \bm{e} \)\bm{e}^T \textup{Cap}(\mathbf{D})^{(\mathrm{L})} \bm{e}u^{\textup{in}}(0) -\bm{e}^T \hat{\bm{M}}^{1} \cdot\nabla u^{\textup{in}}(0)\right] G_k(x)\\
	&\quad +u^{\textup{in}}(0) \bm{e}^T  \hat{\bm{M}}^{1}\cdot\nabla G_k(x) +O(|x|^{-1}(\omega^2+\delta+|x|^{-2})),
	\end{aligned}
	\end{equation}	
	where $ G_{m}(\omega,\delta)$ is given by \eqref{Gmwd}, and the $M$-dimensional vector $\hat{\bm{a}}_m(\omega)$ is given by 
	\begin{equation}\label{outMw}
	\hat{\bm{a}}_m(\omega) :=\(\bm{a}_m(\omega)^{(\sum_{s=0}^{i-1} N_s+1)}\)_{1\leq i\leq M}.
	\end{equation}
\end{thm}
\begin{proof}[\bf Proof]
	In view of \eqref{ext_prob_solu}, we have that in the regime $\omega\to 0 $,
	\begin{equation}\label{usc}
	u^{\textup{s}}(x) = (u-u^{\textup{in}})(x) =\sum_{i=1}^M  \mathcal{S}_{\Gamma_{i;1}^+}^{k} \left[\bm{e}_i^T(\mathbb{S}_{\Gamma_1^+}^{k} )^{-1}[(u-u^{\textup{in}})|_{\Gamma_1^+}]\right](x), \quad  \forall x\in D_0^c,
	\end{equation}
	where $(u-u^{\textup{in}})|_{\Gamma_1^+}: = \((u-u^{\textup{in}})|_{\Gamma_{i;1}^+}\)_{1\leq i\leq M}$.
	It follows from \eqref{modedecototalu} and \eqref{outMw} that
	\begin{equation}\label{esu}
	\begin{aligned}
	\bm{e}_i^T(\mathbb{S}_{\Gamma_1^+}^{k} )^{-1}[u|_{\Gamma_1^+}]
	& = -\sum_{m=1}^{\mathbf N} G_m(\omega,\delta) \left[\bm{e}_i^T(\mathbb{S}_{\Gamma_1^+}^{k} )^{-1} [\hat{\bm{a}}_m(\omega)]+O(\omega^2+\delta)\right]+O(\delta). 
	\end{aligned}
	\end{equation}
From \eqref{hatMalp}, we have
\[
\begin{aligned}
\hat{\bm{M}}_i^{0}(\omega) 
& = \int_{\Gamma_{1}^+}\bm{e}^T   \mathbb{S}_{\Gamma_1^+}^{-1}[\bm{e}_i] ~\d \sigma- \frac{\omega}{v} \int_{\Gamma_{1}^+}\bm{e}^T   \mathbb{S}_{\Gamma_1^+}^{-1} \mathbb{S}_{\Gamma_1^+,1} \mathbb{S}_{\Gamma_1^+}^{-1}[\bm{e}_i] ~\d \sigma +O(\omega^2)\\
&= -(\textup{Cap}(\mathbf{D})^{(\mathrm{L})} \bm{e})^{(i)} +\frac{ \i\omega}{4\pi v} (\textup{Cap}(\mathbf{D})^{(\mathrm{L})} \bm{e})^{(i)}   \bm{e}^T \textup{Cap}(\mathbf{D})^{(\mathrm{L})} \bm{e}+O(\omega^2),
\end{aligned}
\]
which means that
\begin{equation}\label{hatM0w}
\hat{\bm{M}}^{0}(\omega) =  \(-1+ \frac{ \i\omega}{4\pi v}    \bm{e}^T \textup{Cap}(\mathbf{D})^{(\mathrm{L})} \bm{e} \)\textup{Cap}(\mathbf{D})^{(\mathrm{L})} \bm{e}+O(\omega^2),
\end{equation}	
and by using   $\omega(\omega+|x|^{-1})\leq \frac{3}{2}(\omega^2+|x|^{-2})$,
\begin{equation}\label{hbmw}
\hat{\bm{M}}^{1}(\omega)\cdot\nabla G_k(x) =\hat{\bm{M}}^{1}\cdot\nabla G_k(x) + O(\omega)O(|x|^{-1}(\omega+|x|^{-1})) = \hat{\bm{M}}^{1}\cdot\nabla G_k(x) + O(|x|^{-1}(\omega^2+|x|^{-2})).
\end{equation}
	Thus, by using \eqref{fundamentalsol} and \eqref{hbmw},  we have that as $|x|\to+\infty$, $\omega\to 0 $ and $\delta\to 0$,
	\begin{equation}\label{Sam}
	\begin{aligned}
	&\quad \sum_{i=1}^M  \mathcal{S}_{\Gamma_{i;1}^+}^{k} \left[\bm{e}_i^T(\mathbb{S}_{\Gamma_1^+}^{k} )^{-1}[\hat{\bm{a}}_m(\omega)]\right](x)\\
	& = \sum_{\alpha=0}^{1} \frac{(-1)^\alpha}{\alpha!}  \(\sum_{i=1}^M \int_{\Gamma_{i;1}^+}y^\alpha \(   \bm{e}_i^T(\mathbb{S}_{\Gamma_1^+}^{k} )^{-1} [\hat{\bm{a}}_m(\omega)](y)\) ~\d \sigma(y)\)\cdot \nabla^\alpha G_k(x) +O(|x|^{-1}( {|x|^{-2}}+\omega^{2}  ))
	\\
	& = \sum_{\alpha=0}^{1} \frac{(-1)^\alpha}{\alpha!}  \hat{\bm{a}}_m(\omega)^T  \hat{\bm{M}}^{\alpha}(\omega)\cdot \nabla^\alpha G_k(x) 
	+ O(|x|^{-1}( {|x|^{-2}}+\omega^{2} ))\\
	& =    \hat{\bm{a}}_m(\omega)^T  \(\hat{\bm{M}}^{0}(\omega) G_k(x) -   \hat{\bm{M}}^{1}\cdot \nabla G_k(x)\) 
	+ O(|x|^{-1}( {|x|^{-2}}+\omega^{2} )),
	\end{aligned}
	\end{equation}
where we used the following identity
	\begin{equation}\label{amTMalpha}
	\begin{aligned}
	&\quad \sum_{i=1}^M\int_{\Gamma_{i;1}^+} y^\alpha \(   \bm{e}_i^T(\mathbb{S}_{\Gamma_1^+}^{k} )^{-1} [\hat{\bm{a}}_m(\omega)](y)\) ~\d \sigma(y) = \(y^\alpha,(\mathbb{S}_{\Gamma_1^+}^{k} )^{-1} [\hat{\bm{a}}_m(\omega)] \)_{\mathbf{L}^2(\Gamma_{1}^+)}\\
	& =\sum_{i=1}^M\hat{\bm{a}}^{(i)}_m(\omega) \(y^\alpha,(\mathbb{S}_{\Gamma_1^+}^{k} )^{-1} [\bm{e}_i] \)_{\mathbf{L}^2(\Gamma_{1}^+)} =\hat{\bm{a}}_m(\omega)^T\hat{\bm{M}}^{\alpha}(\omega).
	\end{aligned}
	\end{equation}
	Moreover, we can obtain that when $\omega<v_{\rm r}\sqrt{\delta\lambda_1}/2$, all $G_m(\omega,\delta)$ are $O(1)$, so the terms of order $\delta|x|^{-1}\sum_{m=1}^{\mathbf N} G_m(\omega,\delta)$ are absorbed into the overall $O(\delta|x|^{-1})$ remainder, and when $\omega\ge v_{\rm r}\sqrt{\delta\lambda_1}/2$, the bound $\delta=O(\omega^2)$ allows them to be absorbed into the corresponding modal remainders $G_m(\omega,\delta) O(\omega^2|x|^{-1})$.
	Therefore, in view of \eqref{esu}--\eqref{Sam}, we have
	\begin{equation}\label{uscu}
	\begin{aligned}
	&\quad \sum_{i=1}^M  \mathcal{S}_{\Gamma_{i;1}^+}^{k} \left[\bm{e}_i^T(\mathbb{S}_{\Gamma_1^+}^{k} )^{-1}[u|_{\Gamma_1^+}]\right](x)\\
& =\sum_{m=1}^{\mathbf N} G_{m}(\omega,\delta) \left[\hat{\bm{a}}_m(\omega)^T      \left[\(1- \frac{ \i\omega}{4\pi v}    \bm{e}^T \textup{Cap}(\mathbf{D})^{(\mathrm{L})} \bm{e} \)\textup{Cap}(\mathbf{D})^{(\mathrm{L})} \bm{e} G_k(x)   + \hat{\bm{M}}^{1}\cdot\nabla G_k(x)  \right]  + O(|x|^{-1}(\omega^2+|x|^{-2}))\right]\\
&\quad 
+O(|x|^{-1}\delta).
	\end{aligned}
	\end{equation}

We next expand the term  $\ds-\sum_{i=1}^M  \mathcal{S}_{\Gamma_{i;1}^+}^{k} \left[\bm{e}_i^T(\mathbb{S}_{\Gamma_1^+}^{k} )^{-1}[u^{\textup{in}}|_{\Gamma_1^+}]\right](x)$ of \eqref{usc}. From \eqref{series-s}, \eqref{T1fi1+} and \eqref{tayloruin}, we have
	 \begin{equation}\label{eitskm1uin}
	 \begin{aligned}
	 \bm{e}_i^T(\mathbb{S}_{\Gamma_1^+}^{k} )^{-1}[u^{\textup{in}}|_{\Gamma_1^+}] &= \bm{e}_i^T\(\mathbb{S}_{\Gamma_1^+}^{-1}[u^{\textup{in}}|_{\Gamma_1^+}] - \frac{\omega}{v} \mathbb{S}_{\Gamma_1^+}^{-1} \mathbb{S}_{\Gamma_1^+,1} \mathbb{S}_{\Gamma_1^+}^{-1}[u^{\textup{in}}|_{\Gamma_1^+}]\)+O(\omega^2)\\
	 & = u^{\textup{in}}(0)\bm{e}_i^T \mathbb{S}_{\Gamma_1^+}^{-1}[\bm{e}] + \bm{e}_i^T\(\nabla u^{\textup{in}}(0)\cdot \mathbb{S}_{\Gamma_1^+}^{-1}[y|_{\Gamma_1}]\) - u^{\textup{in}}(0)\frac{\omega}{v} \bm{e}_i^T \mathbb{S}_{\Gamma_1^+}^{-1} \mathbb{S}_{\Gamma_1^+,1} \mathbb{S}_{\Gamma_1^+}^{-1}[\bm{e}]+O(\omega^2)\\
	 & = u^{\textup{in}}(0) \(1- \frac{ \i\omega}{4\pi v}  \bm{e}^T \textup{Cap}(\mathbf{D})^{(\mathrm{L})} \bm{e} \)\sum_{p=1}^M \bm{e}_i^T \mathbb{S}_{\Gamma_1^+}^{-1}[\bm{e}_p] + \bm{e}_i^T\(\nabla u^{\textup{in}}(0)\cdot \mathbb{S}_{\Gamma_1^+}^{-1}[y|_{\Gamma_1}]\)+O(\omega^2).
	 \end{aligned}
	 \end{equation}
	 Moreover, we have
	 \begin{equation}\label{equ511}
	 \nabla G_k(x)\cdot \sum_{i=1}^M \int_{\Gamma_{i;1}^+} y \bm{e}_i^T(\mathbb{S}_{\Gamma_1^+}^{k} )^{-1}[y|_{\Gamma_1^+}]\d\sigma(y) \cdot \nabla u^{\textup{in}}(0) = O(|x|^{-1}(\omega^2+|x|^{-2})).
	 \end{equation}
	Therefore, from \eqref{amTMalpha}, \eqref{hbmw}--\eqref{equ511},  we have that as $|x|\to\infty$, $\omega\to 0 $ and $\delta\to 0$,
	\begin{equation}\label{usuin}
	\begin{aligned}
	&\quad -\sum_{i=1}^M  \mathcal{S}_{\Gamma_{i;1}^+}^{k} \left[\bm{e}_i^T(\mathbb{S}_{\Gamma_1^+}^{k} )^{-1}[u^{\textup{in}}|_{\Gamma_1^+}]\right](x) 
	\\
	& =  -G_k(x)\sum_{i=1}^M \int_{\Gamma_{i;1}^+} \bm{e}_i^T(\mathbb{S}_{\Gamma_1^+}^{k} )^{-1}[u^{\textup{in}}|_{\Gamma_1^+}]\d\sigma  +\nabla G_k(x)\cdot \sum_{i=1}^M \int_{\Gamma_{i;1}^+} y \bm{e}_i^T(\mathbb{S}_{\Gamma_1^+}^{k} )^{-1}[u^{\textup{in}}|_{\Gamma_1^+}]\d\sigma(y)+O(|x|^{-1}(\omega^2+|x|^{-2}))\\
	& =  G_k(x) \left[ u^{\textup{in}}(0) \(1- \frac{ \i\omega}{4\pi v}  \bm{e}^T \textup{Cap}(\mathbf{D})^{(\mathrm{L})} \bm{e} \)\bm{e}^T \textup{Cap}(\mathbf{D})^{(\mathrm{L})} \bm{e} -\bm{e}^T \hat{\bm{M}}^{1} \cdot\nabla u^{\textup{in}}(0)\right] \\
	&\quad +u^{\textup{in}}(0)  \bm{e}^T  \hat{\bm{M}}^{1} \cdot \nabla G_k(x) +O(|x|^{-1}(\omega^2+|x|^{-2})).
	\end{aligned}
	\end{equation}
	Consequently, substituting \eqref{uscu}, \eqref{hbmw}, \eqref{hatM0w} and \eqref{usuin}   into \eqref{usc} concludes the proof.
\end{proof}

\subsection{Point scatterer approximation for a single Matryoshka-type resonator}\label{PSA_SMTR}

We now specialize the result of Theorem \ref{multipole_expansion} to the case $M=1$ and $\mathbf{D}=D_1$, which consists of a single Matryoshka-type resonator. In this case, the LRC capacitance matrix $\textup{Cap}(\mathbf{D})^{(\mathrm{L})}$ defined in \eqref{capD'0} degenerates into a scalar value  $c_0 :=\textup{Cap}(D_1) := ( -\mathcal{S}_{\Gamma_{1;1}^{+}}^{-1} [1],1 )_{ L^2(\Gamma_{1;1}^{+})}$. Moreover, letting $c_j: = \textup{Cap}(D_{1;j}^{c})>0$ for $1\leq j\leq N_1-1$, the capacitance tensor given by \eqref{cap_tensor}  has the  following tridiagonal form:
\[
\mathcal{C} = \begin{pmatrix}
\ds
c_0+c_1 &  \ds  -c_1 & &  &  \\
\nm
\ds -c_1 & \ds c_1+c_2 & \ds  -c_2&  & \\
\nm
 & \ddots &\ddots & \ddots& \\
\nm
  & &\ds-c_{N_1-2} &\ds c_{N_1-2}+c_{N_1-1} &\ds -c_{N_1-1}\\
\nm
  & &  &\ds-c_{N_1-1} &\ds c_{N_1-1}
\end{pmatrix},
\]

\begin{prop}\label{prop_mono}
	Assume $M=1$ and $\mathbf{D}=D_1$. The scattered field associated with \eqref{main_equation} admits the following monopole approximation as  $|x|\to+\infty$, $\omega\to 0 $ and $\delta\to 0$:
	\[
	\begin{aligned}
	u^{\textup{s}}(x)=\(\sum_{m=1}^{ N_1} \frac{\delta	 v_{\rmr}^2 \({\bm{a}}^{(1)}_{m}\)^2 \textup{Cap}(D_1) 
	}{\omega^2 - |\omega_m^{\pm}(\delta)|^2 -2\i \omega\Im(\omega_m^{\pm}(\delta))}+1\)(1+ O(\omega+\delta+|x|^{-1}))      u^{\textup{in}}(0) \textup{Cap}(D_1)  G_k(x),
	\end{aligned}
	\]
	where the subscript $m$ of $O_m(\omega+\delta+|x|^{-1})$ indicates that the remainder may depend on the mode index.
\end{prop}
\begin{proof}[\bf Proof]
	By using \eqref{outM}, \eqref{eigenvetor_omega}, \eqref{g0g1}, \eqref{g1}, \eqref{fundamentalsol} and  \eqref{us_multipole_expansion},  we have
	\[
	\begin{aligned}
	u^{\textup{s}}(x)
	& =\sum_{m=1}^{ N_1} \frac{\delta	 v_{\rmr}^2 {\bm{a}}^{(1)}_{m} \textup{Cap}(D_1)
		u^{\textup{in}}(0)(1+O(\omega+\delta))}{\omega^2 - |\omega_m^{\pm}(\delta)|^2 -2\i \omega\Im(\omega_m^{\pm}(\delta))} {\bm{a}}_m^{(1)}\(      \textup{Cap}(D_1)  G_k(x)      + O(|x|^{-1}(\omega+|x|^{-1}))\)\\
	& \quad+     \textup{Cap}(D_1) u^{\textup{in}}(0) G_k(x) +O(|x|^{-1}(\omega+|x|^{-1}))+O(\delta|x|^{-1})\\
	& =\sum_{m=1}^{ N_1} \frac{\delta	 v_{\rmr}^2 \({\bm{a}}^{(1)}_{m}\)^2 \textup{Cap}(D_1) 
		u^{\textup{in}}(0)(1+O(\omega+\delta))}{\omega^2 - |\omega_m^{\pm}(\delta)|^2 -2\i \omega\Im(\omega_m^{\pm}(\delta))}       \textup{Cap}(D_1)  G_k(x)      (1+ O(\omega+|x|^{-1}))\\
	& \quad+     \textup{Cap}(D_1) u^{\textup{in}}(0)  G_k(x) \(1+O((\omega+\delta+|x|^{-1}))\)\\
	& =\(\sum_{m=1}^{ N_1} \frac{\delta	 v_{\rmr}^2 \({\bm{a}}^{(1)}_{m}\)^2 \textup{Cap}(D_1) 
	}{\omega^2 - |\omega_m^{\pm}(\delta)|^2 -2\i \omega\Im(\omega_m^{\pm}(\delta))}+1\)(1+ O(\omega+\delta+|x|^{-1}))      u^{\textup{in}}(0) \textup{Cap}(D_1)  G_k(x).
	\end{aligned}
	\]
	The proof is complete.
\end{proof}

\begin{thm}\label{monopole_approxi}
	Assume $M=1$ and $\mathbf{D}=D_1$. Set
	$\omega_{m}:= \delta^{\frac{1}{2}}\lambda_m^{\frac{1}{2}}v_\rmr$ for $m=1,\ldots,N_1$.
	Fix $j\in\{1,\ldots,N_1\}$. For $\omega\in \RR$ satisfying $\omega-\omega_j = O(\delta)$, the scattered field associated with \eqref{main_equation} admits the following monopole approximation as  $|x|\to+\infty$  and $\delta\to 0$:
\[
\begin{aligned}
u^{\textup{s}}(x)=\sum_{m=1}^{ N_1} \widehat R_m(\omega)   u^{\textup{in}}(0)  G_k(x)(1+ O(\delta^{\frac{1}{2}})+O(|x|^{-1})),
\end{aligned}
\]	
where the monopole resonance enhancement coefficients are given by 
\[
\widehat R_m(\omega):=\frac{1}{\lambda_m} \frac{  \({\bm{a}}^{(1)}_{m}\textup{Cap}(D_1)\)^2 
}{\frac{\omega^2}{\omega_{m}^2} - 1  +\i \frac{   \( \bm{a}_m^{(1)} \textup{Cap}(D_1)\) ^2 \omega}{4\pi \lambda_m v}}=\chi_{\{m=j\}}O(\delta^{-\frac{1}{2}})+\chi_{\{m\neq j\}}O(1), \;m=1,2,\ldots,N_1.
\]
\end{thm}

\begin{proof}[\bf Proof]
It follows from \eqref{eigenfrequencies} that 
\[
\omega_m^\pm(\delta) =  \pm \delta^{\frac{1}{2}}\lambda_m^{\frac{1}{2}}v_\rmr - \i \delta\frac{  v_\rmr^2 \(\textup{Cap}(D_1)\) ^2 }{8\pi v} \(\bm{a}_m^{(1)}\)^2 + O(\delta^{\frac{3}{2}})\; \text{ for } m = 1,2,\ldots, N_1.
\]
Hence, from
$|\omega_m^\pm(\delta)|^2=\omega_m^2+O(\delta^2)$, and the fact that $\omega-\omega_j = O(\delta)$ implies
$\omega=O(\delta^{\frac{1}{2}})$, we have
\[
\begin{aligned}
\omega^2-|\omega_m^\pm(\delta)|^2
-2\mathrm{i}\omega\Im(\omega_m^\pm(\delta)) &= \omega^2 - \omega_{m}^2  +\i \omega\delta\frac{  v_\rmr^2\( \textup{Cap}(D_1)\) ^2 }{4\pi v} \(\bm{a}_m^{(1)}\)^2 +O(\delta^{2})\\
&=
\omega_m^2(d_m(\omega,\delta)+O(\delta)),
\end{aligned}
\]
where
\[
d_m(\omega,\delta)
:=
\frac{\omega^2}{\omega_m^2}-1
+\mathrm{i}\omega
\frac{\bigl(\bm a_m^{(1)}\operatorname{\textup{Cap}}(D_1)\bigr)^2}
{4\pi\lambda_m v}.
\]
	For $m=j$, it follows from  $\omega-\omega_j = O(\delta)$ and $\bm a_j^{(1)}\ne0$ that
	\[
	d_j(\omega,\delta)
	=
	\frac{(\omega-\omega_j)(\omega+\omega_j)}{\omega_j^2}
	+\mathrm{i}\omega
	\frac{\bigl(\bm a_j^{(1)}\operatorname{\textup{Cap}}(D_1)\bigr)^2}
	{4\pi\lambda_j v} = O(\delta^{\frac{1}{2}}).
	\]  
For $m\ne j$, the simplicity of
the generalized capacitance eigenvalues (cf. \cite{DKLZ_JDE2026,DKZJLMS}) gives
\[
 d_m(\omega,\delta)=\frac{\lambda_j}{\lambda_m}-1+O(\delta^{\frac{1}{2}}) = O(1),
\]
Consequently, for each $m$,
\begin{equation}\label{monoestimate}
\begin{aligned}
&\quad \frac{\delta v_{\rmr}^2 \({\bm{a}}^{(1)}_{m}\)^2 \textup{Cap}(D_1)
}{\omega^2 - |\omega_m^{\pm}(\delta)|^2 -2\i \omega\Im(\omega_m^{\pm}(\delta))} = \frac{\delta v_{\rmr}^2 \({\bm{a}}^{(1)}_{m}\)^2 \textup{Cap}(D_1)
}{\omega_m^2(d_m(\omega,\delta)+O(\delta))}\\
& =\frac{1}{\lambda_m} \frac{  \({\bm{a}}^{(1)}_{m}\)^2 \textup{Cap}(D_1)
}{\(\frac{\omega}{\omega_{m}}\)^2 - 1  +\i \omega\frac{   \(\textup{Cap}(D_1)\) ^2 }{4\pi \lambda_m v} \(\bm{a}_m^{(1)}\)^2}(1+O(\delta^{\frac{1}{2}})) = \chi_{\{m=j\}}O(\delta^{-\frac{1}{2}})+\chi_{\{m\neq j\}}O(1).
\end{aligned}
\end{equation}
This, together with Proposition \ref{prop_mono} and
\[
\sum_{m=1}^{ N_1} \frac{\delta	 v_{\rmr}^2 \({\bm{a}}^{(1)}_{m}\)^2 \textup{Cap}(D_1) 
}{\omega^2 - |\omega_m^{\pm}(\delta)|^2 -2\i \omega\Im(\omega_m^{\pm}(\delta))}+1 = \sum_{m=1}^{ N_1} \frac{1}{\lambda_m} \frac{  \({\bm{a}}^{(1)}_{m}\)^2 \textup{Cap}(D_1)
}{\(\frac{\omega}{\omega_{m}}\)^2 - 1  +\i \omega\frac{   \(\textup{Cap}(D_1)\) ^2 }{4\pi \lambda_m v} \(\bm{a}_m^{(1)}\)^2}(1+O(\delta^{\frac{1}{2}})),
\]
concludes the proof.
\end{proof}

\begin{rem}
The result of Theorem \ref{monopole_approxi} recovers the concentric spherical configuration  \cite{DKLZ_JDE2026} as a special case while extending the analysis to resonators with general nested geometries. Moreover, since Theorem \ref{monopole_approxi} is obtained by specializing the general multipole expansion in Theorem \ref{multipole_expansion} to a single resonator, this result provides a concrete consistency check of the general multipole expansion and illustrates its applicability to arbitrarily shaped Matryoshka-type resonators.
\end{rem}

\subsection{Point scatterer approximation for dimeric Matryoshka-type resonators }\label{PSA_DMTR}

In this subsection, we consider a dimer $\mathbf{D} = \bigcup_{i=1}^{2}\bigcup_{j=1}^{N}D_{i;j}$ consisting of two identical $N$-layer (i.e., $M=2$ and $N_1 = N_2=N$) Matryoshka-type resonators.
We further make the following assumption.
\begin{assum}\label{as51}
	The Matryoshka-type resonators $ D_1=\bigcup_{j=1}^{N}D_{1;j}$ and $D_2=\bigcup_{j=1}^{N}D_{2;j}$ satisfy:
	\begin{enumerate}
		\item[(i)] $D_1$ and $D_2$  are aligned with respect to the $x_1$-axis and symmetric with respect to the plane $x_1=0$;
		\item[(ii)] $D_1$ is located in the region $x_1<0$ and $D_2$ in the region $x_1>0$;
		\item[(iii)]  the dimer $\mathbf{D} = D_1\cup D_2$ is symmetric with respect to the planes $x_2=0$ and $x_3 = 0$.
	\end{enumerate}
\end{assum}

By reflection symmetry, corresponding layers have equal volumes.
We write
\[
|D_{1;j}|=|D_{2;j}|>0,\qquad
\bm V_1:=\operatorname{diag}(|D_{1;1}|,|D_{1;2}|\ldots,|D_{1;N}|),
\qquad |\mathbf D|=2\sum_{j=1}^{N}|D_{1;j}|.
\]
In the present setting, the capacitance tensor $\mathcal C$
in \eqref{CapmatrixGS}, the LRC capacitance matrix in
\eqref{LRCCM}, and the volume matrix take the form
\begin{equation}\label{dimercaseC}
\mathcal C=
\begin{pmatrix}\bm P&\bm Q\\\bm Q&\bm P\end{pmatrix},
\qquad
\textup{Cap}(\mathbf D)^{(L)}=
\begin{pmatrix}a&-b\\-b&a\end{pmatrix},
\qquad
\bm V=
\begin{pmatrix}\bm V_1&0\\0&\bm V_1\end{pmatrix}.
\end{equation}
Let $\breve{\bm e}_j$ denote the $j$-th standard basis vector
of $\mathbb R^N$. The blocks $\bm P$ and $\bm Q$ are $N$-by-$N$ matrices, respectively, given by
\[
\bm{P}=\begin{pmatrix}
\ds
a+c_1 &  \ds  -c_1 & &  &  \\
\nm
\ds -c_1 & \ds c_1+c_2 & \ds  -c_2&  & \\
\nm
 & \ddots &\ddots & \ddots& \\
\nm
& &\ds-c_{N-2} &\ds c_{N-2}+c_{N-1} &\ds -c_{N-1}\\
\nm
& &  &\ds-c_{N-1} &\ds c_{N-1}
\end{pmatrix},
\]
and $\bm{Q} = -b\breve{\bm{e}}_1\breve{\bm{e}}_1^T$, where $\breve{\bm{e}}_1 = (1,0,\ldots,0,0)^T$ is the $N$-dimensional vector, $a:=\textup{Cap}(\mathbf{D})^{(\mathrm{L})}_{1,1}>b:=-\textup{Cap}(\mathbf{D})^{(\mathrm{L})}_{1,2}>0$, and $c_j: = \textup{Cap}(D_{1;j}^{c})>0$ for $j=1,2,\ldots,N-1$.
Define
\begin{equation}\label{dimer_weighted_blocks}
\bm H_\pm:=\bm V_1^{-1/2}
(\bm P\pm\bm Q)\bm V_1^{-1/2}.
\end{equation}
Let $\mu_{\pm,j}$, $j=1,\ldots,N$, be the eigenvalues of
$\bm H_\pm$, respectively. 
Then, by using \cite[Lemmas 3.4--3.5]{DKLZ_JDE2026}, we have that 
\begin{equation}\label{eigenpositivePpmQ}
0<\mu_{\pm,1}<\mu_{\pm,2}<\cdots<\mu_{\pm,N}.
\end{equation}


\begin{lem}\label{simple_eigenvale}
	Let $\bm p_{\pm,j}$, $j=1,\ldots,N$, be 
	orthonormal eigenvectors of $\bm H_\pm$ associated with
	$\mu_{\pm,j}$. Then the eigenvalues of the generalized
	eigenvalue problem \eqref{GEP}--\eqref{orthonormalV} are
	\begin{equation}\label{eigenval}
	\lambda_m=
	\begin{cases}
	\mu_{+,(m+1)/2}, & m\text{ is odd},\\
	\mu_{-,m/2}, & m\text{ is even},
	\end{cases}
	\end{equation}
	and satisfy
	\begin{equation}\label{eigenvalsimple}
	0<\lambda_1<\lambda_2<\cdots<\lambda_{2N}.
	\end{equation}
	The corresponding  eigenvectors $( \bm{a}_m)_{1 \le m \le 2N}$ are
	\begin{equation}\label{eigenvect}
	\bm a_m=
	\begin{cases}
	\displaystyle\frac{1}{\sqrt2}
	\begin{pmatrix}
	\bm V_1^{-1/2}\bm p_{+,(m+1)/2}\\
	\bm V_1^{-1/2}\bm p_{+,(m+1)/2}
	\end{pmatrix}, & m\text{ is odd},\\[3ex]
	\displaystyle\frac{1}{\sqrt2}
	\begin{pmatrix}
	\bm V_1^{-1/2}\bm p_{-,m/2}\\
	-\bm V_1^{-1/2}\bm p_{-,m/2}
	\end{pmatrix}, & m\text{ is even},
	\end{cases}
	\;\mbox{ with } \bm{a}_m^{(1)}\neq 0.
	\end{equation}
\end{lem}

\begin{proof}[\bf Proof]
	We only prove the even case of \eqref{eigenval} and
	\eqref{eigenvect}; the odd case can be handled in a similar manner.
	From \eqref{dimercaseC}, \eqref{dimer_weighted_blocks},
	\eqref{eigenval}, and \eqref{eigenvect}, we compute
	\begin{align*}
	\mathcal C\bm a_m
	&=\frac1{\sqrt2}
	\begin{pmatrix}\bm P&\bm Q\\\bm Q&\bm P\end{pmatrix}
	\begin{pmatrix}
	\bm V_1^{-1/2}\bm p_{-,m/2}\\
	-\bm V_1^{-1/2}\bm p_{-,m/2}
	\end{pmatrix}=\frac1{\sqrt2}
	\begin{pmatrix}
	(\bm P-\bm Q)\bm V_1^{-1/2}\bm p_{-,m/2}\\
	-(\bm P-\bm Q)\bm V_1^{-1/2}\bm p_{-,m/2}
	\end{pmatrix}=\frac{\mu_{-,m/2}}{\sqrt2}
	\begin{pmatrix}
	\bm V_1^{1/2}\bm p_{-,m/2}\\
	-\bm V_1^{1/2}\bm p_{-,m/2}
	\end{pmatrix}
	=\lambda_m\bm V\bm a_m.
	\end{align*}
	Moreover, using \eqref{eigenpositivePpmQ} and the orthonormality
	$\bm p_{\pm,q}^T\bm p_{\pm,j}=\delta_{qj}$, it is straightforward
	to verify that the vectors $\{\bm a_m\}_{1\le m\le2N}$ form an
	orthonormal basis with respect to the inner product
	\eqref{orthonormalV}.
	
	It remains to prove the ordering \eqref{eigenvalsimple}.
	From \eqref{eigenval}, it suffices to show that
	\begin{equation}\label{interlace}
	0<\mu_{+,1}<\mu_{-,1}<\mu_{+,2}<\mu_{-,2}
	<\cdots<\mu_{+,N}<\mu_{-,N}.
	\end{equation}
	Note that
$
	\bm H_- =\bm H_+
	+\frac{2b}{|D_{1;1}|}\breve{\bm e}_1\breve{\bm e}_1^T.
$
	Since $\bm H_\pm$ are tridiagonal with nonzero off-diagonal
	entries, $\bm p_{\pm,j}^{(1)}\ne0$ for all $j=1,\ldots,N$.
	Indeed, if $\bm p_{\pm,j}^{(1)}=0$, then by the recurrence relation, all subsequent components vanish, leading to the zero vector.  It also follows from
	\eqref{eigenvect} that $\bm a_m^{(1)}\ne0$.
	Hence, by applying the interlacing theorem for rank-one Hermitian
	perturbations of Hermitian matrices
	(cf. \cite[Corollary~4.3.9]{HJMA2013}) and using
	$\breve{\bm e}_1^T\bm p_{+,j}\ne0,$  $j=1,\ldots,N,$
	we conclude that \eqref{interlace} holds.
	This completes the proof.
\end{proof}

\begin{lem}\label{lemhatM111geq0}
	Suppose that Assumption \ref{as51} holds. 
	The first-order vector tensor  $\hat{\bm{M}}^{1} $ defined in \eqref{hatMi1}  can be given by  
	\begin{equation}\label{hatM1}
		\hat{\bm{M}}^{1} = \hat{{M}}_{1;1}^{1} \begin{pmatrix}
	1&0&0\\
	\nm
	-1&0&0
	\end{pmatrix},
	\end{equation}
where 
$\hat{{M}}_{1;1}^{1}= \int_{\Gamma_{1}^+}  y_1 \cdot \mathbb{S}_{\Gamma_1^+} ^{-1}[ \bm{e}_1] ~\d \sigma( y)>0$.
\end{lem}
\begin{proof}[\bf Proof]
From \eqref{hatMalp}, we have
	\[
	\hat{\bm{M}}^{1}:=(\hat{\bm{M}}_i^{1})_{1\leq i\leq 2}:=\(\int_{\Gamma_{1}^+}  y \cdot \mathbb{S}_{\Gamma_1^+} ^{-1}[ \bm{e}_i] ~\d \sigma(y)\)_{1\leq i\leq 2},
	\]
	Introduce the reflection operator $R:x=(x_1,x_2,x_3)\mapsto \tilde{x}=(-x_1,x_2,x_3)$. Let
	$
	\bm\psi_1,  \bm\psi_2 \in \mathbf L^2(\Gamma_1^+):=L^2(\Gamma_{1;1}^{+})\times L^2(\Gamma_{2;1}^{+})
	$ such that
	\begin{equation}\label{psiei}
	\mathbb{S}_{\Gamma_1^+}[\bm\psi_i] = \bm{e}_i, i=1,2. 
	\end{equation}
	Then, we have $\bm\psi_1(Ry) = \bm\psi_2(y)$ and $\bm\psi_2(Ry) = \bm\psi_1(y)$. 
By the change of variables $\tilde y = R{y}$, we have
\begin{equation}\label{y1psi}
	 \int_{\Gamma_{1}^+} \tilde y_1 \cdot \bm\psi_1(\tilde y) ~\d \sigma(\tilde y)  = -\int_{\Gamma_{1}^+}  {y}_1 \cdot \bm\psi_1(R{y}) ~\d \sigma({y}) = -\int_{\Gamma_{1}^+}  {y}_1 \cdot \bm\psi_2({y}) ~\d \sigma({y})
\end{equation}
\begin{equation}
\int_{\Gamma_{1}^+} \tilde y_l \cdot \bm\psi_1(\tilde y) ~\d \sigma(\tilde y)  = \int_{\Gamma_{1}^+}  {y}_l \cdot \bm\psi_1(R{y}) ~\d \sigma({y}) = \int_{\Gamma_{1}^+}  {y}_l \cdot \bm\psi_2({y}) ~\d \sigma({y}), \quad l=2,3.
\end{equation}
Moreover, since the dimeric Matryoshka-type metamaterial $\mathbf{D} $ is symmetric with respect to the planes $x_2=0$ and $x_3 = 0$, we have
\begin{equation}\label{dipole_only_wodd}
\int_{\Gamma_{1}^+}  {y}_l \cdot \bm\psi_2({y}) ~\d \sigma({y})= 0, \quad l=2,3.
\end{equation}

It is enough to prove 
\begin{equation}\label{hatM111}
\int_{\Gamma_{1}^+}  y_1 \cdot \bm\psi_1( y) ~\d \sigma( y) = \int_{\Gamma_{1}^+}  y_1 \cdot \mathbb{S}_{\Gamma_1^+} ^{-1}[ \bm{e}_1] ~\d \sigma( y) = \hat{{M}}_{1;1}^{1}>0.
\end{equation}
Let $\bm{\phi}=(\phi_1,\phi_2)^T := \bm\psi_1-\bm\psi_2$ and $w(x) =\mathcal{S}_{\Gamma_{1;1}^+}[\phi_1] + \mathcal{S}_{\Gamma_{2;1}^+}[\phi_2]$. 
Then, from \eqref{psiei}, we have
\begin{equation}\label{wGamma12infty}
w(x)=\begin{cases}
1,& \mbox{ on } \Gamma_{1;1}^+,\\
-1,&\mbox{ on } \Gamma_{2;1}^+,\\
O({|x|^{-1}}),& \mbox{ as } |x|\to\infty.
\end{cases}
\end{equation}
It follows from
\begin{equation}\label{mean_zerophi}
\int_{\Gamma_{1}^+}   \bm{\phi}(\tilde y) ~\d \sigma(\tilde y)  = \int_{\Gamma_{1}^+}   \(\bm\psi_1-\bm\psi_2\)(R{y}) ~\d \sigma({y}) = -\int_{\Gamma_{1}^+}   \bm{\phi}({y}) ~\d \sigma({y})
\end{equation}
that $\int_{\Gamma_{1}^+}   \bm{\phi} ~\d \sigma = 0.$
Then, by using \eqref{fundamentalsol} with $k=0$, and \eqref{y1psi}--\eqref{dipole_only_wodd}, we can obtain that as $|x|\to\infty$, 
\begin{equation}\label{wGamma12infty_AS}
\begin{aligned}
w(x)  = 
-\frac{x}{4\pi|x|^3}\cdot\int_{\Gamma_{1}^+} y\cdot \bm{\phi}(y) ~\d \sigma(y)
+O(|x|^{-3}) = 
-\frac{x_1}{2\pi|x|^3} \hat{{M}}_{1;1}^{1}
+O(|x|^{-3}).
\end{aligned}
\end{equation}
Therefore, it follows from  \eqref{wGamma12infty} and the maximum principle that there exists a sufficiently large constant $C>0$ such that
\[
-1<w((C,0,0)) = -\frac{ 1}{2\pi C^2}\hat{{M}}_{1;1}^{1}
+o(|C|^{-2})<0,
\]
which implies $\hat{{M}}_{1;1}^{1}>0$. The proof is complete.
\end{proof}

\begin{prop}\label{prop_mono_dipole}
	Suppose that Assumption \ref{as51} holds.  
	The scattered field associated with \eqref{main_equation} admits the following monopole and dipole approximations as  $|x|\to+\infty$, $\omega\to 0 $ and $\delta\to 0$:
	\begin{equation}
	\begin{aligned}
	u^{\textup{s}}(x)  &
	=\(\sum_{m=1}^{ N} \frac{\delta v_{\rmr}^2	 \(\bm{a}_{2m-1}^{(1)}   \)^2\bm{e}^T\textup{Cap}(\mathbf{D})^{(\mathrm{L})} \bm{e}
	}{\omega^2 - |\omega_{2m-1}^{\pm}(\delta)|^2 -2\i \omega\Im(\omega_{2m-1}^{\pm}(\delta))}\frac{\(1 - \i\omega\tau_{v,2m-1} \)^2}{\(1- \frac{ \i\omega}{4\pi v}  \bm{e}^T \textup{Cap}(\mathbf{D})^{(\mathrm{L})} \bm{e} \)}+1\)\\
	&\quad\times \(1- \frac{ \i\omega}{4\pi v}  \bm{e}^T \textup{Cap}(\mathbf{D})^{(\mathrm{L})} \bm{e} \)\bm{e}^T\textup{Cap}(\mathbf{D})^{(\mathrm{L})} \bm{e} u^{\textup{in}}(0) G_k(x)(1   + O(\omega^2+\delta+|x|^{-2}))\\
	& \quad -\sum_{m=1}^{ N} \frac{2\delta  v_{\rmr}^2\bm{a}_{2m}^{(1)} \hat{{M}}_{1;1}^{1}
		\partial_1 u^{\textup{in}}(0) +O((\omega^2+\delta)\delta)}{\omega^2 - |\omega_{2m}^{\pm}(\delta)|^2 -2\i \omega\Im(\omega_{2m}^{\pm}(\delta))} \left[2\bm{a}_{2m}^{(1)} \hat{{M}}_{1;1}^{1} \partial_1 G_k(x) + O(|x|^{-1}(\omega^2+|x|^{-2}))\right],
	\end{aligned}
	\end{equation}
	where $\tau_{v,2m-1} =  \frac{1}{4\pi v}    \bm{e}^T \textup{Cap}(\mathbf{D})^{(\mathrm{L})} \bm{e}\(1 - \sum_{n\neq m} \(\bm{a}_{2n-1}^{(1)}\)^2 \frac{{\bm{e}}^T \textup{Cap}(\mathbf{D})^{(\mathrm{L})} \bm{e} }{\lambda_{2n-1}-\lambda_{2m-1}}\) $.
\end{prop}

\begin{proof}[\bf Proof]
	By using \eqref{outM} and \eqref{eigenvect}, we have 
	\begin{equation}\label{hatam}
	\hat{\bm{a}}_m = 
	\begin{cases}
	\ds
	\bm{a}_m^{(1)}
	\bm{e}, & m \text{ is odd}, \\
	\bm{a}_m^{(1)}
	\begin{pmatrix}
	1 \\
	-1
	\end{pmatrix}, & m \text{ is even}.
	\end{cases}
	\end{equation}
	Under Assumption \ref{as51}, applying the reflection argument in the proof of Lemma \ref{lemhatM111geq0} to \eqref{SFVP} and \eqref{6NUpq} shows that the vector $\bm a_m(\omega)$ has the same reflection parity as $\bm a_m$.
	Moreover, it follows from \eqref{eigenvetor_omega} and \eqref{anwam} that
	\[
	\begin{aligned}
	\hat{\bm{a}}_m(\omega) &= \hat{\bm{a}}_m +   \frac{\i\omega}{4\pi v} \sum_{n\neq m}\frac{\hat{\bm{a}}_n^T \textup{Cap}(\mathbf{D})^{(\mathrm{L})} \bm{e} \hat{\bm{a}}_m^T \textup{Cap}(\mathbf{D})^{(\mathrm{L})} \bm{e}}{\lambda_n-\lambda_m}\hat{\bm{a}}_n +O(\omega^2) \\
	&= \begin{cases}
	\ds\hat{\bm{a}}_m+O(\omega^2),& m \mbox{ is even},\\
	\nm 
	\ds \hat{\bm{a}}_m +   \frac{\i\omega}{4\pi v} \sum_{\substack{n\neq m\\ n \text{ odd}}}\frac{\hat{\bm{a}}_n^T \textup{Cap}(\mathbf{D})^{(\mathrm{L})} \bm{e} \hat{\bm{a}}_m^T \textup{Cap}(\mathbf{D})^{(\mathrm{L})} \bm{e}}{\lambda_n-\lambda_m}\hat{\bm{a}}_n +O(\omega^2),& m \mbox{ is odd}.\\ 
	\end{cases}
	\end{aligned}
	\]
	Hence, from \eqref{g0g1}, \eqref{dimercaseC} and \eqref{hatam}, we obtain 
	\begin{equation}\label{g0momega}
		g_m^0(\omega) = \begin{cases}
	\ds 
		\bm{a}_m^{(1)}v_{\rmr}^2 \bm{e}^T\textup{Cap}(\mathbf{D})^{(\mathrm{L})} \bm{e}  \(1 - \i\omega\tau_{v,m} \)   +O(\omega^2),&m \text{ is odd},\\
	\nm 
	0,&m \text{ is even},
	\end{cases}
	\end{equation}
	and by using \eqref{g1} and \eqref{hatM1}, we have
	\begin{equation}\label{g1momega}
	g_m^1(\omega) = \begin{cases}
	\ds 
	0,&m \text{ is odd},\\
	\nm 
	-2v_{\rmr}^2\bm{a}_m^{(1)} \hat{{M}}_{1;1}^{1}
	(1,0,0)^T,&m \text{ is even}.
	\end{cases}
	\end{equation}
	Hence, we have that 
	for $m$ odd
	\begin{equation}\label{oddcase_m}
	\begin{aligned}
	&\quad \hat{\bm{a}}_m(\omega)^T\left[      \(1- \frac{ \i\omega}{4\pi v}    \bm{e}^T \textup{Cap}(\mathbf{D})^{(\mathrm{L})} \bm{e} \)\textup{Cap}(\mathbf{D})^{(\mathrm{L})} \bm{e} G_k(x)   + \hat{\bm{M}}^{1}\cdot\nabla G_k(x)   \right]\\
	& = \(\hat{\bm{a}}_m^T +   \frac{\i\omega}{4\pi v} \sum_{\substack{n\neq m\\ n \text{ odd}}}\frac{\hat{\bm{a}}_n^T \textup{Cap}(\mathbf{D})^{(\mathrm{L})} \bm{e} \hat{\bm{a}}_m^T \textup{Cap}(\mathbf{D})^{(\mathrm{L})} \bm{e}}{\lambda_n-\lambda_m}\hat{\bm{a}}_n^T \)\(1- \frac{ \i\omega}{4\pi v}    \bm{e}^T \textup{Cap}(\mathbf{D})^{(\mathrm{L})} \bm{e} \)\textup{Cap}(\mathbf{D})^{(\mathrm{L})} \bm{e}G_k(x) +O(|x|^{-1}\omega^2)\\
	& = \bm{a}_m^{(1)}  \(1 - \frac{ \i\omega}{4\pi v}    \bm{e}^T \textup{Cap}(\mathbf{D})^{(\mathrm{L})} \bm{e} \)\bm{e}^T\textup{Cap}(\mathbf{D})^{(\mathrm{L})} \bm{e} G_k(x)\\
	&\quad + \frac{\i\omega}{4\pi v} \bm{a}_m^{(1)}\bm{e}^T \textup{Cap}(\mathbf{D})^{(\mathrm{L})} \bm{e}\sum_{\substack{n\neq m\\ n \text{ odd}}}\frac{\(\bm{a}_n^{(1)}\)^2 \(\bm{e}^T \textup{Cap}(\mathbf{D})^{(\mathrm{L})} \bm{e}\)^2 }{\lambda_n-\lambda_m}G_k(x)+O(|x|^{-1}\omega^2)\\
	& = \bm{a}_m^{(1)} \bm{e}^T\textup{Cap}(\mathbf{D})^{(\mathrm{L})} \bm{e}  \(1 - \i\omega\tau_{v,m} \) G_k(x)  +O(|x|^{-1}\omega^2),
	\end{aligned}
	\end{equation}
	and for $m$ even
	\begin{equation}\label{evencase_m}
	\begin{aligned}
	&\quad \hat{\bm{a}}_m(\omega)^T\left[      \(1- \frac{ \i\omega}{4\pi v}    \bm{e}^T \textup{Cap}(\mathbf{D})^{(\mathrm{L})} \bm{e} \)\textup{Cap}(\mathbf{D})^{(\mathrm{L})} \bm{e} G_k(x)   + \hat{\bm{M}}^{1}\cdot\nabla G_k(x)   \right]\\
	& = \hat{\bm{a}}_m^T  \hat{\bm{M}}^{1}\cdot\nabla G_k(x) + O(|x|^{-1}\omega^2)
	\\
	& = 2\bm{a}_m^{(1)} \hat{{M}}_{1;1}^{1} \partial_1 G_k(x)  + O(|x|^{-1}\omega^2).
	\end{aligned}
	\end{equation}
	Consequently, substituting \eqref{Gmwd}, and \eqref{g0momega}--\eqref{evencase_m}   into \eqref{us_multipole_expansion} concludes the proof.
\end{proof}

In view of \eqref{eigenfrequencies},  \eqref{dimercaseC}, \eqref{eigenvect} and \eqref{hatam}, we have 
\[
\omega_{2m-1}^\pm(\delta) =  \pm \delta^{\frac{1}{2}}\lambda_{2m-1}^{\frac{1}{2}}v_\rmr - \frac{\i \delta  v_\rmr^2 }{8\pi v} \({\bm{a}}_{2m-1}^{(1)} \bm{e}^T \textup{Cap}(\mathbf{D})^{(L)}\bm{e}\)^2  + O(\delta^{\frac{3}{2}})\; \text{ for } m = 1,2,\ldots, N,
\]
and 
\[
\omega_{2m}^\pm(\delta) =  \pm \delta^{\frac{1}{2}}\lambda_{2m}^{\frac{1}{2}}v_\rmr   \pm \eta_{1,m} \delta^{\frac{3}{2}}-\i \eta_{2,m}\delta^2 +O(\delta^{\frac{5}{2}})\; \text{ for } m = 1,2,\ldots, N,
\]
for some real numbers $\eta_{1,m},\eta_{2,m}$. 

The higher-order corrections to the dipole resonant frequency of a single-layer spherical dimer were studied by Ammari, Fitzpatrick, Lee, Yu, and Zhang \cite{AFLYZQAM19}, who derived the higher-order expansion and established the reality of the corresponding coefficients. Subsequently, Feppon and Ammari \cite{FA_SAM_2022} retained these corrections in the resonant denominator to derive a refined point-scatterer approximation for the dipole contribution to the scattered field. However, neither work provided representations that explicitly reveal the signs of these higher-order coefficients. In contrast to the single-layer spherical dimer considered in the aforementioned works, we investigate the higher-order frequency corrections for a symmetric dimer composed of two identical Matryoshka-type resonators with arbitrarily shaped nested interfaces. More importantly, we not only derive explicit expressions for the higher-order coefficients, but also establish their strict sign properties.

To this end, let $\Omega\subset\mathbb R^3$ be a bounded, connected domain
with $C^{1,\eta}$ boundary $\Gamma$, and
let $G_{\Omega}(x,y)$ be the Neumann Green function normalized by
\begin{equation}\label{Neumann_Green_even}
\begin{cases}
\ds	-\Delta_xG_{\Omega}(x,y)=\delta_y(x)-|\Omega|^{-1}&\text{in }\Omega,\\
\nm	
\ds \frac{\partial G_{\Omega}(x,y)}{\partial \nu_x} =0&\text{on }\Gamma,\\
\ds	G_{\Omega}(x,y)=G_{\Omega}(y,x),\quad
\displaystyle\int_\Omega G_{\Omega}(x,y)\,\mathrm dx
=\int_\Omega G_{\Omega}(x,y)\,\mathrm dy=0.
\end{cases}
\end{equation}

\begin{lem}\label{lem:PNGreen}
	Suppose that $u\in H^1(\Omega)$ satisfies
	\begin{equation}\label{PN_problem_even}
	\begin{cases}
\ds	-\Delta u+\mu=f&\text{in }\Omega,\\
\nm 
\ds \frac{\partial u}{\partial \nu} =g&\text{on }\Gamma,
	\end{cases}
	\qquad
	\mu=\displaystyle\int_\Omega u(x)\,\mathrm dx,
	\end{equation}
	where $f\in L^2(\Omega)$ and $g\in H^{-1/2}(\Gamma)$.
	Then the scalar  $\mu$ and the solution $u$ can be given, respectively, by
	\begin{equation}\label{PN_compatibility_even}
	\mu=\frac{1}{|\Omega|}\left(
	\int_\Omega f(x)\,\mathrm dx+ \int_{\Gamma }g\,\mathrm d \sigma
	\right),
	\end{equation}
	and
	\begin{equation}\label{PN_Green_representation_even}
	u(x)=\frac{\mu}{|\Omega|}
	+\int_\Omega G_{\Omega}(x,y)f(y)\,\mathrm dy + \int_{\Gamma }g(y)G_{\Omega}(x,y)\,\mathrm d \sigma(y).
	\end{equation}
\end{lem}

\begin{proof}[\bf Proof]
	Integrating \eqref{PN_problem_even} over $\Omega$ and applying
	the divergence theorem gives
	 \eqref{PN_compatibility_even}. Moreover, by using Green's identity in $\Omega$:
	 \[
	 \int_\Omega \(u \Delta_xG_{\Omega}(x,y) -\Delta u\ G_{\Omega}(x,y)\)\, \mathrm d x = \int_\Gamma \(u \frac{\partial G_{\Omega}(x,y)}{\partial \nu_x} -\frac{\partial u}{\partial \nu}\ G_{\Omega}(x,y)\)\mathrm d \sigma(x),
	 \]
	  and combining \eqref{Neumann_Green_even} with \eqref{PN_problem_even}, we can obtain that \eqref{PN_Green_representation_even} holds true.
\end{proof}

\begin{lem}\label{lem:even_frequency_expansion}
	Suppose that Assumption \ref{as51} holds. For each $m=1,\ldots,N$,
	there holds
	\begin{equation}\label{even_frequency_expansion}
	\omega_{2m}^{\pm}(\delta)
	=\pm\delta^{1/2}\lambda_{2m}^{1/2}v_{\rm r}
	\pm\eta_{1,m}\delta^{3/2}
	-\mathrm i\eta_{2,m}\delta^2+O(\delta^{5/2}),
	\end{equation}
	with 
	\begin{equation}\label{eta1m}
	\begin{aligned}
	\eta_{1,m}
	=-\frac{v_{\rm r}^3\lambda_{2m}^{1/2}}{2}
	\bigg[
	&\frac{\lambda_{2m}}{v_{\rm r}^2}
	\bm a_{2m}^T\bm a_{2m}
	+\bm a_{2m}^T\bm V\bm U_{2,1}\bm V\bm a_{2m}+\frac{1}{\lambda_{2m}v_{\rm r}^2}
	\bm a_{2m}^T\bm V\bm U_{0,2}\bm V\bm a_{2m}
	\bigg]<0,
	\end{aligned}
	\end{equation}
	and
	\begin{equation}\label{eta2m}
	\begin{aligned}
	\eta_{2,m}
	=\frac{\lambda_{2m}v_{\rm r}^4}{6\pi v^3}
	\(\hat{\bm a}_{2m}^{(1)}\hat M_{1;1}^{1}\)^2>0.
	\end{aligned}
	\end{equation}
	Here, $\hat{\bm a}_{2m}$ and $\hat M_{1;1}^{1}$ are defined in
	\eqref{outM} and \eqref{hatM1}, respectively. The matrices defined by $
	(\bm U_{r,s})_{ipjq}
	:=\int_{D_{i;j}}u_{p;q;r,s}(x)\,\mathrm dx$,
	for $ 1\leq i,p\leq2,$ $1\leq j,q\leq N$ and $(r,s)=(2,1),(0,2)$, with the coefficient functions determined by \eqref{ujmn}, have entries given by
	\begin{equation}\label{U02_entry_even02}
	\begin{aligned}
	(\bm U_{0,2})_{ipjq}=\frac{1}{|D_{i;j}|}\left(
	\int_{\Gamma_{i;j}^{+}}\mathcal T_0[u_{p;q;0,1}|_{\Gamma_{i;j}^{+}}]
	\,\mathrm d\sigma
	-\int_{\Gamma_{i;j}^{-}}\mathcal T_0[u_{p;q;0,1}|_{\Gamma_{i;j}^{-}}]
	\,\mathrm d\sigma\right),
	\end{aligned}
	\end{equation}
	and
	\begin{equation}\label{U21_entry_even21}
	\begin{aligned}
		(\bm U_{2,1})_{ipjq}&=\frac{1}{|D_{i;j}|}\bigg[
	\frac{1}{v_{\rm r}^{2}}\int_{D_{i;j}}
	u_{p;q;0,1}\,\mathrm dx+\int_{\Gamma_{i;j}^{+}}
	\left(\mathcal T_0[u_{p;q;2,0}|_{\Gamma_{i;j}^+}]
	+\frac{1}{v^{2}}\mathcal T_2[u_{p;q;0,0}|_{\Gamma_{i;j}^+}]\right)
	\,\mathrm d\sigma\\
	&\quad -\int_{\Gamma_{i;j}^{-}}
	\left(\mathcal T_0[u_{p;q;2,0}|_{\Gamma_{i;j}^-}]
	+\frac{1}{v^{2}}\mathcal T_2[u_{p;q;0,0}|_{\Gamma_{i;j}^-}]\right)
	\,\mathrm d\sigma
	\bigg].
	\end{aligned}
	\end{equation}
\end{lem}

\begin{proof}[\bf Proof]
	It follows from Proposition \ref{prop35} that there exist matrices $(\bm U_{m,n})_{m{\geq}0,	n{\geq}0}$ such that 
	$
 \bm U(\omega,\delta)= \sum_{m,n=0}^{+\infty} \omega^{m}\delta^n
\bm	U_{m,n}.
	$
	By \eqref{ujcs} and \eqref{ujevenodd0}, we have
	\begin{equation}\label{U_expansion_even}
	\begin{aligned}
	\bm U(\omega,\delta)
	&=\bm I+\omega^2\bm U_{2,0}
	+\delta\bm U_{0,1}
	+\omega\delta\bm U_{1,1}+\omega^4\bm U_{4,0}
	+\omega^2\delta\bm U_{2,1}
	+\delta^2\bm U_{0,2}\\
	&\quad +\omega^3\delta\bm U_{3,1}
	+\omega\delta^2\bm U_{1,2}
	+O\big((|\omega|^2+|\delta|)^3\big).
	\end{aligned}
	\end{equation}
	Furthermore, \eqref{ujevenodd0}, \eqref{uj01Di},
	\eqref{uj11Di}, and \eqref{bmU} yield
	\begin{equation}\label{U_low_coeff_even}
	\bm U_{2,0}=\frac{1}{v_{\rm r}^2}\bm V^{-1},
	\quad
	\bm U_{4,0}=\frac{1}{v_{\rm r}^4}\bm V^{-2},
	\quad
	\bm U_{0,1}=-\bm V^{-1}\mathcal C\bm V^{-1},
	\quad
	\bm U_{1,1}=\frac{\mathrm i}{4\pi v}
	\bm V^{-1}\bm W\bm V^{-1}.
	\end{equation}
	The recursion \eqref{ujmn}, together with
	\eqref{series-s}--\eqref{series_K}, also shows that
	$\bm U_{2,1}$ and $\bm U_{0,2}$ are real, whereas
	$\bm U_{3,1}$ and $\bm U_{1,2}$ are purely imaginary.

	Set $\beta=\omega^2/\delta$. From
	\eqref{U_expansion_even}--\eqref{U_low_coeff_even}, we obtain
	\begin{equation}\label{F_expansion_even}
	\begin{aligned}
	\frac{\beta}{\omega^2}
	\big(\bm I-\bm U(\omega,\omega^2/\beta)\big)\bm V
	={}&-\frac{\beta}{v_{\rm r}^2}\bm I
	+\bm V^{-1}\mathcal C
	-\frac{\mathrm i\omega}{4\pi v}\bm V^{-1}\bm W-\omega^2\left(
	\frac{\beta}{v_{\rm r}^4}\bm V^{-1}
	+\bm U_{2,1}\bm V
	+\frac{1}{\beta}\bm U_{0,2}\bm V
	\right)\\
	&-\omega^3\left(
	\bm U_{3,1}\bm V
	+\frac{1}{\beta}\bm U_{1,2}\bm V
	\right)
	+O(\omega^4).
	\end{aligned}
	\end{equation}
	By using \eqref{betaamprime0},  \eqref{anwam}, \eqref{dimercaseC} and \eqref{hatam}, we have
	\begin{equation}\label{W_even_annihilate}
	\bm W\bm a_{2m}=0,
	\qquad
	\bm a_{2m}^T\bm W=0.
	\end{equation}
	In the proof of Theorem \ref{propeigenfrequency}, we have that the
	analytic functions $\beta_{2m}(\omega)$ and
	$\bm a_{2m}(\omega)$ satisfy \eqref{analyba}
	with $\beta_{2m}(0)=\lambda_{2m}v_{\rm r}^2$ and
	$\bm a_{2m}(0)=\bm a_{2m}$.
	Differentiating at $\omega=0$ and using \eqref{W_even_annihilate}, we obtain
	$
	\beta_{2m}'(0)=0$ and $\bm a_{2m}'(0)=0.
	$
	Consequently,
	\begin{equation}\label{beta_even_expansion}
	\beta_{2m}(\omega)
	=\lambda_{2m}v_{\rm r}^2+\beta^{(2)}\omega^2
	+\beta^{(3)}\omega^3+O(\omega^4),
	\qquad
	\bm a_{2m}(\omega)=\bm a_{2m}+O(\omega^2).
	\end{equation}
	For brevity, put $\beta_0=\lambda_{2m}v_{\rm r}^2$ and
	$\bm a=\bm a_{2m}$. Comparing the coefficients of $\omega^2$
	in the eigenvalue equation associated with
	\eqref{F_expansion_even}, and multiplying from the left by
	$\bm a^T\bm V$, gives
	\begin{equation}\label{beta2}
	\begin{aligned}
	\beta^{(2)}
	=-v_{\rm r}^2\bigg[\frac{\beta_0}{v_{\rm r}^4}\bm a^T\bm a
	+\bm a^T\bm V\bm U_{2,1}\bm V\bm a+\frac{1}{\beta_0}
	\bm a^T\bm V\bm U_{0,2}\bm V\bm a
	\bigg].
	\end{aligned}
	\end{equation}
	Here we used $\mathcal C\bm a=\lambda_{2m}\bm V\bm a$
	and $\bm a^T\bm V\bm a=1$. At order $\omega^3$, the term
	involving the coefficient of $\omega^2$ in
	$\bm a_{2m}(\omega)$ and the coefficient of $\omega$ in
	\eqref{F_expansion_even} vanishes after multiplication by
	$\bm a^T\bm V$. Thus
	\begin{equation}\label{beta3}
		\beta^{(3)}
	=v_{\rm r}^2\bm a^T
	\left(-\bm V\bm U_{3,1}\bm V
	-\frac{1}{\beta_0}\bm V\bm U_{1,2}\bm V\right)\bm a
	=v_{\rm r}^2\bm a^T  L_3(\beta_0)\bm a.
	\end{equation}
	In particular, $\beta^{(2)}$ is real and $\beta^{(3)}$ is purely
	imaginary.
	
	The resonant frequencies solve
	$\omega^2=\delta\beta_{2m}(\omega)$. Expanding the square root
	and using \eqref{beta_even_expansion}, we obtain
	\[
	\omega_{2m}^{\pm}(\delta)
	=\pm\sqrt{\beta_0}\delta^{1/2}
	\pm\frac{\beta^{(2)}\sqrt{\beta_0}}{2}\delta^{3/2}
	+\frac{\beta_0\beta^{(3)}}{2}\delta^2
	+O(\delta^{5/2}).
	\]
	Therefore
	\begin{equation}\label{eta12m}
		\eta_{1,m}=\frac{\beta^{(2)}\sqrt{\beta_0}}{2},
	\qquad
	\eta_{2,m}=-\frac{\beta_0}{2}\operatorname{Im}\beta^{(3)}.
	\end{equation}
	We next identify the imaginary part of $  L_3$.
	Let $\bm\psi_k
	=\big(\mathbb S_{\Gamma_1^+}^{k}\big)^{-1}
	[\hat{\bm a}_{2m}]$.
	Then from \eqref{hatam}, we have
	\[
	\begin{cases}
	\Delta w+k^2w=0
	&\text{in  }  D_0^c,\\
	w=\hat{\bm a}_{2m}^{(i)}
	&\text{on  } \Gamma_{i;1}^+,\;i=1,2,\\
	w&\text{satisfies the Sommerfeld radiation condition}.
	\end{cases}
	\]
	By using the definition of the DtN map \eqref{DtN_map}, we have
	$\ds \mathcal{T}^{k}[\hat{\bm a}_{2m}^{(i)}]=\frac{\partial w}{\partial \nu}|_{\Gamma_{i;1}^{+}}$, $i=1,2.$
Using $\hat{\bm a}_{2m}^{(1)} = -\hat{\bm a}_{2m}^{(2)}$ and arguing as in the derivation of \eqref{mean_zerophi}, we have 
	$
	\int_{\Gamma_1^+}\bm\psi_k\,\mathrm d\sigma=0.
	$
	By \eqref{hatMalp}, \eqref{eigenvect}, and \eqref{hatM1}, we have
	\[
	\int_{\Gamma_1^+}y\,\bm\psi_0(y)\,\mathrm d\sigma(y)
	=\hat{\bm a}_{2m}^T\hat{\bm M}^{1} = 2\hat{\bm a}_{2m}^{(1)}\hat M_{1;1}^{1}(1,0,0)^T.
	\]
	Using \eqref{fundamentalsol} with $\ell=1$, the far-field
	expansion of $w$ is
	\begin{equation}\label{far_field_w}
		w(x)
	=\frac{e^{\mathrm i k|x|}}{|x|} A_k(\hat{x})
	+O(|x|^{-2}), \;\mbox{with } A_k(\hat{x}) = \frac{\mathrm i k}{2\pi}
	\hat{\bm a}_{2m}^{(1)}\hat M_{1;1}^{1} \hat{x}_1+O(k^2)\;\mbox{ and } \;\hat{x} = 	\frac{x}{|x|}.
	\end{equation}
	Let $\Omega_R = B_R\cap D_0^c$, where $B_R$ denotes the ball of radius $R$  enclosing $D_1\cup D_2$. Green's identity in $\Omega_R$ gives
	\begin{equation}\label{GreenBR}
	\begin{aligned}
	\int_{\partial B_R}
	\overline w\frac{\partial w}{\partial \nu}\,\d\sigma - \sum_{i=1}^2 \int_{\Gamma_{i;1}^+}
	\overline w\frac{\partial w}{\partial \nu}\,\d\sigma
	=
	\int_{\Omega_R}
	\left(|\nabla w|^2-k^2|w|^2\right)\d x,
	\end{aligned}
	\end{equation}
	which implies that
	\begin{equation}\label{ImGreenBR}
	\operatorname{Im}\int_{\partial B_R}
	\overline w\frac{\partial w}{\partial \nu}\,\d\sigma =\operatorname{Im} \sum_{i=1}^2 \int_{\Gamma_{i;1}^+}
	\overline w\frac{\partial w}{\partial \nu}\,\d\sigma  = \operatorname{Im} \sum_{i=1}^2 \int_{\Gamma_{i;1}^+}
	\overline{\hat{\bm a}_{2m}^{(i)}}\mathcal{T}^{k}[\hat{\bm a}_{2m}^{(i)}]\,\d\sigma.
	\end{equation}
	By using \eqref{far_field_w} and taking $R\to+\infty$,
	\begin{equation}\label{Imata}
	\operatorname{Im} \sum_{i=1}^2 \int_{\Gamma_{i;1}^+}
	\overline{\hat{\bm a}_{2m}^{(i)}}\mathcal{T}^{k}[\hat{\bm a}_{2m}^{(i)}]\,\d\sigma
	=
	k\int_{\mathbb S^2}|A_k(\hat x)|^2\,\mathrm d \sigma(\hat x) = \frac{k^3}{3\pi}
	\(\hat{\bm a}_{2m}^{(1)}\hat M_{1;1}^{1}\)^2
	+O(k^4).
	\end{equation}
Put
\begin{equation}\label{cvam}
\bm c=\bm V\bm a_{2m}\;\mbox{ and }\;
u=\sum_{p=1}^{2}\sum_{q=1}^{N}\bm c^{{\((p-1)N+q\)}}u_{p;q}(\omega,\delta)
\end{equation}
in \eqref{SWLfunc}, with $\delta=\omega^2/\beta_0$.
	Since $\bm c$ is real, the definition of $\bm U$ and
	\eqref{SWLfunc} give
	$
	a_{\omega,\delta}(u,u)
	=\overline{\bm c^T\bm U(\omega,\delta)\bm c}.
$
	Moreover, \eqref{ujevenodd0} gives
	$u_{p;q}(\omega,\delta)=\chi_{D_{p;q}}/|D_{p;q}|
	+O(\omega^2+\delta)$, so the boundary values of $u$ on
	the outermost boundaries are $\hat{\bm a}_{2m}+O(\omega^2+\delta)$.
	On the other hand, by \eqref{NBF} and the definition of
	$a_{\omega,\delta}$, the volume terms and the finite-rank
	modification are real, while the imaginary part of the
	boundary term is the negative of $\delta$ times the
	imaginary part of the DtN boundary pairing. Consequently, it follows from $\operatorname{Im} 	a_{\omega,\delta}(u,u)
	=\operatorname{Im}\overline{\bm c^T\bm U(\omega,\delta)\bm c}$ that
	\begin{equation}\label{ImQk}
	\operatorname{Im}\left\{
	\frac{\beta_0}{\omega^2}
	\bm a_{2m}^T\bm V
	\big(\bm I-\bm U(\omega,\omega^2/\beta_0)\big)
	\bm V\bm a_{2m}
	\right\}
	=-\operatorname{Im}\mathcal Q^k(u,u),
	\end{equation}
	where
	\[
	\mathcal Q^k(u,u):=
	\sum_{i=1}^{2}\sum_{j=1}^{N}
	\left(
	\int_{\Gamma_{i;j}^{+}}\overline u\,\mathcal T^k[u]\,\mathrm d\sigma
	-\int_{\Gamma_{i;j}^{-}}\overline u\,\mathcal T^k[u]\,\mathrm d\sigma
	\right).
	\]
	Arguing as in the derivation of \eqref{GreenBR}--\eqref{ImGreenBR}, we can obtain that
 only the common exterior boundaries contribute to
	$\operatorname{Im}\mathcal Q^k(u,u)$, that is
\[
\ds \operatorname{Im}	\mathcal Q^k(u,u) = \operatorname{Im} \sum_{i=1}^2\int_{\Gamma_{i;1}^{+}}\overline u\,\mathcal T^k[u]\,\mathrm d\sigma.
\]
	The boundary values of
	$u$ on these outermost boundaries converge to
	$\hat{\bm a}_{2m}$ as $\omega\to0$. Hence, by using \eqref{F_expansion_even}, \eqref{Imata} and matching the coefficient of
	$\omega^3$  on both sides of \eqref{ImQk}, we obtain 
	\[
	\operatorname{Im}\left(
	\bm a_{2m}^T  L_3(\beta_0)\bm a_{2m}
	\right)
	=-\frac{1}{3\pi v^3}
	\(\hat{\bm a}_{2m}^{(1)}\hat M_{1;1}^{1}\)^2,
	\]
	which, together with \eqref{eigenvect}, \eqref{beta3} and \eqref{eta12m}, yields \eqref{eta2m}.
	
	
	We next determine the sign of $\eta_{1,m}$. 
	For the remainder of the proof, denote the corresponding
	linear combinations of the coefficient functions by
	\begin{equation}\label{urs}
	u_{r,s}:=
	\sum_{p=1}^{2}\sum_{q=1}^{N}
	\bm c^{{\((p-1)N+q\)}}\,u_{p;q;r,s}.
	\end{equation}
	In particular, Assumption \ref{as51}-(i) and
	\eqref{ujevenodd0} imply
	\[
	u_{0,0}=\sum_{p=1}^{2}\sum_{q=1}^{N}
	\bm a_{2m}^{\((p-1)N+q\)}\chi_{D_{p;q}},
	\qquad
	u_{2,0}
	=\frac{1}{v_{\rm r}^{2}}
	\sum_{p=1}^{2}\sum_{q=1}^{N}
	\frac{\bm a_{2m}^{((p-1)N+q)}}{|D_{1;q}|}
	\chi_{D_{p;q}}.
	\]
	Recall the zero-frequency form from \eqref{NBF}:
	\[
	a_{0,0}(u,v)
	=\sum_{i=1}^{2}\sum_{j=1}^{N}
	\left(
	\int_{D_{i;j}}\nabla u\cdot\nabla\overline v\,\mathrm dx
	+\int_{D_{i;j}}u\,\mathrm dx
	\int_{D_{i;j}}\overline v\,\mathrm dx
	\right).
	\]
	For boundary data $f,g$ on all interfaces, set
	\[
	\mathfrak b_s(f,g):=
	\sum_{i=1}^{2}\sum_{j=1}^{N}
	\left(
	\int_{\Gamma_{i;j}^{+}}\overline f\,\mathcal T_s[g]\,\mathrm d\sigma
	-\int_{\Gamma_{i;j}^{-}}\overline f\,\mathcal T_s[g]\,\mathrm d\sigma
	\right), s=0,2.
	\]
	The coefficient problems \eqref{ujmn}, in weak form, give
	\begin{equation}\label{weak_u01_u02_even}
	\begin{aligned}
	a_{0,0}(u_{0,1},v)&=\mathfrak b_0(v,u_{0,0}),\quad 
	a_{0,0}(u_{0,2},v)=\mathfrak b_0(v,u_{0,1}),\\
	a_{0,0}(u_{2,1},v)&=
	\frac{1}{v_{\rm r}^{2}}\int_{\mathbf D}u_{0,1}\overline v\,\mathrm dx
	+\mathfrak b_0(v,u_{2,0})
	+\frac{1}{v^{2}}\mathfrak b_2(v,u_{0,0}).
	\end{aligned}
	\end{equation}
	By using \eqref{uj01Di}, \eqref{cvam}, \eqref{urs} and the first equation of \eqref{weak_u01_u02_even}, we have
	\[
	\begin{aligned}
|D_{i;j}|\int_{D_{i;j}}u_{0,1}\,\mathrm dx = 	a_{0,0}(u_{0,1},\chi_{D_{i;j}})
=\mathfrak b_0(\chi_{D_{i;j}},u_{0,0})=-(\mathcal C\bm a_{2m})^{((i-1)N+j)}=-\lambda_{2m}|D_{i;j}|\bm a_{2m}^{((i-1)N+j)}.
	\end{aligned}
	\]
Moreover, by the definition of $\bm U_{r,s}$ and the identity
	\[
	a_{0,0}(u_{0,0},v)
	=\sum_{p=1}^{2}\sum_{q=1}^{N}
	\bm c^{{\((p-1)N+q\)}}\int_{D_{p;q}}\overline v\,\mathrm dx,
	\]
	we obtain
	\begin{equation}\label{U02_energy_even}
	\bm c^T\bm U_{0,2}\bm c
	=a_{0,0}(u_{0,0},u_{0,2})
	=a_{0,0}(u_{0,1},u_{0,1})=\int_{\mathbf D}|\nabla u_{0,1}|^2\,\mathrm dx
	+\lambda_{2m}^2\bm a_{2m}^T\bm a_{2m}.
	\end{equation}
	Taking $v=u_{0,0}$ in the last equation of
	\eqref{weak_u01_u02_even} gives
	\begin{equation}\label{U21}
	\begin{aligned}
	\bm c^T\bm U_{2,1}\bm c
	=\frac{1}{v_{\rm r}^{2}}
	\int_{\mathbf D}u_{0,1}u_{0,0}\,\mathrm dx
	+\mathfrak b_0(u_{0,0},u_{2,0})
	+\frac{1}{v^{2}}\mathfrak b_2(u_{0,0},u_{0,0})=-\frac{2\lambda_{2m}}{v_{\rm r}^{2}}
	\bm a_{2m}^T\bm a_{2m}
	+\frac{1}{v^{2}}\mathfrak b_2(u_{0,0},u_{0,0}),
	\end{aligned}
	\end{equation}
	where
	\[
	\int_{\mathbf D}u_{0,1}u_{0,0}\,\mathrm dx
	=\bm a_{2m}^T\bm U_{0,1}\bm c
	=-\lambda_{2m}\bm a_{2m}^T\bm a_{2m},
	\qquad
	\mathfrak b_0(u_{0,0},u_{2,0})
	=-\frac{\lambda_{2m}}{v_{\rm r}^{2}}
	\bm a_{2m}^T\bm a_{2m}.
	\]
	
	We next establish the positivity of $\mathfrak b_2(u_{0,0},u_{0,0})$. Let $v_{u_{0,0}}^k$ be the solution of the host
	Dirichlet problem \eqref{exterior_problem} with boundary data
	given by the trace of $u_{0,0}$. Arguing as in the derivation of \eqref{wGamma12infty_AS}, the antisymmetry of the even
	dimer mode \eqref{eigenvect} under reflection across $x_1=0$ implies that
	$v_{u_{0,0}}^0(x)=O(|x|^{-2})$ and belongs to $L^2(D_0^c)$. For the bounded host components, the vanishing of
	$\mathcal T_1$ on the short-range blocks in \eqref{T_1expre}
	implies that the coefficient of $k$ in the corresponding
	host solutions is zero. On the unbounded component, the
	same conclusion follows from  the
	antisymmetric outer boundary data. Thus, on every host
	component, the real low-frequency expansion starts as
	$v_{u_{0,0}}^k=v_{u_{0,0}}^0+k^2v_{u_{0,0}}^{(2)}+o(k^2)$. For a bounded host component
	$D_{i;j}^c$, Green's identity gives
	\begin{equation}\label{Dijc}
	\int_{\Gamma_{i;j}^{-}}\overline{u_{0,0}}\,\mathcal T^k[{u_{0,0}}]\,\mathrm d\sigma
	-\int_{\Gamma_{i;j+1}^{+}}\overline{u_{0,0}}\,\mathcal T^k[{u_{0,0}}]\,\mathrm d\sigma
	=\int_{D_{i;j}^c}
	\left(|\nabla v_{u_{0,0}}^k|^2
	-k^2|v_{u_{0,0}}^k|^2\right)\,\mathrm dx, i=1,2,\;j<N,
	\end{equation}
	and
	\begin{equation}\label{DiNc}
	\int_{\Gamma_{i;N}^{-}}\overline{u_{0,0}}\,\mathcal T^k[{u_{0,0}}]\,\mathrm d\sigma
	=\int_{D_{i;N}^c}
	\left(|\nabla v_{u_{0,0}}^k|^2
	-k^2|v_{u_{0,0}}^k|^2\right)\,\mathrm dx, i=1,2.
	\end{equation}
	Expanding
	$v_{u_{0,0}}^k=v_{u_{0,0}}^0+k^2v_{u_{0,0}}^{(2)}+o(k^2)$
	in the real part, the cross term
	$\int_{D_{i;j}^c}\nabla v_{u_{0,0}}^0\cdot\nabla v_{u_{0,0}}^{(2)} \,\d x$
	vanishes because $v_{u_{0,0}}^0$ is harmonic and $v_{u_{0,0}}^{(2)}$ has
	zero Dirichlet trace. Hence the coefficient of $k^2$
	in the DtN pairing is $-\int_{D_{i;j}^{c}}|v_{u_{0,0}}^0|^2 \d x$.
	The same calculation on $D_0^c\cap B_R$, followed by
	$R\to\infty$, gives the same identity on the unbounded
	component. 
	Arguing as in the derivation of \eqref{GreenBR}, we can obtain that	
	\begin{equation}\label{GreenBRD0c}
	\begin{aligned}
	 - \sum_{i=1}^2 \int_{\Gamma_{i;1}^+}
	\overline{u_{0,0}}\,\mathcal T^k[{u_{0,0}}]\,\d\sigma
	=
	\int_{D_0^c}
	\left(|\nabla v_{u_{0,0}}^k|^2-k^2|v_{u_{0,0}}^k|^2\right)\d x.
	\end{aligned}
	\end{equation}
	Indeed, the static dipole decay makes
	$v_{u_{0,0}}^0\in L^2(D_0^c)$, and the boundary term at $|x|=R$
	has no real contribution at order $k^2$; the relevant
	cross-boundary term tends to zero because
	$\partial_rv_{u_{0,0}}^0=O(R^{-3})$ while $v_{u_{0,0}}^{(2)} = O(1)$ and $\partial_rv_{u_{0,0}}^{(2)} = O(R^{-1})$. Summing over all host
	components \eqref{Dijc}--\eqref{GreenBRD0c}, we obtain
	\begin{equation}\label{B2_energy_even}
	\mathfrak b_2(u_{0,0},u_{0,0})
	=\int_{\mathbb R^3\setminus\overline{\mathbf D}}
	|v_{u_{0,0}}^0(x)|^2\,\mathrm dx.
	\end{equation}
	By using \eqref{eigenvect}, we can obtain that $v_{u_{0,0}}^0$ is not identically zero, and
	$
	\mathfrak b_2(u_{0,0},u_{0,0})>0.
	$
	This, together with \eqref{beta2}, \eqref{eta12m} \eqref{U02_energy_even}, \eqref{U21} and the notation $\bm c=\bm V\bm a_{2m}$, implies that 
	\[
	\begin{aligned}
 \eta_{1,m}
	=&-\frac{v_{\rm r}^3\lambda_{2m}^{1/2}}{2}\left[\frac{\lambda_{2m}}{v_{\rm r}^{2}}
	\bm a_{2m}^T\bm a_{2m}
	+\bm a_{2m}^T\bm V\bm U_{2,1}\bm V\bm a_{2m}
	+\frac{1}{\lambda_{2m}v_{\rm r}^{2}}
	\bm a_{2m}^T\bm V\bm U_{0,2}\bm V\bm a_{2m}\right]\\
	&=-\frac{v_{\rm r}^3\lambda_{2m}^{1/2}}{2}\left[
	\frac{1}{v^{2}}\mathfrak b_2(u_{0,0},u_{0,0})
	+
	\frac{
		a_{0,0}(u_{0,1},u_{0,1})
		-\lambda_{2m}^2\bm a_{2m}^T\bm a_{2m}}
	{\lambda_{2m}v_{\rm r}^{2}}\right]
	<0.
	\end{aligned}
	\]
	
	We finally apply Lemma \ref{lem:PNGreen} to each individual shell
	$\Omega=D_{i;j}$. 
	Set
	$
	f_{p;q;m,n}^{i;j}
	:=\frac{1}{v_{\rm r}^{2}}
	u_{p;q;m-2,n}\big|_{D_{i;j}}
	+\delta_{m,0}\delta_{n,0}\delta_{i,p}\delta_{j,q},$ $	h^{i;j,\pm}_{p;q;m,n}
	:=\sum_{s=0}^{m}\frac{1}{v^s}
	\mathcal T_s[u_{p;q;m-s,n-1}|_{\Gamma^\pm_{i;j}}]$,
	and $
	\mu_{p;q;m,n}^{i;j}
	:=\int_{D_{i;j}}u_{p;q;m,n}(x)\,\mathrm dx.
$
	Then, from \eqref{ujmn}, 
	the restriction of $u_{p;q;m,n}$ to $D_{i;j}$ satisfies
	the Poisson--Neumann problem
	\begin{equation}\label{PN_coefficient_problem_even}
	\begin{cases}
	\ds 	-\Delta u_{p;q;m,n}+\mu_{p;q;m,n}^{i;j}
	=f_{p;q;m,n}^{i;j}&\text{in }D_{i;j},\\
	\nm
	\ds	\ddp{u_{p;q;m,n}}{\nu}
	=h_{p;q;m,n}^{i;j,\pm}&\text{on }\Gamma^\pm_{i;j}.
	\end{cases}
	\end{equation}
	It follows from \eqref{PN_compatibility_even} that
	\begin{equation}\label{PN_coefficient_mean_even}
	\begin{aligned}
	\mu_{p;q;m,n}^{i;j}
	=\frac{1}{|D_{i;j}|}\bigg[
	\int_{D_{i;j}}f_{p;q;m,n}^{i;j}(x)\,\mathrm dx+\int_{\Gamma_{i;j}^{+}}h^{i;j,+}_{p;q;m,n}\,\mathrm d\sigma
	-\int_{\Gamma_{i;j}^{-}}h^{i;j,-}_{p;q;m,n}\,\mathrm d\sigma
	\bigg].
	\end{aligned}
	\end{equation}
	Let $G_{D_{i;j}}$ denote the Neumann Green function of
	$D_{i;j}$, normalized as in \eqref{Neumann_Green_even}.
	Lemma \ref{lem:PNGreen} yields the pointwise representation
	\begin{equation}\label{PN_coefficient_Green_even}
	\begin{aligned}
	u_{p;q;m,n}(x)
	={}&\frac{\mu_{p;q;m,n}^{i;j}}{|D_{i;j}|}
	+\int_{D_{i;j}}G_{D_{i;j}}(x,y)
	f_{p;q;m,n}^{i;j}(y)\,\mathrm dy\\
	&+\int_{\Gamma_{i;j}^{+}}
	G_{D_{i;j}}(x,y)h^{i;j,+}_{p;q;m,n}(y)\,\mathrm d\sigma(y)-\int_{\Gamma_{i;j}^{-}}
	G_{D_{i;j}}(x,y)h^{i;j,-}_{p;q;m,n}(y)\,\mathrm d\sigma(y),\;x\in D_{i;j}.
	\end{aligned}
	\end{equation}
	We now specialize these formulas to the coefficients needed	in $\bm U_{0,2}$ and $\bm U_{2,1}$. For $(m,n)=(0,2)$, one has $h^{i;j,\pm}_{p;q;0,2}=\mathcal T_0[u_{p;q;0,1}|_{\Gamma_{i;j}^{\pm}}]$ and $f_{p;q;0,2}^{i;j} = 0$. Consequently, using \eqref{PN_coefficient_mean_even} yields \eqref{U02_entry_even02}.
	For $(m,n)=(2,1)$, the recursion \eqref{ujmn} and
	$u_{p;q;1,0}=0$ give
	$
	f_{p;q;2,1}^{i;j}
	=\frac{1}{v_{\rm r}^{2}}u_{p;q;0,1}|_{D_{i;j}},
	$
	$
	h^{i;j\pm}_{p;q;2,1}
	=\mathcal T_0[u_{p;q;2,0}|_{\Gamma_{i;j}^\pm}]
	+\frac{1}{v^2}\mathcal T_2[u_{p;q;0,0}|_{\Gamma_{i;j}^\pm}].
	$
	It follows that \eqref{U21_entry_even21} holds.
	This completes the proof.
\end{proof}

\begin{rem}\label{higherorder}
The higher-order terms in the expansions of the resonant modes $u_{p;q}$, which are required for the computation of $\bm U_{0,2}$ and $\bm U_{2,1}$, can be explicitly determined by means of the Neumann Green function defined in \eqref{Neumann_Green_even} and Lemma \ref{lem:PNGreen}. More specifically, we have the following representations for $x\in D_{i;j}$:
\begin{equation}\label{u01_Green_even01}
\begin{aligned}
u_{p;q;0,n}(x)
&=\frac{
	\int_{\Gamma_{i;j}^{+}}\mathcal T_0[u_{p;q;0,n-1}|_{\Gamma_{i;j}^{+}}]
	\,\mathrm d\sigma
	-\int_{\Gamma_{i;j}^{-}}\mathcal T_0[u_{p;q;0,n-1}|_{\Gamma_{i;j}^{-}}]
	\,\mathrm d\sigma}{|D_{i;j}|^2}\\
&\quad
+\int_{\Gamma_{i;j}^{+}}G_{D_{i;j}}(x,y)
\mathcal T_0[u_{p;q;0,n-1}|_{\Gamma_{i;j}^{+}}](y)\,\mathrm d\sigma(y)  -\int_{\Gamma_{i;j}^{-}}G_{D_{i;j}}(x,y)
\mathcal T_0[u_{p;q;0,n-1}|_{\Gamma_{i;j}^{-}}](y)\,\mathrm d\sigma(y),\;n=1,2,
\end{aligned}
\end{equation}
	\begin{equation}\label{u21_Green_even21}
	\begin{aligned}
	u_{p;q;2,1}(x)
	={}&\frac{1}{|D_{i;j}|^2}\bigg[
	\frac{1}{v_{\rm r}^{2}}\int_{D_{i;j}}
	u_{p;q;0,1}\,\mathrm dx+\int_{\Gamma_{i;j}^{+}}
	\left(\mathcal T_0[u_{p;q;2,0}|_{\Gamma_{i;j}^+}]
	+\frac{1}{v^{2}}\mathcal T_2[u_{p;q;0,0}|_{\Gamma_{i;j}^+}]\right)
	\,\mathrm d\sigma\\
	&-\int_{\Gamma_{i;j}^{-}}
	\left(\mathcal T_0[u_{p;q;2,0}|_{\Gamma_{i;j}^-}]
	+\frac{1}{v^{2}}\mathcal T_2[u_{p;q;0,0}|_{\Gamma_{i;j}^-}]\right)
	\,\mathrm d\sigma
	\bigg]+\frac{1}{v_{\rm r}^{2}}\int_{D_{i;j}}
	G_{D_{i;j}}(x,y)u_{p;q;0,1}(y)\,\mathrm dy\\
	&+\int_{\Gamma_{i;j}^{+}}G_{D_{i;j}}(x,y)
	\left(\mathcal T_0[u_{p;q;2,0}|_{\Gamma_{i;j}^+}]
	+\frac{1}{v^2}\mathcal T_2[u_{p;q;0,0}|_{\Gamma_{i;j}^+}]\right)(y)
	\,\mathrm d\sigma(y)\\
	&-\int_{\Gamma_{i;j}^{-}}G_{D_{i;j}}(x,y)
	\left(\mathcal T_0[u_{p;q;2,0}|_{\Gamma_{i;j}^-}]
	+\frac{1}{v^2}\mathcal T_2[u_{p;q;0,0}|_{\Gamma_{i;j}^-}]\right)(y)
	\,\mathrm d\sigma(y).
	\end{aligned}
	\end{equation}
\end{rem}

\begin{thm}\label{dimer_mono_dipole}
	Suppose that Assumption \ref{as51} holds. Set
	$\omega_{m}:= \delta^{\frac{1}{2}}\lambda_m^{\frac{1}{2}}v_\rmr$ for $m=1,\ldots,2N$.
	Fix $j\in\{1,\ldots,N\}$.	For $\omega\in \RR$ satisfying $\omega-\omega_{2j-1} = O(\delta)$ or $\omega-(\omega_{2j}+\eta_{1,j}\delta^{3/2})=
	O(\delta^2)$, the scattered field to \eqref{main_equation} admits the following monopole and dipole approximations as  $|x|\to\infty$,  and $\delta\to 0$:
	\[
	\begin{aligned}
	u^{\textup{s}}(x)  &=\sum_{m=1}^{N} \widehat{R}_{2m-1}(\omega)
	u^{\textup{in}}(0) G_k(x)(1+ O(\delta^{\frac{1}{2}})+O(|x|^{-2}))   \\
	&\quad  +\sum_{m=1}^{N} \widetilde{R}_{2m}(\omega) 
	\partial_1 u^{\textup{in}}(0)\partial_1 G_k(x)   (1+ O(\delta^{\frac{1}{2}})+O(|x|^{-1})),
	\end{aligned}
	\]
	where the monopole and dipole resonance enhancement coefficients are given, for  $m =1,2,\ldots,N,$ by
	\[
	\widehat{R}_{2m-1}(\omega):=\frac{1}{\lambda_{2m-1}}  \frac{ \(\bm{a}_{2m-1}^{(1)}    \bm{e}^T\textup{Cap}(\mathbf{D})^{(\mathrm{L})} \bm{e}\)^2  }{\frac{\omega^2}{\omega^2_{2m-1}} - 1 +\i  \frac{\omega }{4\pi\lambda_{2m-1} v} \({\bm{a}}_{2m-1}^{(1)} \bm{e}^T \textup{Cap}(\mathbf{D})^{(L)}\bm{e}\)^2}=\chi_{\{m=j\}}O(\delta^{-\frac{1}{2}})+\chi_{\{m\neq j\}}O(1),
	\]
	and
	\[
	\widetilde{R}_{2m}(\omega): = \frac{1}{\lambda_{2m}}  \frac{4
		\(\hat{{M}}_{1;1}^{1}\bm{a}_{2m}^{(1)}\)^2 }{1-\frac{\omega^2}{\omega_{2m}^2}  +2\eta_{1,m} \delta^{\frac{3}{2}}\frac{1}{\omega_{2m}} -2\i  \eta_{2,m}\delta^2\frac{\omega}{\omega^2_{2m}}} = \chi_{\{m=j\}}O(\delta^{-\frac{3}{2}})+\chi_{\{m\neq j\}}O(1),
	\]
	with $\eta_{1,m}<0$ and $\eta_{2,m}>0$ being given by \eqref{eta1m}--\eqref{eta2m}, respectively.
\end{thm}

\begin{proof}[\bf Proof]
	By using Lemma \ref{lem:even_frequency_expansion} and arguing as in the derivation of \eqref{monoestimate}, we have that  for $\omega\in \RR$ with $\omega-\omega_{2j-1} = O(\delta)$,
	\[
	\begin{aligned}
	&\quad \frac{\delta	v_{\rmr}^2 \(\bm{a}_{2m-1}^{(1)}\)^2   \(1-\i\omega \tau_v \) \bm{e}^T\textup{Cap}(\mathbf{D})^{(\mathrm{L})} \bm{e} }{\omega^2 - |\omega_{2m-1}^{\pm}(\delta)|^2 -2\i \omega\Im(\omega_{2m-1}^{\pm}(\delta))} \frac{\(1 - \i\omega\tau_{v,2m-1} \)^2}{\(1- \frac{ \i\omega}{4\pi v}  \bm{e}^T \textup{Cap}(\mathbf{D})^{(\mathrm{L})} \bm{e} \)}\\ &=  \frac{\delta	v_{\rmr}^2 \(\bm{a}_{2m-1}^{(1)}\)^2    \bm{e}^T\textup{Cap}(\mathbf{D})^{(\mathrm{L})} \bm{e} }{\omega^2 - |\omega_{2m-1}^{\pm}(\delta)|^2 -2\i \omega\Im(\omega_{2m-1}^{\pm}(\delta))} \(1+O(\omega) \)\\
	& = \frac{1}{\lambda_{2m-1}}  \frac{ \(\bm{a}_{2m-1}^{(1)}\)^2    \bm{e}^T\textup{Cap}(\mathbf{D})^{(\mathrm{L})} \bm{e} }{\frac{\omega^2}{\omega^2_{2m-1}} - 1 +\i  \frac{\omega }{4\pi\lambda_{2m-1} v} \({\bm{a}}_{2m-1}^{(1)} \bm{e}^T \textup{Cap}(\mathbf{D})^{(L)}\bm{e}\)^2} (1+O(\delta^{\frac{1}{2}}) ) = \chi_{\{m=j\}}O(\delta^{-\frac{1}{2}})+\chi_{\{m\neq j\}}O(1),
	\end{aligned}
	\]
	Moreover, using
	$|\omega_{2m}^\pm(\delta)|^2=  \delta\lambda_{2m}v^2_\rmr  + 2\lambda_{2m}^{\frac{1}{2}}v_\rmr\eta_{1,m} \delta^{2}  +O(\delta^3)$ and
	$\omega=O(\delta^{\frac{1}{2}})$, we have
	\[
	\begin{aligned}
	\omega^2-|\omega_{2m}^\pm(\delta)|^2
	-2\mathrm{i}\omega\Im(\omega_{2m}^\pm(\delta)) &= \omega^2 - \omega_{2m}^2 -2\lambda_{2m}^{\frac{1}{2}}v_\rmr\eta_{1,m} \delta^{2}  +2\i\eta_{2,m} \omega\delta^2+O(\delta^3)\\
	&=
	\omega_{2m}^2\bigl(b_{2m}(\omega,\delta)+O(\delta^2)\bigr),
	\end{aligned}
	\]
	where
	\[
	b_{2m}(\omega,\delta)
	:=
	\frac{\omega^2}{\omega_{2m}^2}-1  -\frac{2\eta_{1,m} \delta^{\frac{3}{2}}}{\omega_{2m}} +2\i  \eta_{2,m}\delta^2\frac{\omega}{\omega^2_{2m}}.
	\]
	For $m=j$, it follows from  $\omega-(\omega_{2j}+\eta_{1,j}\delta^{3/2})=
	O(\delta^2)$  that
	\[
	\begin{aligned}
	b_{2j}(\omega,\delta)
	&=
	\frac{(\omega-\omega_{2j}-\eta_{1,j}\delta^{3/2})
		(\omega+\omega_{2j}+\eta_{1,j}\delta^{3/2})}{\omega_{2j}^2}
	+\frac{\eta_{1,j}^{\,2}\delta^3}{\omega_{2j}^2}
	+2\mathrm{i}\eta_{2,j}\delta^2
	\frac{\omega}{\omega_{2j}^2} = O(\delta^{\frac{3}{2}}).
	\end{aligned}
	\]
	For $m\ne j$, the simplicity of
	the generalized capacitance eigenvalues (cf. \eqref{eigenvalsimple}) gives
	\[
	b_{2m}(\omega,\delta)=\frac{\lambda_{2j}}{\lambda_{2m}}-1+O(\delta) = O(1).
	\]
	Consequently, for each $m$,
	\[
	\begin{aligned}
	&\quad \frac{-4\delta v_{\rmr}^2  
		\(\hat{{M}}_{1;1}^{1}\bm{a}_{2m}^{(1)}\)^2
	}{\omega^2 - |\omega_{2m}^{\pm}(\delta)|^2 -2\i \omega\Im(\omega_{2m}^{\pm}(\delta))}  = \frac{-4\delta v_{\rmr}^2  
		\(\hat{{M}}_{1;1}^{1}\bm{a}_{2m}^{(1)}\)^2 }{\omega_{2m}^2\bigl(b_{2m}(\omega,\delta)+O(\delta^2)\bigr)} \\
	& = \frac{1}{\lambda_{2m}}  \frac{4
		\(\hat{{M}}_{1;1}^{1}\bm{a}_{2m}^{(1)}\)^2 }{1-\frac{\omega^2}{\omega_{2m}^2}  +2\eta_{1,m} \delta^{\frac{3}{2}}\frac{1}{\omega_{2m}} -2\i  \eta_{2,m}\delta^2\frac{\omega}{\omega^2_{2m}}} \(1+O(\delta^{\frac{1}{2}}) \) = \chi_{\{m=j\}}O(\delta^{-\frac{3}{2}})+\chi_{\{m\neq j\}}O(1).
	\end{aligned}
	\]
	These, together with Proposition \ref{prop_mono_dipole}, conclude the proof.
\end{proof}

\begin{rem}
	The result of Theorem \ref{dimer_mono_dipole} agrees with that of \cite[Theorem 4.2]{AFLYZQAM19}, up to a reformulation of the denominators. Indeed, by \eqref{psiei}, \eqref{y1psi}, and \eqref{hatM111}, the constant $P$ introduced in \cite[Eq. (4.3)]{AFLYZQAM19} can be expressed as
	\[
	P = \int_{\Gamma_{1}^+}  y_1 \cdot \(\bm\psi_1( y)-\bm\psi_2( y)\) ~\d \sigma( y) = 2\hat{{M}}_{1;1}^{1}.
	\]
In the proof of the Lemma \ref{lemhatM111geq0}, it can be seen that the positivity of $\hat{{M}}_{1;1}^{1}$ is guaranteed by Assumption \ref{as51}-(ii); if $D_1$ and $D_2$ are swapped, then $\hat{{M}}_{1;1}^{1}$ will change sign.	
	We remark that, for the single-layer spherical dimer considered in \cite{AFLYZQAM19}, the explicit value of $P$ is negative. This apparent sign difference is solely due to the fact that the two inclusions $D_1$ and $D_2$ are labeled in the opposite order to that adopted in Assumption \ref{as51}-(ii).
\end{rem}

\section{Numerical computations}\label{sec6}

In this section, we present numerical results to corroborate the theoretical findings of the preceding sections. For computational efficiency, we consider a cluster of Matryoshka-type spherical resonators. We first compare the resonant frequencies computed using the multipole expansion method \cite{DKLZ_JDE2026,AD_book2024} with the generalized capacitance approximations in Theorem~\ref{propeigenfrequency}. We also examine the higher-order frequency corrections and radiative damping of the dipole branches predicted by Lemma~\ref{lem:even_frequency_expansion}. We then visualize the resonant fields and their axial profiles for generic clusters and symmetric dimers, illustrating the spatial structures of the monopole and dipole modes characterized in Theorems~\ref{multipole_expansion} and \ref{dimer_mono_dipole}. 

\subsection{Mode splitting and higher-order resonance asymptotics}
\label{mode_splitting}

In this subsection, we investigate mode splitting in a cluster of concentric Matryoshka-type spherical resonators and examine the higher-order asymptotics of dipole resonances in a symmetric dimer.
We compare resonant frequencies computed by the multipole expansion method \cite{DKLZ_JDE2026,AD_book2024} with the asymptotic approximations in Theorem~\ref{propeigenfrequency} and test the higher-order expansion in Lemma~\ref{lem:even_frequency_expansion}.

\begin{figure}[htbp]
	\centering
	\includegraphics[width=0.95\textwidth]
	{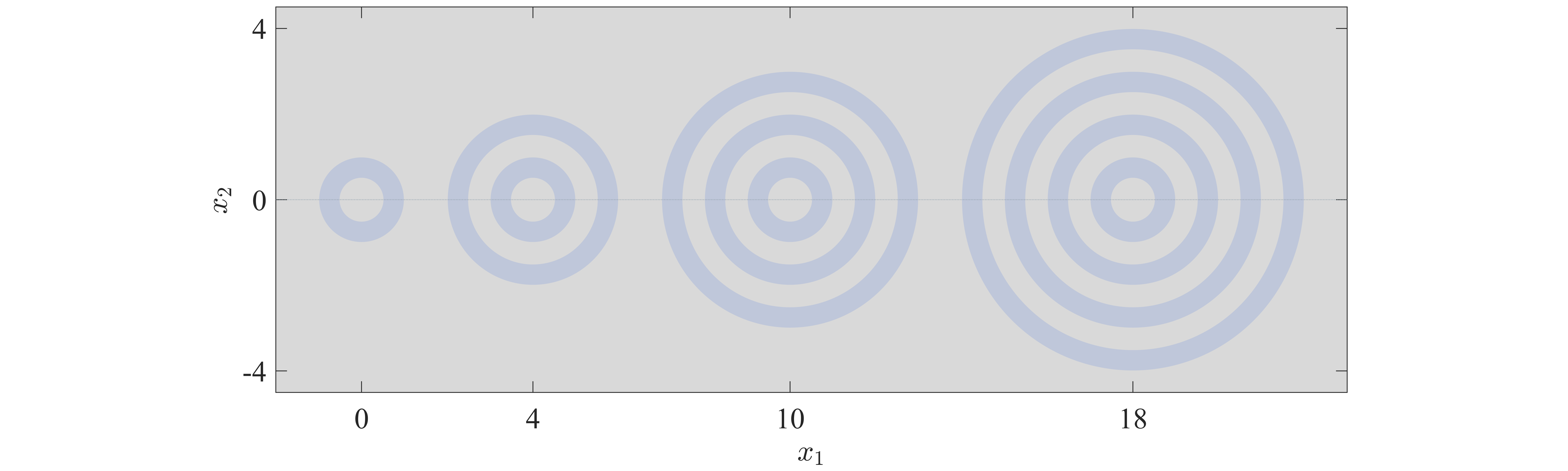}
	\caption{
		Cross-section in the plane $x_1$-$x_2$ of the four
		Matryoshka-type resonators in
		\eqref{radii_MS}--\eqref{centers_MS}. The resonators have
		$1,2,3,4$ shells from left to right, with a clearance of $d=1$
		between neighbouring outer surfaces.
	}
	\label{fig:mode_splitting_M4Nii}
\end{figure}

We place $M$ resonators on the $x_1$-axis, with $N_i$ concentric
shells in the $i$th resonator, $i=1,\ldots,M$.
The total number of resonant shells is
$\mathbf N=\sum_{i=1}^{M}N_i$. We take
\begin{equation}\label{radii_MS}
r_{i;j}^{+}=N_i-j+1,\qquad
r_{i;j}^{-}=N_i-j+\frac12,\qquad
1\leq j\leq N_i.
\end{equation}
Each shell and each internal gap has thickness $1/2$.
Let $\bm{z}_i=(s_i,0,0)$ denote the centre of the $i$th resonator.
We prescribe a common gap of width $d>0$ between the outer
surfaces of neighbouring resonators by setting
\begin{equation}\label{centers_MS}
s_1=0,\qquad
s_{i+1}-s_i=r_{i;1}^{+}+r_{i+1;1}^{+}+d,
\qquad i=1,\ldots,M-1.
\end{equation}
For the configuration shown in Figure~\ref{fig:mode_splitting_M4Nii}, we take $M=4$, $N_i=i$ and $d=1$. The resulting centre coordinates are $(s_1,s_2,s_3,s_4)=(0,4,10,18)$, and the cluster contains ten resonant shells in total. 

\begin{figure}[htbp]
	\centering
	\includegraphics[width=0.8\textwidth]
	{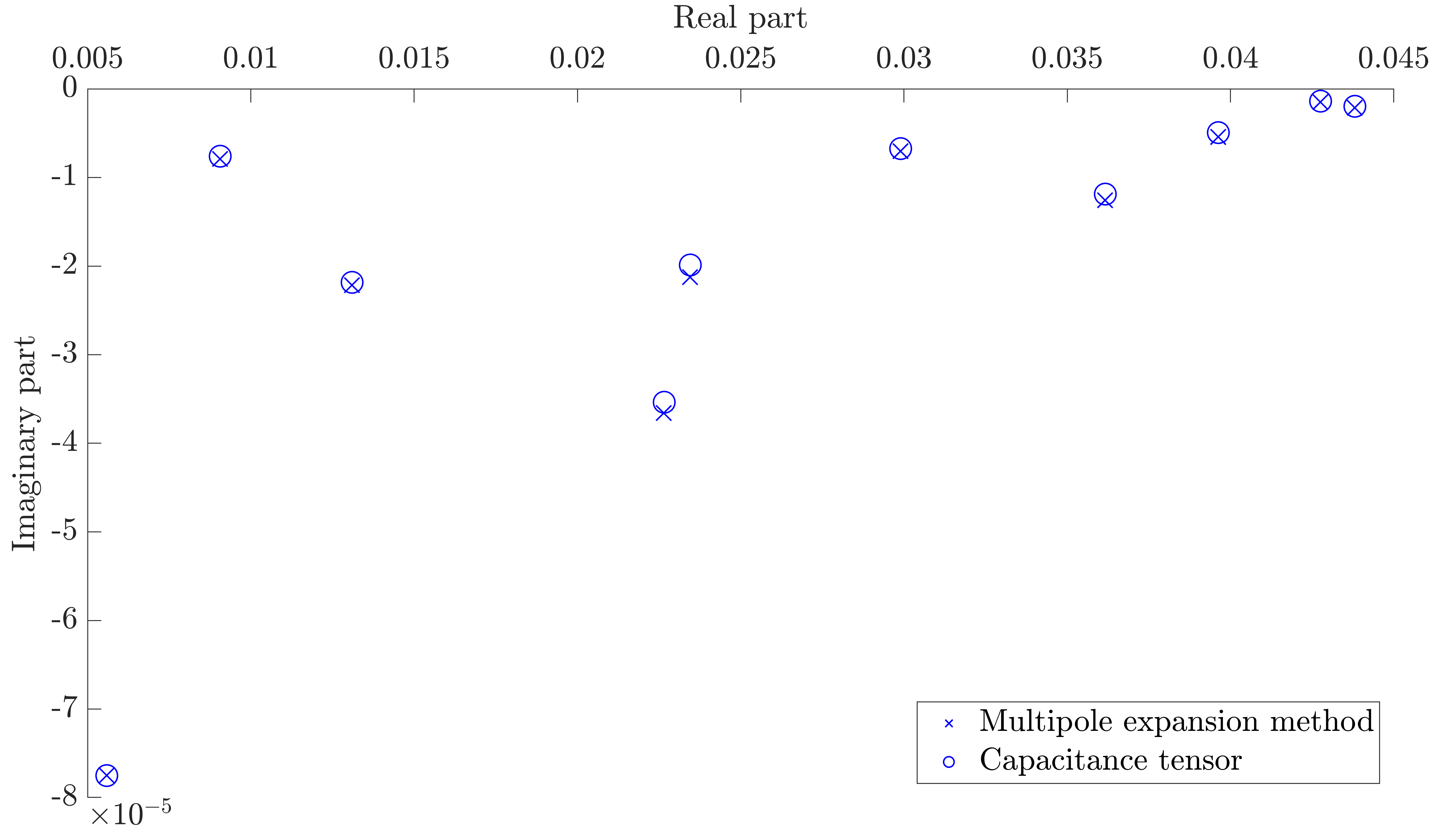}
	\caption{Subwavelength resonant frequencies in the complex plane
		for the four Matryoshka-type resonators comprising ten resonant
		shells shown in Figure~\ref{fig:mode_splitting_M4Nii},
		with $\delta=1/8000$.
	}
	\label{fig:mode_splitting_ten_graded}
\end{figure}

Figure \ref{fig:mode_splitting_ten_graded} compares the ten subwavelength resonant frequencies with positive real parts for the four Matryoshka-type spherical resonators shown in Figure \ref{fig:mode_splitting_M4Nii}.
The material parameters are chosen as $\rho_{\rm r}=\kappa_{\rm r}=1$ and $\rho=\kappa=1/\delta$, with $\delta=1/8000$.
The numerical frequencies are computed using the multipole expansion method, while the asymptotic approximations are obtained from the generalized capacitance eigenvalue problem in Theorem~\ref{propeigenfrequency}. The two sets of results agree closely.
The asymptotic approach also avoids nonlinear root finding:
the multipole calculation uses M\"uller's method
\cite{AK_book2018,AD_book2024}, whereas the asymptotic calculation
requires only the solution of a generalized eigenvalue problem.
These results provide numerical evidence for the capacitance
asymptotics in a cluster whose resonators have different numbers
of concentric shells.

We next examine the higher-order expansion of the dipole
resonances in Lemma~\ref{lem:even_frequency_expansion}.
We consider a reflection-symmetric dimer consisting of two
identical resonators with $N_1=N_2=N$ and a clearance of $d=2$
between their outermost surfaces. 
For this configuration, the subwavelength resonant modes
associated with the branches $\omega_{2m}^+$,
$m=1,\ldots,N$, are odd under reflection across the plane
$x_1=0$. Their leading monopole radiation therefore vanishes,
and the leading imaginary part of each resonant frequency
is of order $\delta^2$.

We first evaluate the theoretical coefficients $\eta_{1,m}$
and $\eta_{2,m}$ using \eqref{eta1m} and \eqref{eta2m},
respectively. In particular, define
\[
\begin{aligned}
u_{2m;0,0}&=\sum_{p=1}^{2}\sum_{q=1}^{N}\bm{a}_{2m}^{{\((p-1)N+q\)}}V_{p;q},&\;u_{2m;0,1}&=\sum_{p=1}^{2}\sum_{q=1}^{N}
|D_{p;q}|\bm{a}_{2m}^{{\((p-1)N+q\)}}u_{p;q;0,1},\qquad
\\
H_{2m}&=\int_{\mathbb R^3\setminus\overline{\mathbf D}}
u_{2m;0,0}^2\,\mathrm dx,&\qquad
E_{2m}&=\int_{\mathbf D}|\nabla u_{2m;0,1}|^2\,\mathrm dx.
\end{aligned}
\]
As established in the proof of
Lemma~\ref{lem:even_frequency_expansion},
\[
\eta_{1,m}
=-\frac{v_{\rm r}^{3}\sqrt{\lambda_{2m}}}{2}
\left(
\frac{H_{2m}}{v^{2}}
+\frac{E_{2m}}{\lambda_{2m}v_{\rm r}^{2}}
\right).
\]
The integral $H_{2m}$ is finite because the static potential
decays as $O(|x|^{-2})$ at infinity.
We integrate the bounded radial host regions analytically
and evaluate the contribution from the truncated exterior
region by Gauss--Legendre quadrature.
The remaining exterior tail is evaluated term by term
using a convergent Legendre expansion.
The energy $E_{2m}$ is computed from the radial and
spherical-harmonic solutions of the auxiliary Neumann problems.
For the radiation coefficient $\eta_{2,m}$, we evaluate
\eqref{eta2m} directly.

\begin{figure}[htbp]
	\centering
	\includegraphics[width=0.99\textwidth]{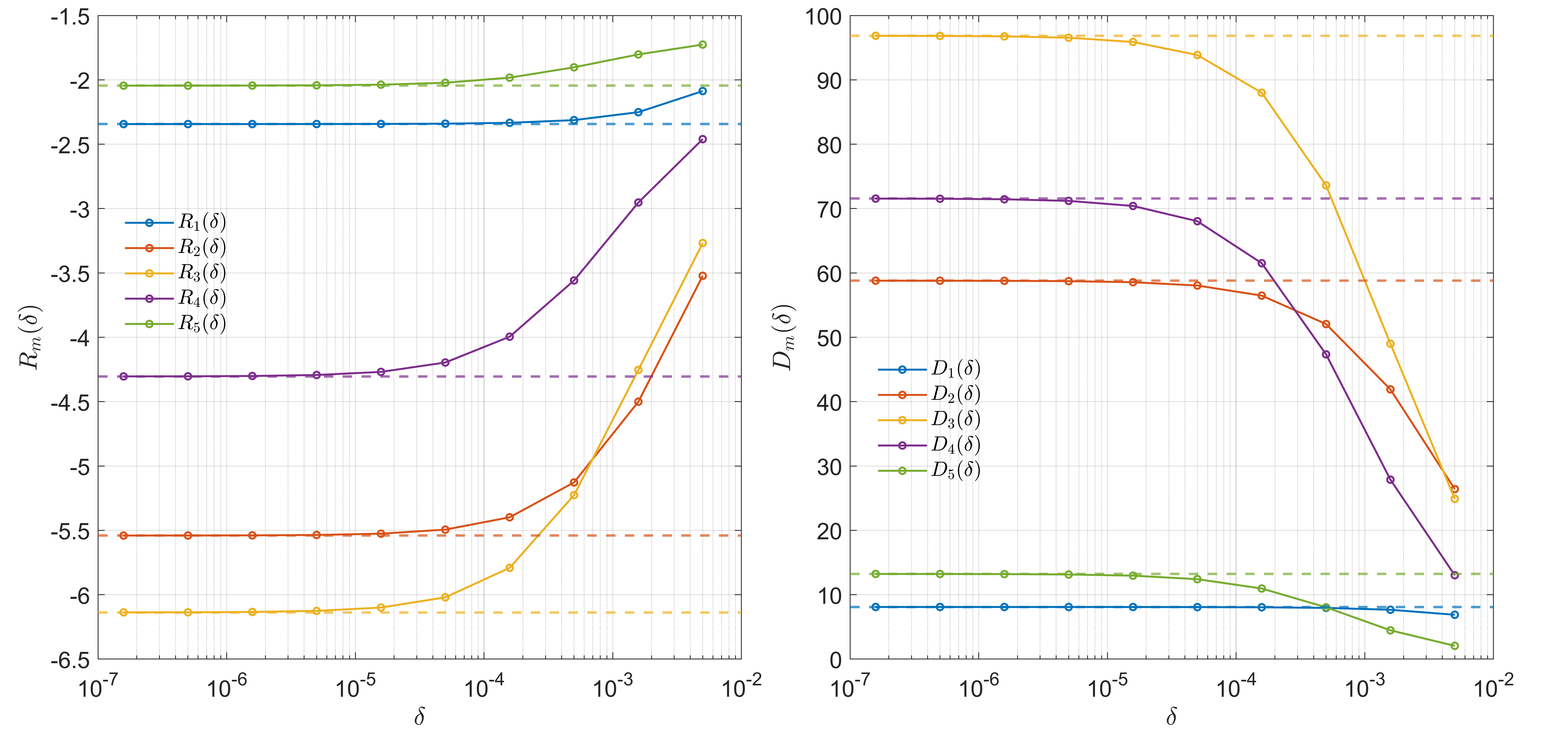}
	\caption{Higher-order dipole resonance expansion for a symmetric dimer of identical five-shell resonators	with a clearance $d=2$.
		Left: scaled real-frequency correction $R_m(\delta)$ and
		right: scaled radiative damping $D_m(\delta)$, defined in
		\eqref{scaled_dipole_MS}. The dashed horizontal lines indicate the independently computed theoretical coefficients $\eta_{1,m}$ and $\eta_{2,m}$, respectively.}
	\label{fig:dipole_high_order_MS}
\end{figure}

To test the two correction terms separately, we plot
\begin{equation}\label{scaled_dipole_MS}
R_m(\delta)=
\frac{\operatorname{Re}\omega_{2m}^{+,\mathrm{num}}
	-v_{\rm r}\sqrt{\delta\lambda_{2m}}}{\delta^{3/2}},
\qquad
D_m(\delta)=
\frac{-\operatorname{Im}\omega_{2m}^{+,\mathrm{num}}}{\delta^2}.
\end{equation}
For the numerical results
presented below, we take $N=5$.
The material parameters are as above, while the contrast varies over
$
\delta_k=\frac{10^{-\frac{k}{2}}}{200},\; k=0,1,\ldots,9.
$
Figure \ref{fig:dipole_high_order_MS} shows that
$R_m(\delta)$ and $D_m(\delta)$ converge to
$\eta_{1,m}<0$ and $\eta_{2,m}>0$, respectively,
as $\delta$ decreases. These results provide numerical support for both the
coefficient formulas and the orders of the correction terms
in Lemma~\ref{lem:even_frequency_expansion}.

\subsection{Resonant modes}

We examine the spatial structure and radiation character of the
subwavelength resonant modes for two configurations,
$(N_1,N_2,N_3)=(1,2,3)$ and $(N_1,N_2)=(3,3)$.
Both configurations have six resonant shells. We use the radii
in \eqref{radii_MS}, a clearance $d=1$ between adjacent outer surfaces,
and the material parameters  $\rho_{\rm r}=\kappa_{\rm r}=1$ and $\rho=\kappa=1/\delta$, with $\delta=1/8000$.
We order the eigenmodes $u_m$ by increasing real part of their resonant frequencies $\omega_{m}^+$.
To compare their spatial amplitudes,  the eigenmodes have been normalized such that $\int_{\mathbf{D}} |u_m(x)|^2\,\mathrm{d}x=1.$
All contour plots within each figure use a common colour scale. Each contour plot of $\operatorname{Re}u_m(x_1,x_2,0)$ is paired with its axial trace $\operatorname{Re}u_m(x_1,0,0)$, using aligned horizontal coordinates and common vertical limits for the traces.

\begin{figure}[htbp]
	\centering
	\includegraphics[width=\textwidth]{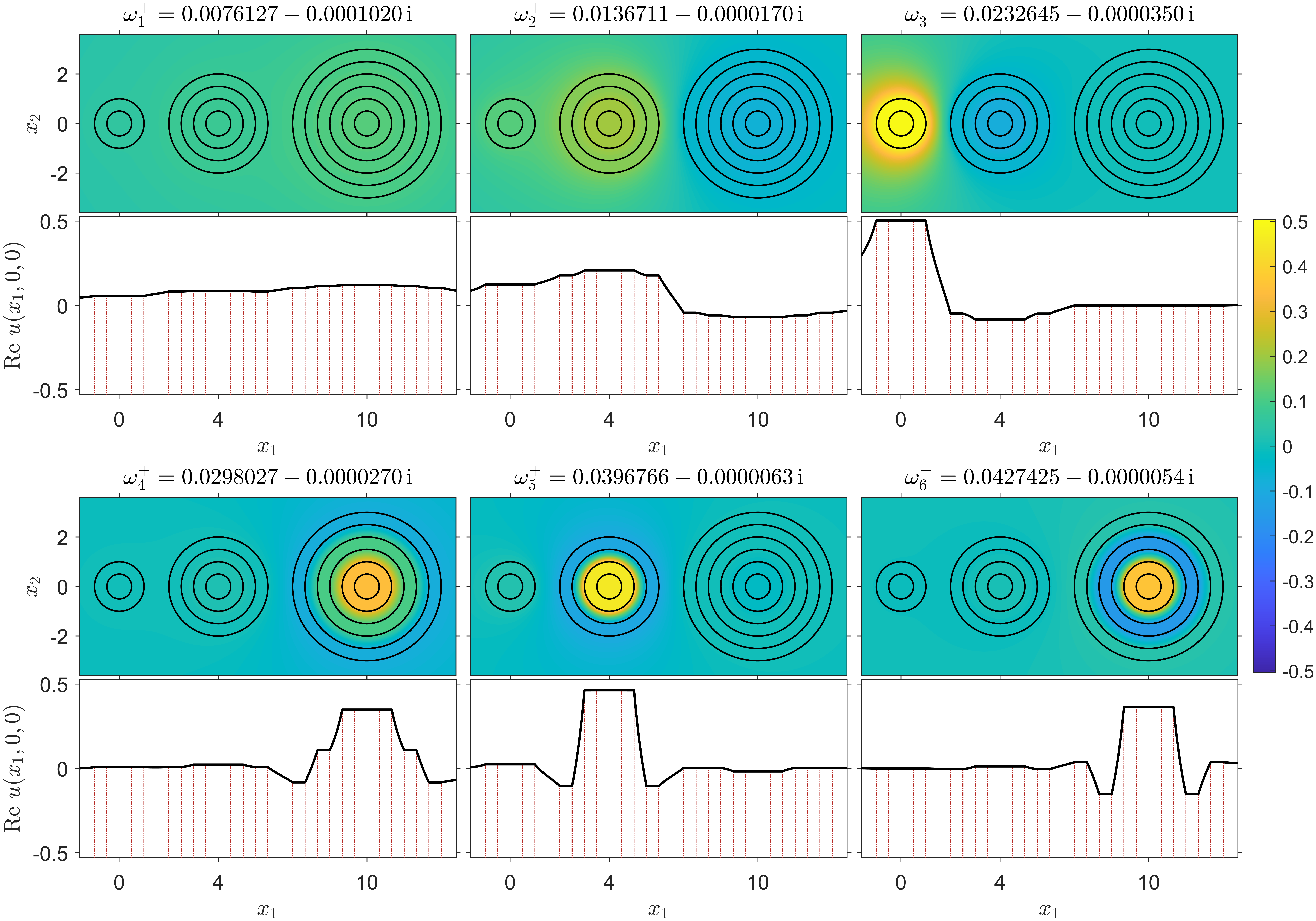}
	\caption{Resonant modes of the generic three-resonator cluster with
		$(N_1,N_2,N_3)=(1,2,3)$, $d=1$, and $\delta=1/8000$.
		For each frequency, the upper panel shows
		$\operatorname{Re}u_m(x_1,x_2,0)$ and the lower panel shows
		$\operatorname{Re}u_m(x_1,0,0)$. Black circles mark the spherical
		interfaces, and red dotted guides indicate their intersections with
		the $x_1$-axis. The modes have unit $L^2(\mathbf{D})$ norm and share one
		colour scale.}
	\label{fig:resonant_modes_M3_123}
\end{figure}

Figure~\ref{fig:resonant_modes_M3_123} shows the generic configuration $(N_1,N_2,N_3)=(1,2,3)$. The pressure is approximately constant within each resonant shell, while the shell amplitudes depend on both the layer and the mode. The axial profiles display the changes of sign and the redistribution of amplitude between the components. This behaviour agrees with the asymptotic eigenmode representation \eqref{eigenmode}, whose leading term is the harmonic extension of the capacitance eigenvector. This configuration illustrates the generic cluster considered in
subsection~\ref{PSA_MRC}. The leading total monopole moments
\[
\(\hat{\bm{a}}_m^T \textup{Cap}(\mathbf{D})^{(\mathrm{L})} \bm{e}\)_{1\leq m\leq 6} = (4.5297,1.8304,2.6171,-2.3114,-1.1085,1.0235), 
\] are nonzero for all six modes. The leading subwavelength approximation of the resonant scattered far field is monopolar, as described by Theorem~\ref{multipole_expansion}.

\begin{figure}[htbp]
	\centering
	\includegraphics[width=\textwidth]{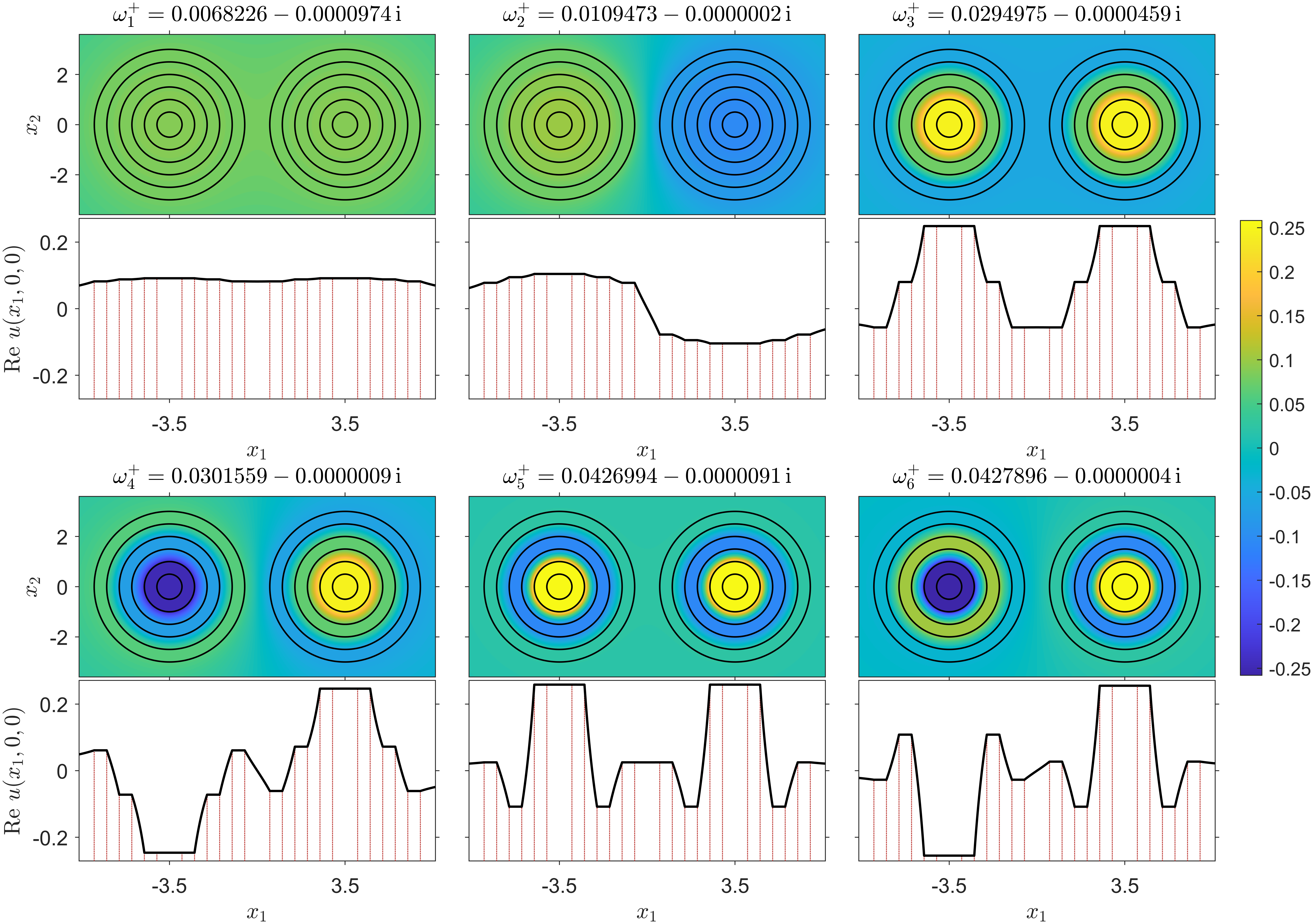}
	\caption{Resonant modes of the symmetric dimer with
		$(N_1,N_2)=(3,3)$, $d=1$, and $\delta=1/8000$.
		Symmetric and antisymmetric pressure profiles identify the
		monopole-coupled and dipole-coupled branches, respectively.
		Each pair contains a planar field and its axial trace. The modes have unit $L^2(\mathbf{D})$ norm and share one	colour scale.
	}
	\label{fig:resonant_modes_M2_33}
\end{figure}

Figure~\ref{fig:resonant_modes_M2_33} considers two identical three-layer resonators. Reflection in the plane halfway between their centres decomposes the modes into symmetric and antisymmetric families. On corresponding shells, the symmetric modes have equal amplitudes, whereas the antisymmetric modes have opposite amplitudes. The symmetric family retains a leading total monopole moment. For the antisymmetric family, the monopole contributions cancel and the first nonzero radiation term is dipolar, oriented along the line joining the centres. The resulting monopole--dipole classification agrees with Theorem~\ref{dimer_mono_dipole}. In increasing order of $\operatorname{Re}\omega_m^+$, the modes alternate between the two families. For $m=1,2,3$, the eigenmodes $u_{2m-1}$ are symmetric and monopole-coupled, while modes $u_{2m}$ are antisymmetric and dipole-coupled.

The cancellation also reduces radiative damping. We quantify this effect through
the radiative quality factor (cf. \cite{AD_book2024,LYVSH_LPR2018})
\[
Q_m=\frac{\operatorname{Re}\omega_m^+}
{-2\operatorname{Im}\omega_m^+}.
\]
A smaller  magnitude of the imaginary part gives a longer modal lifetime and a
higher $Q_m$. The dipole branches therefore provide weakly radiating,
high-$Q$ resonances through the cancellation of their leading
monopole radiation. The quality factors computed from the complex
resonant frequencies are listed in Table~\ref{tab:dimer_Q_RM}.
The dipole quality factors $Q_{2m}$ are approximately
$790$, $51.7$, and $25.8$ times the corresponding monopole values $Q_{2m-1}$, $m=1,2,3$.

\begin{table}[htbp]
	\centering
	\caption{Radiative quality factors of the symmetric three-layer dimer
		at $\delta=1/8000$.}
	\label{tab:dimer_Q_RM}
	\begin{tabular}{c c c c}
		\hline
		Mode & $Q_{2m-1}$ & $Q_{2m}$ & $Q_{2m}/Q_{2m-1}$ \\ \hline
		$1$ & $3.50\times10^{1}$ & $2.77\times10^{4}$ & $790$ \\
		$2$ & $3.21\times10^{2}$ & $1.66\times10^{4}$ & $51.7$ \\
		$3$ & $2.35\times10^{3}$ & $6.05\times10^{4}$ & $25.8$ \\ \hline
	\end{tabular}
\end{table}

These acoustic radiation patterns also provide a comparison with a single Matryoshka-type elastic resonator. In  the
concentric spherical examples of \cite{Kong_arxiv}, translational and rotational elastic modes exhibit monopole-type and dipole-type spatial profiles, respectively, and the rotational resonances have smaller radiative losses and higher quality factors. Here the scalar Helmholtz transmission problem supports both monopole- and dipole-type subwavelength resonances, with the dipole family generated by the antisymmetric coupling of two multilayer resonators. The numerical results thus exhibit acoustic counterparts of the two resonance patterns encountered in the elastic setting.

\section{Concluding remarks}\label{sec7}

This work develops a mathematical framework for subwavelength acoustic resonances and scattering by a cluster of Matryoshka-type resonators with general nested interfaces. A new capacitance tensor captures both long-range and short-range interactions and determines the leading-order resonance spectrum and modal structure. The modal and far-field expansions characterize the associated radiation channels. For a symmetric dimer, the subwavelength resonant modes are strictly ordered and alternate between monopole and dipole radiation channels. For the dipole branches, we derive higher-order frequency expansions with explicit coefficients and strict sign properties.
These results provide a mathematical foundation for investigating wave manipulation and the formation of complex wave patterns at subwavelength scales.

\section*{Acknowledgment}
This work was partially supported by the Postdoctoral Fellowship Scheme of The Chinese University of Hong Kong. The author thanks Professor Habib Ammari for valuable discussions and insightful comments on an earlier version of the manuscript.

\end{document}